\documentclass[11pt,reqno]{amsart}

\usepackage[a4paper,margin=1in]{geometry}
\usepackage{amsmath}
\usepackage{amssymb}
\usepackage{amsthm}
\usepackage{enumitem}
\usepackage{mathtools}
\usepackage{microtype}
\usepackage{indentfirst}
\usepackage{booktabs}
\usepackage{placeins}
\usepackage{float}
\usepackage{mathrsfs}
\usepackage{array,tabularx}
\usepackage{xcolor}
\usepackage{lmodern}
\usepackage{tikz}
\tikzset{
	torus drawing/.style={x=1cm,y=1cm,line cap=round,line join=round,
		line width=.55pt,>=latex,font=\small,every node/.style={inner sep=1.5pt}},
	torus guide/.style={draw=black!65,line width=.38pt,dash pattern=on 2.2pt off 1.7pt},
	torus grid/.style={draw=black!44,line width=.35pt},
	torus ink/.style={line width=1.05pt},
	torus path/.style={line width=1.5pt,draw=black},
	torus dot/.style={circle,fill=black,inner sep=0pt,minimum size=4.4pt},
	torus ring/.style={circle,draw=black,fill=white,line width=.75pt,inner sep=0pt,minimum size=5pt}
}

\newcommand{\PaperRef}[2]{\hyperref[#2]{#1~\ref*{#2}}}
\usepackage[numbers,compress,sort]{natbib}
\usepackage[colorlinks=true,
	linkcolor=blue,
	citecolor=blue,
	urlcolor=blue,
	filecolor=blue,
	menucolor=blue,
	runcolor=blue]{hyperref}
\usepackage[nameinlink,capitalise,noabbrev]{cleveref}

\allowdisplaybreaks[4]
\newtheorem{theorem}{Theorem}[section]
\newtheorem{lemma}[theorem]{Lemma}

\newtheorem{proposition}[theorem]{Proposition}

\theoremstyle{definition}

\theoremstyle{remark}
\newtheorem{remark}[theorem]{Remark}
\newtheorem*{remark*}{Remark}
\crefname{remark}{remark}{remarks}
\Crefname{remark}{Remark}{Remarks}

\numberwithin{equation}{section}
\hypersetup{pdftitle={Complete embedded minimal surfaces in solid tori},pdfauthor={Huixin Tan, Lixin Xiao, Wenjiao Yan}}
\AtBeginDocument{\raggedbottom}

\newcommand{\R}{\mathbb R}
\newcommand{\C}{\mathbb C}
\newcommand{\Z}{\mathbb Z}
\newcommand{\T}{\mathbb T}
\newcommand{\eps}{\varepsilon}
\newcommand{\av}{\operatorname{av}}
\newcommand{\norm}[1]{\left\lVert#1\right\rVert}
\setlist[enumerate,1]{label=\textup{(\roman*)}}

\newcommand{\marktriangle}[2]{
	\draw[fill=white,line width=.85pt] (#1,#2+.15) -- (#1-.138,#2-.098) -- (#1+.138,#2-.098) -- cycle;
}

\newcommand{\DiagramTube}{%
	\begin{tikzpicture}[torus drawing]
		\begin{scope}[shift={(2.42,0)}]
			\draw[fill=black!7] plot[domain=-60:240,samples=65,smooth,variable=\u]
			({1.95*cos(\u)+.294*cos(\u)/sqrt(1-.64*cos(\u)^2)},{1.17*sin(\u)+.49*sin(\u)/sqrt(1-.64*cos(\u)^2)})
				-- plot[domain=240:-60,samples=65,smooth,variable=\u]
			({1.95*cos(\u)-.294*cos(\u)/sqrt(1-.64*cos(\u)^2)},{1.17*sin(\u)-.49*sin(\u)/sqrt(1-.64*cos(\u)^2)})
				-- cycle;
			\foreach \v in {60,90,120}{
				\draw[torus grid] plot[domain=-60:240,samples=41,smooth,variable=\u]
				({(1.95+.49*cos(\v))*cos(\u)},{.6*(1.95+.49*cos(\v))*sin(\u)+.392*sin(\v)});
			}
			\foreach \s/\p in {-.5/-.975,.5/.975}{
				\begin{scope}[cm={\s,-.519615,0,.8,(\p,-1.01325)}]
					\draw[fill=white] (0,0) circle (.49);
					\draw[torus grid] (0,0) circle (.42) (0,0) circle (.37);
					\fill (0,0) circle (.038);
				\end{scope}
			}
			\draw (1.46,1.12) -- (1.98,1.66) node[right] {\(S_R\)};
			\node at (0,-2.08) {(a) \(\mathcal D_R\)};
		\end{scope}
		\begin{scope}[shift={(7.36,0)}]
			\draw[fill=black!6] (0,0) circle (1.50);
			\draw[draw=black!40,fill=white] (0,0) circle (1.125);
			\draw[torus guide] (0,0) -- (1.68,0);
			\draw (0,0) -- (48:1.50);
			\draw (.54,0) arc[start angle=0,end angle=48,radius=.54];
			\node at (24:.83) {\(\vartheta\)};
			\node[torus dot] at (0,0) {};
			\draw[->,torus ink] (48:1.50) -- (48:2.30) node[right] {\(\mathbf n\)};
			\draw (48:1.50) -- (.42,1.84) -- (.22,1.84) node[left] {\(S(q)\)};
			\draw (48:1.29) -- (1.57,.58) -- (1.68,.58) node[right] {\(\Phi(q,z)\)};
			\node[torus dot] at (48:1.50) {};
			\node[torus ring] at (48:1.29) {};
			\node at (0,-1.30) {\(z<0\)};
			\node at (0,-2.08) {(b) Meridian};
		\end{scope}
		\begin{scope}[shift={(10.37,-1.46)}]
			\draw[torus guide] (0,3.05) -- (4.5,3.05) node[pos=.5,above] {\(S_R\quad(z=0)\)};
			\draw (0,0) -- (.44,0) (1.36,0) -- (3.14,0) (4.06,0) -- (4.5,0);
			\draw (0,1.22) -- (.44,1.22) (1.36,1.22) -- (1.89,1.22) (2.61,1.22) -- (3.14,1.22) (4.06,1.22) -- (4.5,1.22);
			\draw (0,2.04) -- (.65,2.04) (1.15,2.04) -- (1.89,2.04) (2.61,2.04) -- (3.35,2.04) (3.85,2.04) -- (4.5,2.04);
			\draw (0,2.57) -- (.65,2.57) (1.15,2.57) -- (3.35,2.57) (3.85,2.57) -- (4.5,2.57);
			\foreach \x/\y/\a/\b in {.9/0/.46/1.22,3.6/0/.46/1.22,2.25/1.22/.36/.82,.9/2.04/.25/.53,3.6/2.04/.25/.53}{
				\foreach \s in {-1,1}{
					\begin{scope}[shift={(\x,\y)},xscale=\s*\a,yscale=\b]
						\draw (1,0) .. controls (.63,0) and (.30,.22) .. (.30,.5)
							.. controls (.30,.78) and (.63,1) .. (1,1);
					\end{scope}
				}
			}
			\foreach \x in {1.4,2.25,3.1}{
				\foreach \y in {2.70,2.81,2.92}{
					\fill (\x,\y) circle (.022);
				}
			}
			\node at (2.25,.33) {sheet \(n\)};
			\node at (2.25,.93) {sheet \(n+1\)};
			\node at (2.25,-.62) {(c) \(z_n\nearrow0\)};
		\end{scope}
	\end{tikzpicture}%
}

\newcommand{\DiagramVariation}{%
	\begin{tikzpicture}[torus drawing]
		\begin{scope}[shift={(1.66,0)}]
			\foreach \s in {-1,1}{
				\begin{scope}[yscale=\s]
					\draw (-1.55,1.27) .. controls (-1.4,1.2) and (-1.12,1.08) .. (-.94,1.03)
						.. controls (-.37,.87) and (.37,.87) .. (.94,1.03)
						.. controls (1.12,1.08) and (1.4,1.2) .. (1.55,1.27);
					\draw[torus guide] (-.94,.45) -- (-.94,1.49) (.94,.45) -- (.94,1.49);
				\end{scope}
			}
			\node at (0,1.55) {\(z_{n+1}\)};
			\node at (0,-1.55) {\(z_n\)};
			\node at (0,-2.05) {Filled graphs};
		\end{scope}
		\node at (3.65,0) {\(\displaystyle-\)};
		\begin{scope}[shift={(5.42,0)}]
			\foreach \s in {-1,1}{
				\begin{scope}[yscale=\s]
					\draw[torus ink] (-.94,1.03) .. controls (-.37,.87) and (.37,.87) .. (.94,1.03);
					\node[torus dot] at (-.94,1.03) {};
					\node[torus dot] at (.94,1.03) {};
				\end{scope}
			}
			\node at (0,1.52) {\(\mathfrak z_++U_+\)};
			\node at (0,-1.52) {\(\mathfrak z_-+U_-\)};
			\node at (0,-2.05) {Minimal disks};
		\end{scope}
		\node at (7.02,0) {\(\displaystyle+\)};
		\begin{scope}[shift={(8.78,0)}]
			\draw[torus guide] (0,-1.18) -- (0,1.18);
			\foreach \s in {-1,1}{
				\begin{scope}[xscale=\s]
					\draw[torus ink] (.94,-1.03) .. controls (.42,-.85) and (.23,-.5) .. (.23,0)
						.. controls (.23,.5) and (.42,.85) .. (.94,1.03);
					\node[torus dot] at (.94,1.03) {};
					\node[torus dot] at (.94,-1.03) {};
				\end{scope}
			}
			\node at (0,1.52) {\(\Gamma_+\)};
			\node at (0,-1.52) {\(\Gamma_-\)};
			\node at (0,-2.05) {Annulus};
		\end{scope}
		\draw[torus grid] (10.42,-1.62) -- (10.42,1.62);
		\begin{scope}[shift={(12.71,.17)}]
			\draw[torus ink] (-.74,-1.45) .. controls (-.74,-.81) and (-.56,-.28) .. (0,0);
			\draw (0,0) .. controls (.58,.29) and (1.38,.40) .. (2.02,.41);
			\draw[->] (0,0) -- (1.53,.765) node[above left=2pt] {\(P=P_0\)};
			\draw[->] (0,0) -- (-1.53,-.765) node[below] {\(-P_0\)};
			\node[fill=white,inner sep=0pt] at (0,0) {\(\otimes\)};
			\node[above left=2pt] at (0,0) {\(T\)};
			\node at (.15,-2.22) {Upper rim};
		\end{scope}
	\end{tikzpicture}%
}

\newcommand{\DiagramSums}{%
	\begin{tikzpicture}[torus drawing]
		\begin{scope}[shift={(0,0)}]
			\draw[torus guide] (3.36,.27) -- (3.36,3.00);
			\foreach \y in {.72,2.43}{
				\draw[torus grid] (.36,\y) -- (6.11,\y);
				\draw[densely dotted] (6.11,\y) -- (6.55,\y);
				\foreach \x in {.36,1.11,1.86,2.61,3.36,4.11,4.86,5.61}{
					\draw[torus grid] (\x,\y-.08) -- (\x,\y+.08);
				}
			}
			\node[torus dot] at (.36,2.43) {};
			\draw[torus ink,->] (.36,2.43) -- (3.36,2.43);
			\draw[torus ink,->] (6.11,.72) -- (3.36,.72);
			\node[above] at (.36,2.57) {\(n_{\rm in}(\kappa)\)};
			\node[above,fill=white] at (3.36,2.57) {\(n\)};
			\node[above] at (6.39,2.57) {\(\infty\)};
			\node at (1.86,1.94) {\(\mathcal I,\mathcal R\)};
			\node at (4.78,1.17) {\(\mathcal B\)};
			\node at (5.00,2.05) {\(f,D\)};
			\node at (1.87,1.08) {\(Z,\mathbf p,u\)};
			\node at (3.36,-.18) {(a) Summation};
		\end{scope}
		\draw[torus grid] (7.15,.16) -- (7.15,3.22);
		\begin{scope}[shift={(7.55,0)}]
			\node at (1.48,3.20) {Fixed};
			\node at (4.75,3.20) {Solved for};
			\draw[torus grid] (.03,2.91) -- (6.93,2.91);
			\foreach \y in {2.51,1.87,1.23,.59}{
				\draw[->] (2.88,\y) -- (3.57,\y);
			}
			\node at (1.48,2.51) {\(\mathbf X,f,D,g\)};
			\node at (1.48,1.87) {\(\mathbf X,f,D\)};
			\node at (1.48,1.23) {\(\mathbf X\)};
			\node at (1.48,.59) {\(\eta,J\)};
			\node[anchor=west] at (3.87,2.51) {\(W,\ Y=(o,V)\)};
			\node[anchor=west] at (3.87,1.87) {\(g\)};
			\node[anchor=west] at (3.87,1.23) {\(f,D\) (inner)};
			\node[anchor=west] at (3.87,.59) {\(\mathbf X\) (outer)};
			\node at (3.42,-.18) {(b) Successive equations};
		\end{scope}
	\end{tikzpicture}%
}

\newcommand{\DiagramCosets}{%
	\begin{tikzpicture}[torus drawing]
		\foreach \a/\j in {0/0,5.35/1,10.70/2}{
			\begin{scope}[shift={(\a,0)}]
				\draw[torus grid,step=.95cm] (0,0) grid (3.8,3.8);
				\draw (0,0) rectangle (3.8,3.8);
				\foreach \x in {0,3.8}{
					\foreach \y in {0,3.8}{
						\node[torus dot] at (\x,\y) {};
					}
				}
				\node[above] at (1.9,4.03) {\(\mathsf{d}=\j\)};
			\end{scope}
		}
		\foreach \a in {0,10.70}{
			\begin{scope}[shift={(\a,0)}]
				\draw[<->,shorten <=5pt,shorten >=5pt] (0,1.9) -- (3.8,1.9);
				\draw[<->,shorten <=5pt,shorten >=5pt] (1.9,0) -- (1.9,3.8);
				\node at (1.9,-.59) {\((o_n,V_n)\mapsto(-o_n,V_n)\)};
			\end{scope}
		}
		\foreach \u in {0,3.8}{
			\node[torus ring] at (1.9,\u) {};
			\marktriangle{\u}{1.9}
			\begin{scope}[shift={(10.70,0)}]
				\node[torus ring] at (\u,1.9) {};
				\marktriangle{1.9}{\u}
			\end{scope}
		}
		\begin{scope}[shift={(5.35,0)}]
			\draw[<->,shorten <=5pt,shorten >=5pt] (.95,2.85) -- (2.85,.95);
			\marktriangle{.95}{2.85}
			\node[torus ring] at (2.85,.95) {};
			\node at (1.9,-.59) {\((o_n,V_n)\mapsto(o_n,-V_n)\)};
		\end{scope}
	\end{tikzpicture}%
}

\newcommand{\DiagramMaterial}{%
	\begin{tikzpicture}[torus drawing]
		\begin{scope}[shift={(2,0)}]
			\draw[torus guide,fill=black!12] (0,0) circle (1.8);
			\draw[torus guide,fill=white] (0,0) circle (1.2);
			\draw[torus ink] (0,0) circle (.6);
			\node[torus dot] at (0,0) {};
			\node[above=1pt] at (0,0) {\(p_i^0\)};
			\draw[->] (0,0) -- (0,-.60);
			\node at (0,-.86) {\(r_n\)};
			\node at (0,1.47) {\(\chi_i\)};
			\node at (0,-2.25) {(a) Reference disk};
		\end{scope}
		\foreach \a in {7.32,12.72}{
			\begin{scope}[shift={(\a,0)}]
				\begin{scope}[cm={1.065,.035,.11,.935,(0,0)}]
					\draw[torus guide,fill=black!12] (0,0) circle (1.8);
				\end{scope}
			\end{scope}
		}
		\begin{scope}[shift={(7.32,0)}]
			\begin{scope}[cm={1.065,.035,.11,.935,(0,0)}]
				\draw[torus guide,fill=white] (0,0) circle (1.2);
				\draw[torus ink] (0,0) circle (.6);
			\end{scope}
			\draw (0,0) -- (-1.48,1.54) node[above] {\(F_n(p_i^0)\)};
			\node[torus dot] at (0,0) {};
			\node at (0,-2.25) {(b) Common map \(F_n\)};
		\end{scope}
		\begin{scope}[shift={(12.72,0)}]
			\draw[torus guide,fill=white] (-.13,.09) circle (1.2);
			\draw[torus ink] (-.13,.09) circle (.6);
			\node[torus dot] at (-.13,.09) {};
			\node[above=1pt] at (-.13,.09) {\(p_i\)};
			\draw[->] (-.13,.09) -- (-.13,-.51);
			\node at (-.13,-.77) {\(r_n\)};
			\node at (0,-2.25) {(c) Material map \(T_n\)};
		\end{scope}
	\end{tikzpicture}%
}

\title[Complete embedded minimal surfaces in solid tori]{Complete embedded minimal surfaces in solid tori}

\author{Huixin Tan}
\address{School of Mathematical Sciences, Laboratory of Mathematics and Complex Systems,
  Beijing Normal University, Beijing 100875, P. R. China}
\email{hxtan@mail.bnu.edu.cn}

\author{Lixin Xiao}
\address{Chern Institute of Mathematics, Nankai University, Tianjin 300071, China}
\email{lixinxiao@nankai.edu.cn}

\author{Wenjiao Yan}
\address{School of Mathematical Sciences, Laboratory of Mathematics and Complex Systems,
  Beijing Normal University, Beijing 100875, P. R. China}
\email{wjyan@bnu.edu.cn}

\date{}

\begin{document}

\begin{abstract}
	We construct a complete orientable minimal surface without boundary properly embedded in the interior of a solid torus in \(\R^3\).
	The surface has infinite genus and a single end whose limit set is the entire boundary torus.
	This settles the classical Calabi--Yau existence problem for embedded minimal surfaces, confirming the conjecture of Mart\'in, Meeks, Nadirashvili, P\'erez and Ros.
\end{abstract}

\maketitle

\section{Introduction}

Calabi \cite{Cal} asked whether a complete minimal surface without boundary in \(\R^3\) could be contained in a ball, cf.\ \cite[Problem~91]{Yau82}.
Nadirashvili \cite{Nad} constructed a complete bounded minimal immersion of the disk.
The proper immersion problem was solved for the disk in convex domains by Mart\'in and Morales \cite{MM}, and for arbitrary open surfaces in smooth bounded domains by Ferrer, Mart\'in and Meeks \cite[Theorem~1]{FMM}.

For embeddings, the properness theorems of Colding and Minicozzi \cite[Corollary~0.13]{CM} and Meeks, P\'erez and Ros \cite[Theorem~1.3]{MPR} impose strong topological restrictions, cf.\ \cite[Section~6]{Perez}.
In particular a complete bounded one-ended embedded example must have infinite genus.

We address the existence question in the embedded Calabi--Yau conjectures of Mart\'in, Meeks, Nadirashvili, P\'erez and Ros \cite[Conjecture~15.10(1)]{MPT}.
We construct a complete bounded embedded minimal surface with one end.

For \(R>2\), let \(\mathcal D_R\) be the open tubular neighborhood of radius one of the circle of radius \(R\) centered at the origin in the \(x_1x_2\)-plane.
Its boundary \(S_R\) is given by
\[
	\big(\sqrt{x_1^2+x_2^2}-R\big)^2+x_3^2=1.
\]

\begin{theorem}\label{thm:main}
	For every sufficiently large integer \(R\), there is a connected, complete, orientable minimal surface \(\Sigma\) without boundary properly embedded in \(\mathcal D_R\).
	It has the following properties.
	\begin{enumerate}
		\item The surface \(\Sigma\) has one end and infinite genus.
		Its closure in \(\R^3\) satisfies \(\overline{\Sigma}\setminus\Sigma=S_R\).
		\item The rotation through \(2\pi/R\) about the \(x_3\)-axis and the rotation through \(\pi\) about the \(x_1\)-axis leave \(\Sigma\) invariant.
		\item For any \(x\in S_R\), \(\varrho>0\) and \(K>0\), we have
		\[
			\operatorname{Area}\big(\Sigma\cap B_\varrho(x)\cap\{|A_\Sigma|>K\}\big)=\infty,
		\]
		where \(A_\Sigma\) denotes the second fundamental form of \(\Sigma\).
	\end{enumerate}
\end{theorem}

A homothety and a translation place \(\overline\Sigma\) in any prescribed open ball.
The image of \(S_R\) then lies in the interior of the ball.
Thus properness in the ball itself, as suggested by Yau's question \cite[p.~241]{Yau}, remains a separate problem.

\begin{remark}
	By Richards' classification \cite[Theorem~1]{Richards}, there is a unique orientable open surface of infinite genus with one end.
	For this surface Theorem~\ref{thm:main} proves part~\textup{(2)} of \cite[Conjecture~1]{FMM}, which asks for a complete proper minimal embedding in some smooth bounded domain.
	Part~\textup{(1)} asks for every such domain.
	For an embedding in an open slab see \cite[Theorem~1.1]{Slab}.
\end{remark}

In a bounded domain the limit set of an end is connected, since it is the intersection of nested compact connected sets.
For the surface in Theorem~\ref{thm:main} the unique end has limit set \(S_R\).
In the slab the unique end accumulates on two parallel planes.

With the convention of Section~\ref{sec:setup}, the sum of the principal curvatures of \(S_R\) is \((R+2\cos\vartheta)/(R+\cos\vartheta)>0\).
The approximation theorem of Alarc\'on, Drinovec Drnov\v{s}ek, Forstneri\v{c} and L\'opez \cite[Theorem~1.1 and Remark~1.6]{ADFL} gives complete proper conformal minimal immersions in this domain while preserving the initial flux.
Starting with a small planar disk in \(\mathcal D_R\), one may also apply Alarc\'on's theorem \cite[Theorem~2.2]{Alc} to obtain a complete proper minimal immersion of a sphere minus a Cantor set with limit set \(S_R\).
In Theorem~\ref{thm:main} a single end of an embedded surface accounts for the entire boundary.

Traizet \cite{Tr} constructed a properly embedded minimal surface of unbounded Gaussian curvature in \(\R^3\).
By properness, its curvature is bounded in every fixed ball.
For the surface in Theorem~\ref{thm:main}, part~\textup{(iii)} gives
\[
	\int_{\Sigma\cap B_\varrho(x)}|A_\Sigma|^p\,d\mu_\Sigma=\infty
	\qquad (p,\varrho>0,\ x\in S_R).
\]

At a nonflat point of \(\Sigma\) the principal curvatures are \(\pm |A_\Sigma|/\sqrt{2}\), so the first focal distance is \(\sqrt{2}/|A_\Sigma|\).
It follows from \textup{(iii)} that, for any \(\varepsilon>0\), the set of points with first focal distance less than \(\varepsilon\) has infinite area in every ball centered on \(S_R\).
For comparison, Tan, Tang, Xie and Yan \cite[Lemma~5.1 and Proposition~5.2]{TTXY} showed that closed connected embedded minimal hypersurfaces in the unit sphere with \(|A|\le K\) admit normal tubes of a common positive radius.
Integrating the normal Jacobian over these tubes, they obtained a uniform volume bound.

Kapouleas and Yang \cite{KY} doubled the Clifford torus in \(\mathbb S^3\) using a square lattice of catenoidal bridges.
Wiygul \cite[Theorem~6.49]{Wiy} stacked any fixed number of tori with equal bridge counts.
For more general doublings see Kapouleas and McGrath \cite[Theorem~5.7]{KM} and the interaction energy criterion of Chu and Stern \cite[Theorem~2.5]{CS}.

For balancing on flat tori see Traizet \cite{Traizet}.
Morabito and Traizet \cite[Theorem~1.4]{MT} joined infinitely many planes with bounded neck counts, and Chen and Traizet \cite[Remark~1.1 and Theorem~1.5]{CT} joined infinitely many flat tori by one neck between successive tori.
In higher dimensions the necks of Aryan and McWeeney \cite[Theorem~2 and Section~3.10]{AM} escape along a planar end.
Here they accumulate at every point of \(S_R\).

Figure~\ref{fig:tube} illustrates the construction.
We take a sequence of inner normal graphs over \(S_R\).
In band \(n\), a square array of necks of mesh \(h_n\) joins sheets \(n\) and \(n+1\).
There are \(h_n^{-2}\) necks per unit coordinate area, and \(h_n\to0\).
Thus the graph with one vertex per sheet and one edge per neck has unbounded degree and does not satisfy the hypothesis of \cite[Theorem~2]{Nodes}.

For the planes in \(\R^3\) and the Clifford torus in \(\mathbb S^3\), the Jacobian of the parallel map depends only on the signed distance.
Tan, Xie and Yan \cite[Lemma~2.6]{TXY} proved this more generally for connected two-sided isoparametric hypersurfaces in complete locally symmetric spaces.
On \(S_R\) even the derivative of this Jacobian at zero varies along each meridian.
It is the sum of the principal curvatures and hence is everywhere positive.
We can therefore choose coordinates in which the first variation of area on \(S_R\) has density one.

In the slab construction \cite{Slab}, the total vertical flux is the same in every band.
Here the reference flux per unit coordinate area starts at zero and increases by one at each sheet.
Thus in band \(n\) it equals \(n\).
Each neck corresponds to a coordinate square of area \(h_n^2\), so its flux is comparable to \(nh_n^2\).
The logarithmic growth of the catenoid then gives the scale of separation of the sheets,
\[
	z_{n+1}-z_n\asymp b_n=nh_n^2\left(1+\log\frac{1}{nh_n}\right).
\]
The half-period shift between successive arrays forces a curve crossing the intervening sheet to travel at least a fixed multiple of \(h_n\).

The choice of the meshes in Section~\ref{sec:setup} gives
\[
	\sum_{n\ge1} b_n<\infty,\qquad
	\sum_{n\ge1} h_n=\infty .
\]
The first sum controls height and the second gives completeness.
Cauchy--Schwarz gives \(\sum n^2 h_n^2=\infty\).
In any fixed neighborhood of a boundary point, the waist regions in band \(n\) have curvature of order \((nh_n^2)^{-1}\) and total area bounded below by a positive multiple of \(n^2h_n^2\) for large \(n\).
This yields part~\textup{(iii)}.

The choice of meshes makes it difficult to solve the matching equations.
For \(L\) successive bands of mesh \(h\), patching the inverses as in \cite[Sections~2 and~7]{Slab} gives an error bound of order \((Lh)^{-1}\).
In our construction \(Lh\to0\) along the successive groups of bands.
In Sections~\ref{sec:symbols} and~\ref{sec:flat} we follow each low frequency through all subsequent refinements.
We use reflection in the bisector of the lattice axes to treat the varying flux.

The displacement common to the necks in one band may be much larger than the mesh.
We incorporate this motion in the parametrization of each sheet.
The projected increment of this common displacement from one band to the next is of order at most \(b_n\), whereas the local equations measure lengths in units of \(h_n\).
A half-turn makes the leading relative force vanish when all relative increments are zero (Lemma~\ref{lem:inversion}).
This cancellation allows us to divide the equation by \(b_n/h_n\).
Summation from infinity gains two derivatives (Section~\ref{sec:slow}).

We first vary the action at a common physical center.
We then evaluate the coefficients of the resulting equations at independent data on the two sheets.
The frozen graph equation separates by sheets, whereas the exact neck energy couples their boundary values.
In Sections~\ref{sec:cells} and~\ref{sec:eliminate} we estimate the change of the reduced forces under this coupling.
In Section~\ref{sec:fit} we recover the equations at individual sites and estimate their residuals.
Proposition~\ref{prop:repair} then gives a correction for which the first variation vanishes on all finitely supported tests.
We use such tests since the total area is infinite.
The single-neck equations of Section~\ref{sec:neck} now give conormal matching and strict order of the sheets.

\section{The reference torus and the necks}\label{sec:setup}

\begin{figure}[htbp]
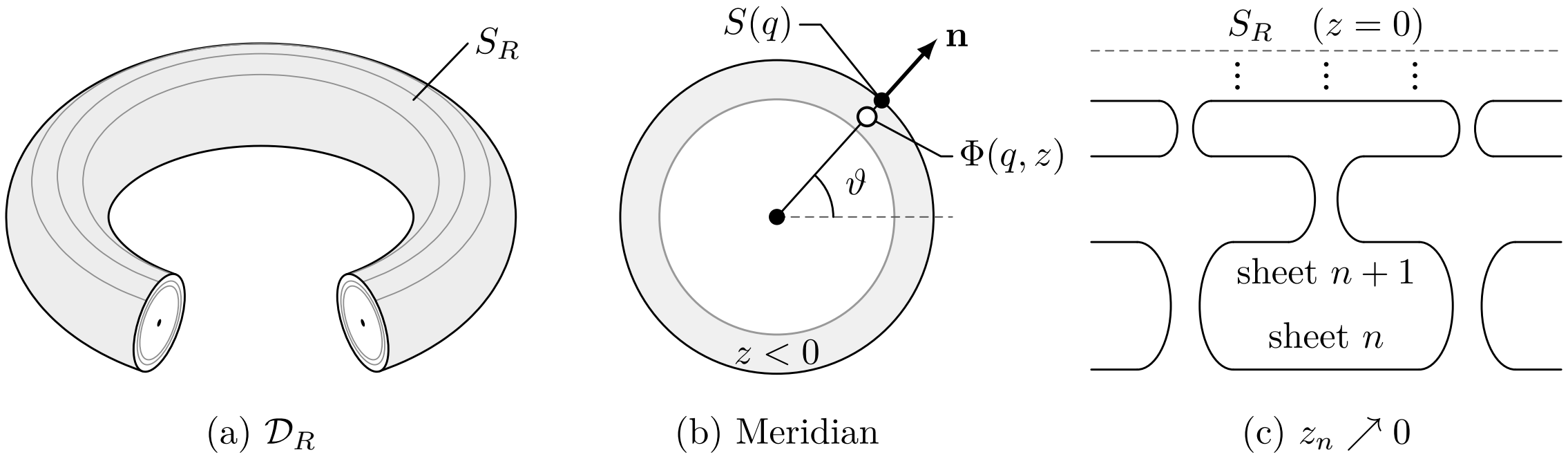

	\centering \DiagramTube
	\caption{A cutaway of the solid torus, a meridian, and the inner sheets (schematic).}\label{fig:tube}
\end{figure}

Put \(\eta=1/R\) and write \(S(q)\) for the parametrization of \(S_R\) below.
In azimuthal and meridian angles \(\phi,\vartheta\) the outward curvature measure is
\[
	\operatorname{tr}(d\mathbf n)\,d\mu_{S_R}
	=\left(1+\frac{\cos\vartheta}{R+\cos\vartheta}\right)(R+\cos\vartheta)\,d\phi\,d\vartheta
	=dx\,dy,
	\qquad x=R\phi,\quad y=\vartheta+2\eta\sin\vartheta .
\]
For \(q=(x,y)\) put
\[
	\begin{aligned}
		S(q)&=((R+\cos\vartheta)\cos\phi,(R+\cos\vartheta)\sin\phi,\sin\vartheta),\\
		\mathbf n(q)&=(\cos\vartheta\cos\phi,\cos\vartheta\sin\phi,\sin\vartheta),\\
		\Phi(q,z)&=S(q)+z\mathbf n(q).
	\end{aligned}
\]
For \(R>3,\ |z|<1/4\), the cylindrical radius is positive, the distance to the core circle is \(1+z\) and \(dy/d\vartheta\ge1-2\eta>0\).
Thus \(\Phi\) gives tubular coordinates of periods \(2\pi R,2\pi\), with metric \(l_1^2 dx^2+l_2^2dy^2+dz^2\), where
\[
	l_1=1+\eta(1+z)\cos\vartheta,\qquad
	l_2=\frac{1+z}{1+2\eta\cos\vartheta}.
\]
For integral \(R\) the rotations about the \(x_3\)- and \(x_1\)-axes through \(2\pi/R\) and \(\pi\) induce, respectively,
\[
	A(x,y)=(x+2\pi,y),\qquad B(q)=-q,\qquad A^R=B^2=1,\quad BAB=A^{-1}.
\]
These rotations generate a dihedral group \(\mathcal G\) of order \(2R\).
We work on the quotient by \(A\), namely \(\T=\R^2/(2\pi\Z)^2\), identifying the frames by the sector rotation.
Figure~\ref{fig:tube}(b),(c) shows the inner collar and the sheets with enlarged separations.

For \(\Sigma_w=\{\Phi(q,w(q))\}\) the area integrand and first variation density are
\begin{equation}\label{eq:area}
	\begin{aligned}
		\mathscr A(q,z,P)&=l_1l_2\sqrt{1+P_1^2/l_1^2+P_2^2/l_2^2},\\
		H(w)&=\mathscr A_z(q,w,Dw)-\operatorname{div}\mathscr A_P(q,w,Dw).
	\end{aligned}
\end{equation}
With \(\langle\nu_w,\mathbf n\rangle>0\), the first variation formula gives
\[
	H(w)\,dx\,dy=(\operatorname{div}_{\Sigma_w}\nu_w)
	\langle\nu_w,\mathbf n\rangle\,d\mu_{\Sigma_w},
	\qquad H(0)=\partial_z(l_1l_2)(q,0)=1 .
\]
The \(l_i^{\pm1}\) have uniform bounds in every fixed \(C^k\) norm on the tube.
Thus \(\mathscr A_{PP}\ge c_K I\) for \(|P|\le K\).

Throughout the proof \(\av\) denotes a normalized integral or sum.
Gradients of scalar functions are columns, and \(DF\) for a map has entries \(\partial_jF_i\).

Fix a large integer \(J\), take \(N_{\rm grid}=\lceil 2\pi J^5\rceil\), and define for \(j\ge0\)
\[
	t_j=J+j,\qquad h^{(j)}=\frac{2\pi}{N_{\rm grid}}2^{-j/2},\qquad
	L_j=\left\lceil\frac{1}{h^{(j)} t_j\log t_j}\right\rceil .
\]
Band \(n\ge1\) joins sheets \(n,n+1\), numbered from the inside.
Set
\[
	j(n)=j\quad\text{if}\quad \sum_{i<j}L_i<n\le\sum_{i\le j}L_i,\qquad
	h_n=h^{(j(n))},\qquad \hat h_n=h_{\max(1,n-1)} .
\]
We use the scales
\begin{equation}\label{eq:scales}
	\begin{aligned}
		\tau_n&=n h_n,& C_n&=n h_n^2,& \lambda_n&=1+\log(1/\tau_n),\\
		\beta_n&=\tau_n\lambda_n,& b_n&=C_n\lambda_n=h_n\beta_n,& \omega_n&=n(n+1).
	\end{aligned}
\end{equation}
Since \(L_0\asymp J^4/\log J\) and the unrounded ratios \(\sqrt2\,t_j\log t_j/(t_{j+1}\log t_{j+1})\to\sqrt2\) uniformly in \(j\), for large \(J\)
\[
	1.3<L_{j+1}/L_j<1.5,\qquad
	\begin{cases}
		n\asymp L_j,\quad \tau_n\asymp(t_j\log t_j)^{-1}, &j\ge1,\\
		n\le L_0,\quad J^{-5}\asymp h_1\le\tau_n\le L_0h_1,&j=0.
	\end{cases}
\]
Hence, with \(C,c'\) denoting positive constants which may vary,
\[
	\begin{gathered}
		\lambda_n\asymp\log t_j,\qquad \beta_n t_j\le C,\qquad
		\tau_n^2\lambda_n t_j^2\le C/\log J,\\
		\sum_{j(n)=j}b_n\le C L_j^2(h^{(j)})^2\log t_j
		\le\frac{C}{t_j^2\log t_j},\qquad
		\sum_{j(n)=j}h_n\ge\frac{1}{t_j\log t_j}.
	\end{gathered}
\]
Consequently
\begin{equation}\label{eq:twoseries}
	\sum_{n\ge1} b_n<\infty,\qquad \sum_{n\ge1}h_n=\infty,\qquad
	L_jh^{(j)}\longrightarrow0 .
\end{equation}
Here we used \(0\le L_jh^{(j)}-(t_j\log t_j)^{-1}<h^{(j)}\).
We also have
\[
	\sum_{m\ge n}b_m\le\frac{C}{t_j\log t_j},\qquad
	L_j\ge c'\frac{J^4(1+j)}{\log J},\qquad
	n+L_j+h_n^{-1}\le C J^5 2^{j/2}.
\]
The first follows by summing over groups.
For the second use \(t_j\le J(1+j)\), \(\log t_j\le (1+j)\log J\) and the positive infimum of \(2^{j/2}/(1+j)^3\).
In particular \(\sup_n\tau_n(1+\lambda_n)^2\le C(\log J)/J\).

Identify the parameter plane with \(\C\).
Put \(\Lambda=\Z+i\Z\) and
\[
	\theta_j=\begin{cases}0&j\text{ even},\\ \pi/4&j\text{ odd},\end{cases}
	\qquad \zeta_j=h^{(j)}e^{i\theta_j},\quad \Lambda_j=\zeta_j\Lambda .
\]
Since \(N_{\rm grid}\in\Z\) and \(\zeta_{j+1}/\zeta_j=(1\pm i)/2=(1\mp i)^{-1}\),
\[
	2\pi\Lambda\subset\Lambda_0\subset\cdots\subset\Lambda_j\subset\Lambda_{j+1},
	\qquad [\Lambda_{j+1}:\Lambda_j]=2 .
\]
For band \(n\) in group \(j\) define the reference centers by
\[
	p_1^*=0,\qquad p_{n+1}^*=p_n^*+\zeta_j/2,\qquad
	P_n=(p_n^*+\Lambda_j)\bmod 2\pi\Lambda .
\]
Inductively \(2p_n^*\in\Lambda_j\), so \(P_n=-P_n\).
In units of \(\zeta_j\) with origin \(p_n^*\), the incoming array on sheet \(n+1\) is \(\Lambda\).
The outgoing array is
\[
	\begin{cases}
		\Lambda+1/2,& j(n+1)=j\quad\text{(ordinary edge)},\\
		(\Lambda+1/2)\cup(\Lambda+i/2),& j(n+1)=j+1\quad\text{(transition)} .
	\end{cases}
\]
Indeed, for either rotation the nonzero coset is represented by \((1+i)/2\), and the translation by \(1/2\) takes this representative to \(i/2\) modulo \(\Lambda\).
The minimum separation on sheet \(n+1\) is \(h_n/2\), and on sheet one it is \(h_1\).
By the geometry of a fundamental square,
\[
	\sup_{q\in\T}\operatorname{dist}(q,P_n)=h_n/\sqrt2,\qquad
	\# P_n=|\T|/h_n^2=N_{\rm grid}^2 2^j,\qquad \sum_{P_n}h_n^2=|\T|.
\]

Fix \(0<c<1/100\), \(r_n=ch_n\).
At \(p_i^0\in P_n\) denote the displaced center by \(p_i\) and the mass by \(M_i\).
At stationarity \(M_i\) is the upper rim flux along \(\mathbf n(p_i)\).
The axial term has coefficients \(+M_i,-M_i\) at the upper and lower rims.
Since \(H(0)=1\), the reference balance for a constant mass on each band is
\[
	|\T|+\sum_{P_{n-1}}M_i-\sum_{P_n}M_i=0,\qquad P_0=\varnothing
	\quad\Longrightarrow\quad \sum_{P_n}M_i=n|\T|,\qquad M_i=C_n .
\]
We write
\begin{equation}\label{eq:graph}
	\begin{aligned}
		p_i&=p_i^0+u^{\rm a}_{ni},&
		M_i&=C_n(1+m_n+v^{\rm a}_{ni}),\\
		z_n(T_n(x_{\rm ref}))&=w_n(T_n(x_{\rm ref}))+\psi_n(x_{\rm ref}),&
		\psi_n&=c_n+t_n^\circ .
	\end{aligned}
\end{equation}
Here \(x_{\rm ref}\in\T\) is a reference point and \(q=T_n(x_{\rm ref})\) the corresponding physical parameter.
The superscript \({\rm a}\) denotes site arrays.
We impose
\[
	\av_{P_n}v^{\rm a}_n=\av_{\T}t_n^\circ=0,\qquad
	u^{\rm a}_n,\ T_n-\mathrm{id}\ \text{odd},\qquad
	\text{all scalar data even}.
\]
The backgrounds \(w_n\) are smooth and the corrections \(\psi_n\) continuous and piecewise \(C^{k,\mu}\) up to the reference circles, with \(k\ge4,\ 0<\mu<1\).

The smooth maps \(T_s\) are \(C^1\) close to the identity and satisfy, near each closed disk,
\[
	T_s(p_i^0+v)=p_i+v,\qquad |v|\le r_n,\qquad s=n,n+1 .
\]
The disks remain disjoint even with quadrupled reference radii, so infinitesimal translations extend by disjoint cutoffs.
For \(\|DT_s-I\|_\infty<1/2\) the lift is bi-Lipschitz onto \(\R^2\) by contraction, hence so is \(T_s\) on either period domain.

We vary the filled graphs and subtract the two spanning minimal disk areas per neck.
At stationarity these disks coincide with the filled portions by Lemma~\ref{lem:matching}.
Since the sum of the reference areas diverges, we take first variations with finite sheet support.

\section{The variational problem for one neck}\label{sec:neck}

For the Douglas problem on an annulus see \cite[Proposition~2.12]{Poz}, for matching Cauchy data \cite[Section~7]{HP}, and for higher boundary modes of small catenoids \cite[Theorem~1.1]{Kl}.
Here both curves vary.
We prescribe axial flux, eliminate the high modes on fixed disks and vary the center to remove the remaining horizontal multiplier.

\subsection{A harmonic annulus with prescribed axial flux}

Use the radius \(r\) of the coordinate circle as unit of length and write \(e(\alpha)=(\cos\alpha,\sin\alpha)\).
The two curves in a local orthonormal frame have the form
\[
	\Gamma_\pm(\alpha)=(X_\pm(\alpha),\mathfrak z_\pm+Z_\pm(\alpha)),
	\qquad
	\norm{X_\pm-e}_{k,\mu}+\norm{Z_\pm}_{k,\mu}\le\eps .
\]
We use \(C^{k,\mu}\) norms, \(k\ge4,\ 0<\mu<1\), with unrestricted constants \(\mathfrak z_\pm\).
Write \(\langle\cdot\rangle\) for circle average and \({\rm h}\) for horizontal projection.
For near-identity diffeomorphisms \(\theta=\gamma_\pm(\alpha)\), set \(\mathcal G_\pm=\Gamma_\pm\circ\gamma_\pm^{-1}\) and impose
\begin{equation}\label{eq:neckconstraint}
	\langle(\mathcal G_+)_{\rm h}\rangle=d,\qquad
	\langle(\mathcal G_-)_{\rm h}\rangle=-d,\qquad d\in\R^2,
\end{equation}
with \(d\) free.
Modulo common rotations we take
\[
	\langle\gamma_--\mathrm{id}\rangle=0,\qquad
	\langle\gamma_+-\mathrm{id}\rangle=\varphi .
\]

Let \(Y\) be harmonic on \([-L,L]\times S^1\) with \(Y(\pm L,\theta)=\mathcal G_\pm(\theta)\).
For a periodic function \(g\) let \(g_m=\langle g(\theta)e^{-im\theta}\rangle\).
For \(m\ne0\) the \(m\)-th coefficient of \(Y\) is
\begin{equation}\label{eq:neckinterpolation}
	Y_m(t)=\sum_{\sigma=\pm1}
	\frac{\sinh(|m|(L+\sigma t))}{\sinh(2|m|L)}\mathcal G_{\sigma,m}.
\end{equation}
The zero mode is affine in \(t\).
Consequently the Dirichlet energy \(\tfrac12\int |DY|^2\), divided by \(2\pi\), is
\[
	\frac{|\langle\mathcal G_+\rangle-\langle\mathcal G_-\rangle|^2}{4L}
	+\mathcal D_\circ(\mathcal G_+)+\mathcal D_\circ(\mathcal G_-)+\mathcal I,
\]
where \(\mathcal D_\circ(g)=\tfrac12\sum_{m\ne0}|m|\,|g_m|^2\) and
\[
	\begin{aligned}
		\mathcal I=\tfrac12\sum_{m\ne0}|m|\big[&
		(\coth(2|m|L)-1)(|\mathcal G_{+,m}|^2+|\mathcal G_{-,m}|^2)\\
		&-2\operatorname{csch}(2|m|L)
		\Re(\mathcal G_{+,m}\cdot\overline{\mathcal G_{-,m}})\big].
	\end{aligned}
\]
Indeed, by \eqref{eq:neckinterpolation} the outward derivatives have coefficients
\[
	|m|\big(\coth(2|m|L)\mathcal G_{\pm,m}
	-\operatorname{csch}(2|m|L)\mathcal G_{\mp,m}\big).
\]
The formula follows by Green's identity.

Set \(\Delta_3=\langle(\mathcal G_+)_3\rangle-\langle(\mathcal G_-)_3\rangle\).
For \(b>0\) replace the vertical part of the zero mode energy by its supporting affine function \(b\Delta_3-Lb^2\) at \(\Delta_3=2Lb\).
The identity
\begin{equation}\label{eq:neckflux}
	b\Delta_3-Lb^2-\frac{\Delta_3^2}{4L}
	=-L\left(b-\frac{\Delta_3}{2L}\right)^2
\end{equation}
gives equality of values and first derivatives at stationarity in \(b\).
Keep the horizontal term \(|d|^2/L\) and subtract the two independent minimal disk areas divided by \(2\pi\).
Denote the stationary value in \(\gamma_\pm,d,L\) by \(N\).

Set \(\rho=e^{-2L}\) and call the modes with \(|m|\ge2\) the high modes.

\begin{lemma}[Angular reduction]\label{lem:angles}
	For fixed \(d,\varphi\) and small \(\eps,|d|,|\varphi|,|b|,|\rho|\), the high mode equations have a unique solution near the identity.
	The maps \(\gamma_\pm\) depend analytically in \(C^{k,\mu}\) on \(d,\varphi,b,\rho,X_\pm,Z_\pm\), independently of \(\mathfrak z_\pm\).
	At \(b=\rho=0\) the disks are conformal minimal graphs of small slope.
	At \(X_\pm=e,\ Z_\pm=0,\ d=0,\ \varphi=b=\rho=0\), the angular Hessian on each disk is \(|D_\theta|-1\), where \(|D_\theta|\) has symbol \(|m|\).
	It maps the high mode subspace of \(C^{k,\mu}\) isomorphically onto that of \(C^{k-1,\mu}\).
\end{lemma}

\begin{proof}
	For a smooth radial cutoff \(\chi\) equal to one near \(1\) and zero on \([0,1/2]\), set
	\[
		\Psi(se^{i\alpha})=s e^{i(\alpha+\chi(s)(\gamma(\alpha)-\alpha))},
		\qquad A_\Psi=\det D\Psi\,(D\Psi)^{-1}(D\Psi)^{-T}.
	\]
	The harmonic disk with boundary \(\Gamma\circ\gamma^{-1}\) pulls back to
	\[
		\operatorname{div}(A_\Psi DU)=0,\qquad U|_{S^1}=\Gamma,\qquad
		\|A_\Psi-I\|_{k-1,\mu}\le C\|\gamma-\mathrm{id}\|_{k,\mu}.
	\]
	By Dirichlet Schauder theory and analytic dependence of \(A_\Psi\), both \(U\in C^{k,\mu}\) and the flux \(\mathcal F=(A_\Psi DU)\cdot e\in C^{k-1,\mu}\) depend analytically on the data.
Thus the analytic implicit function argument uses the flux in the fixed variable \(\alpha\).
It requires no differentiability of inversion in the \(C^{k,\mu}\) norm.
	Differentiating at fixed \(\theta\) in \(C^1\) and pulling the flux back to \(d\alpha\) gives
	\[
		\dot\alpha=-\dot\gamma/\gamma',\qquad
		\dot{\mathcal D}_\circ
		=\left\langle\mathcal F\cdot
		\left(\dot\Gamma-\frac{\Gamma'}{\gamma'}\dot\gamma\right)\right\rangle_\alpha .
	\]

	For \(m\ne0\) vertical constants drop out of
	\[
		\mathcal G_m=\langle\Gamma e^{-im\gamma}\gamma'\rangle_\alpha,\qquad
		\binom{\coth(2|m|L)-1}{\operatorname{csch}(2|m|L)}
		=\frac2{1-\rho^{2|m|}}\binom{\rho^{2|m|}}{\rho^{|m|}}.
	\]
	Complexify by pairing \(m,-m\) bilinearly and integrate the \(\dot\gamma'\) terms by parts.
	For \(\|\Im\gamma\|_\infty<a'\), the \(m\)-th summand and its angle and shape densities satisfy
	\[
		|\mathcal I_m|+\|\operatorname{dens}D\mathcal I_m\|_{k-1,\mu}
		\le C(1+|m|)^{C_k}e^{2a'|m|}|\rho|^{|m|}.
	\]
	This gives normal convergence for small \(|\rho|\), also after any fixed number of derivatives.
	The remaining angular terms \( \pm b\langle Z_\pm\gamma_\pm'\rangle\) allow independent \(b,\rho\).
	In particular
	\[
		\mathcal I=-2\rho\sum_{|m|=1}
		\Re(\mathcal G_{+,m}\cdot\overline{\mathcal G_{-,m}})+O(\rho^2).
	\]

	The two identities
	\[
		\langle e(a\cos\alpha+b'\sin\alpha)'\rangle=(b',-a)/2,\qquad
		\delta\langle X\gamma'\rangle
		=\langle\dot X\gamma'-X'\dot\gamma\rangle
	\]
	eliminate the first harmonics by an invertible matrix near the circle, preserving analytic \(C^{k-1,\mu}\) densities on the high modes.
	For \(g(t)=e^{i(\theta+t\chi)}\), \(\dot g(0)=i\chi e^{i\theta}\), \(\ddot g(0)=-\chi^2e^{i\theta}\), so
	\[
		\left.\frac{d^2}{dt^2}\mathcal D_\circ(g(t))\right|_0
		=\sum_m(|m+1|-1)|\chi_m|^2
		=\sum_{|m|\ge2}(|m|-1)|\chi_m|^2 .
	\]
	Here \(\chi\) is real.
	Stationarity gives the same Hessian in inverse angles on the constraint tangent space.

	On mean-zero functions, \(\partial_\theta |D_\theta|^{-1}\) has symbol \(i\operatorname{sgn}m\) and hence is the negative of the circular Hilbert transform.
	Its boundedness on H\"older spaces gives a gain of one derivative for \(|D_\theta|^{-1}\).
	Thus \(|D_\theta|-1\) is Fredholm of index zero and has trivial kernel on the high modes.
	The analytic implicit function theorem gives the asserted solution.

	At \(b=\rho=0\) the disks separate.
	The disk automorphisms act by postcomposition on \(\gamma\) and preserve Dirichlet energy.
	Their infinitesimal angles at the identity span \(1,\cos\alpha,\sin\alpha\), so near the circle they map onto the three mean constraints.
	This gives stationarity under all angular variations.

	For the harmonic disk \(Y^0\), angular stationarity implies
	\[
		Y^0_r\cdot Y^0_\theta=0\ \text{on }S^1
		\quad\Longrightarrow\quad z^2Y^0_z\cdot Y^0_z\equiv0,
	\]
	since the latter function is holomorphic, real on the boundary and zero at the origin.
	The pullback bounds give \(\|D(Y^0)_{\rm h}-I\|_\infty<1/2\).
	Integration on segments gives an embedded graph.
	It is independent of the prescribed center by strict monotonicity of \(P/\sqrt{1+|P|^2}\) on the common projected domain.
	By harmonicity
	\[
		Y_\sigma^0(0)=\langle\mathcal G_\sigma\rangle_\theta
		=(\sigma d,\mathfrak z_\sigma+\langle Z_\sigma\gamma_\sigma'\rangle_\alpha).
	\]
\end{proof}

Write the disks as graphs \(\mathfrak z_\pm+U_\pm(X)\) over the horizontal plane and put
\[
	s=\tfrac12(DU_+(0)+DU_-(0)),\qquad A=1+|s|^2 .
\]
For the two conformal disks centered over \(X=0\) let \(\mathcal G^0_\pm\) denote their boundary values, with arbitrary origins of angle.
Define their first harmonic correlation by
\[
	\mathfrak c=\max_\varphi\sum_{|m|=1}
	\Re\big(\mathcal G^0_{+,m}\cdot\overline{\mathcal G^0_{-,m}}\,e^{im\varphi}\big).
\]
Fixing the horizontal centers and mean angles, let \(\mathcal H\) be the constrained Hessian of the normalized disk energy sum and \(\ell\) the differential of \(\Delta_3\).
By Lemma~\ref{lem:angles} and continuity, \(\mathcal H\) is invertible.
Using the circle average pairing put
\[
	K=-\tfrac12\ell\mathcal H^{-1}\ell^*,\qquad \Lambda_{\rm ax}=\log(2/b).
\]

\begin{lemma}\label{lem:neckvalue}
	Let the boundary curves satisfy the above estimates, with \(\eps\) and \(b>0\) sufficiently small.
	The modified energy has a unique stationary branch near the circular parametrizations with \(d/(bL)\) and \(L-\Lambda_{\rm ax}\) small.
	The estimates for the parameters and the remainders are independent of the vertical translations \(\mathfrak z_\pm\).
	On this branch \(\mathfrak c=1+O(\eps)\) and
	\begin{equation}\label{eq:neckexp}
		\begin{aligned}
			d&=-bLs+O(b^2(1+\Lambda_{\rm ax})^2),\\
			L&=\Lambda_{\rm ax}+\tfrac12\log(\mathfrak c/A)+O(b(1+\Lambda_{\rm ax})^2),\\
			N&=b\big(\mathfrak z_+-\mathfrak z_-+U_+(0)-U_-(0)\big)\\
			&\quad-b^2 A\left(\Lambda_{\rm ax}+\tfrac12+\tfrac12\log(\mathfrak c/A)\right)
			+b^2K+O(b^3(1+\Lambda_{\rm ax})^2).
		\end{aligned}
	\end{equation}
	The remainder bounds hold after any fixed number of \(b\partial_b\) and Fr\'echet derivatives in the shapes \((X_\pm,Z_\pm)\).
	A first shape derivative of \(N\) is integration against a \(C^{k-1,\mu}\) density, with the corresponding remainder estimate in this norm also after further shape derivatives.
	If each curve lies in a plane, \(K\) and its first shape derivative vanish.
\end{lemma}

\begin{proof}
	At the independent disk parameters with centers \(\pm d\) write \(\mathfrak c(d,\varphi)\) for the first harmonic sum and \(K(d)\) for the quadratic correction, \(K(0)=K\).
	The disk mean formula makes \(\mathcal U(d)=U_+(d)-U_-(-d)\) analytic in \(d\) and the shapes.
	Eliminating high modes and subtracting disk energies gives
	\begin{equation}\label{eq:neckpartial}
		\begin{aligned}
			&|d|^2/L-Lb^2+b(\mathfrak z_+-\mathfrak z_-)
			+b\mathcal U(d)-2\rho\mathfrak c(d,\varphi)\\
			&\hspace{12mm}{}+b^2 K(d)+O(b^3+b\rho+\rho^2).
		\end{aligned}
	\end{equation}
	Indeed, for the free modes \(a\) at \(b=\rho=0\),
	\[
		a_b=-\mathcal H^{-1}\ell^*,\qquad
		K(d)=\tfrac12\mathcal H[a_b,a_b]+\ell a_b=\tfrac12\ell a_b ,
	\]
	with the means fixed at the indicated centers.
	This is rotation invariant.
	For planar curves the horizontal means fix the vertical means, so \(\ell=0\) and \(K=DK=0\).

	Expand first in \(\rho\), then in \(b\).
	The remainder and its first shape density have the form
	\[
		b^3R_{30}+b\rho R_{11}+\rho^2R_{02}
	\]
	with bounded analytic coefficients.
	Indeed the free mode variations contribute zero by stationarity.
	The first harmonics contribute only the inverse mean matrix applied to \(-\langle\dot X\gamma'\rangle\).
	The disk flux and interaction formulas thus give analytic densities, including the disk subtraction.

	Cauchy integrals in \(C^{k-1,\mu}\) give the same property for the Taylor coefficients \(\mathcal U,K,\mathfrak c\), the remainders and all fixed parameter derivatives.
	Adding a vertical mean term to just one disk gives it for \(U_\pm\) separately.
	Further shape derivatives act on the density on a smaller neighborhood.

	At \(\rho=0\) independent rotations preserve the value.
	Dividing the angular equation by \(\rho\) gives
	\[
		-2\partial_\varphi\mathfrak c(d,\varphi)+O(b+\rho)=0 .
	\]
	At \(d=0\) the correlation is a first harmonic, equal to \(\cos\varphi\) for the unit circles.
	Its nearby maximum is nondegenerate, with value \(\mathfrak c=1+O(\eps)\).
	Solve for \(\varphi\) by the implicit function theorem.
	Differentiate in \(d,L\) before substituting
	\[
		L=\Lambda_{\rm ax}+t_0,\qquad d=bL\widehat d,\qquad \rho=b^2 e^{-2t_0}/4 .
	\]
	Since \(D_d\mathcal U(0)=2s\) and \(\partial_L\rho=-2\rho\), division of the two equations by \(2b,b^2\), respectively, gives
	\[
		\widehat d+s+O(b(1+\Lambda_{\rm ax}))=0,\qquad
		-1-|\widehat d|^2+\mathfrak c e^{-2t_0}+O(b(1+\Lambda_{\rm ax}))=0.
	\]
	The errors are analytic in \(b,b\Lambda_{\rm ax}\), since
	\[
		bL=b\Lambda_{\rm ax}+bt_0,\qquad
		\rho/b=be^{-2t_0}/4,\qquad \partial_L=-2\rho\partial_\rho
	\]
	on the interaction remainder.
	The limiting root and its Jacobian are
	\[
		(\widehat d,t_0)=(-s,t_*),\quad t_*=\tfrac12\log(\mathfrak c/A),\qquad
		\begin{pmatrix} I&0\\ 2s^T&-2A\end{pmatrix}.
	\]
	Thus the nearby solution is unique and \(|\widehat d+s|+|t_0-t_*|\le Cb(1+\Lambda_{\rm ax})\).

	To evaluate the energy, put \(\mathcal U_2(d)=\mathcal U(d)-\mathcal U(0)-2s\cdot d\).
	Completing the square in \(|d|^2/L+2bs\cdot d\) gives
	\begin{equation}\label{eq:neckstationary}
		\begin{aligned}
			N={}&b(\mathfrak z_+-\mathfrak z_-+\mathcal U(0))
			+b\mathcal U_2(d)+b^2 L|\widehat d+s|^2\\
			&-b^2\left[A(\Lambda_{\rm ax}+t_0)+\tfrac12 e^{-2t_0}
			\mathfrak c(d,\varphi)-K(d)\right]+O(b^3).
		\end{aligned}
	\end{equation}
	Now
	\[
		\begin{aligned}
			At_0+\tfrac12\mathfrak c e^{-2t_0}
			&= A(t_*+1/2)+O((t_0-t_*)^2),\\
			\mathfrak c(d,\varphi)-\mathfrak c&=O(|d|+b),\qquad
			\mathcal U_2(d)=O(|d|^2),\\
			b^2L|\widehat d+s|^2&=O(b^4(1+\Lambda_{\rm ax})^3).
		\end{aligned}
	\]
	This gives \eqref{eq:neckexp}.
	Analytic division and implicit differentiation preserve the density bounds.
	The same orders persist under \(b\partial_b\) since \(b\partial_b(b\Lambda_{\rm ax})=b\Lambda_{\rm ax}-b\).
\end{proof}

For \(k_1\ge k\) and small \(C^{k_1,\mu}\) data, the solution at order \(k_1\) lies in the uniqueness neighborhood at order \(k\), uniformly in \(b\), by the divided equations.
The branches agree there.
Testing against smooth directions identifies their densities, modulo constants on mean-zero directions.

\subsection{The first variation and the local expansion}

At a site \(i\) of band \(n\) set
\[
	h=h_n,\qquad r=r_n,\qquad p=p_i,\qquad
	\mu_i=M_i/C_n,\qquad a_i=M_i/(2\pi),\qquad b=a_i/r .
\]
Thus
\[
	b=\frac{\mu_i\tau_n}{2\pi c},\qquad
	\Lambda_{\rm ax}=\lambda_n+\log(4\pi c/\mu_i)-1 .
\]
For \(1/2\le\mu_i\le3/2\), \(\inf_{n,i}\Lambda_{\rm ax}\to\infty\) and \(\sup_{n,i}b(1+\Lambda_{\rm ax})^2\to0\) as \(J\to\infty\) with \(c\) fixed.
Let \(E_{\rm h}(p)\) have columns \(S_x/|S_x|,S_y/|S_y|\) at \(p\), and set \(E(p)=(E_{\rm h}(p),\mathbf n(p))\).
In quantities referring to a single neck the signs \(+,-\) indicate sheets \(n+1,n\), respectively.
On the circle \(q=p+r e(\alpha)\) let
\[
	\bar z_\pm=\langle z_\pm(q)\rangle,\qquad
	g_\pm=\frac{z_\pm(q)-\bar z_\pm}{r},\qquad
	\mathfrak z_\pm=\frac{\bar z_\pm}{r}.
\]
The boundary in the frame \(E(p)\) with origin \(S(p)\), divided by \(r\), has precisely the form used in Lemma~\ref{lem:neckvalue}, with
\begin{equation}\label{eq:neckframe}
	\binom{X_\pm}{Z_\pm}
	=E(p)^T\left[
	\frac{\Phi(q,\bar z_\pm)-\Phi(p,\bar z_\pm)}r+g_\pm\mathbf n(q)
	\right].
\end{equation}
Write \(L_p(z)=\operatorname{diag}(l_1(p,z),l_2(p,z))\).
The quotient in \eqref{eq:neckframe} is the integral of \(D_q\Phi(p+tr e,\bar z_\pm)e\) for \(0\le t\le1\).
In particular it extends analytically to \(r=0\).
Since \(\mathbf n(p)\cdot\mathbf n(q)=1+O(r^2)\), we have in \(C^{k,\mu}\)
\[
	X_\pm=L_p(\bar z_\pm)e+O(r(1+\norm{g_\pm}_{k,\mu})),\qquad
	Z_\pm=g_\pm+O(r+r^2\norm{g_\pm}_{k,\mu}).
\]
These estimates hold after fixed orders of \(\partial_p,\partial_{\bar z_\pm},D_{g_\pm},r\partial_r\).
Sector rotation preserves the frame coordinates.
Uniformity in \(R\) follows from the regular quotients \(\sin(\eta r e_1)/(\eta r)\), \((\cos(\eta r e_1)-1)/(\eta r)\).
Only the linear term of \eqref{eq:neckexp} involves \(\bar z_\pm/r\).

\begin{figure}[htbp]
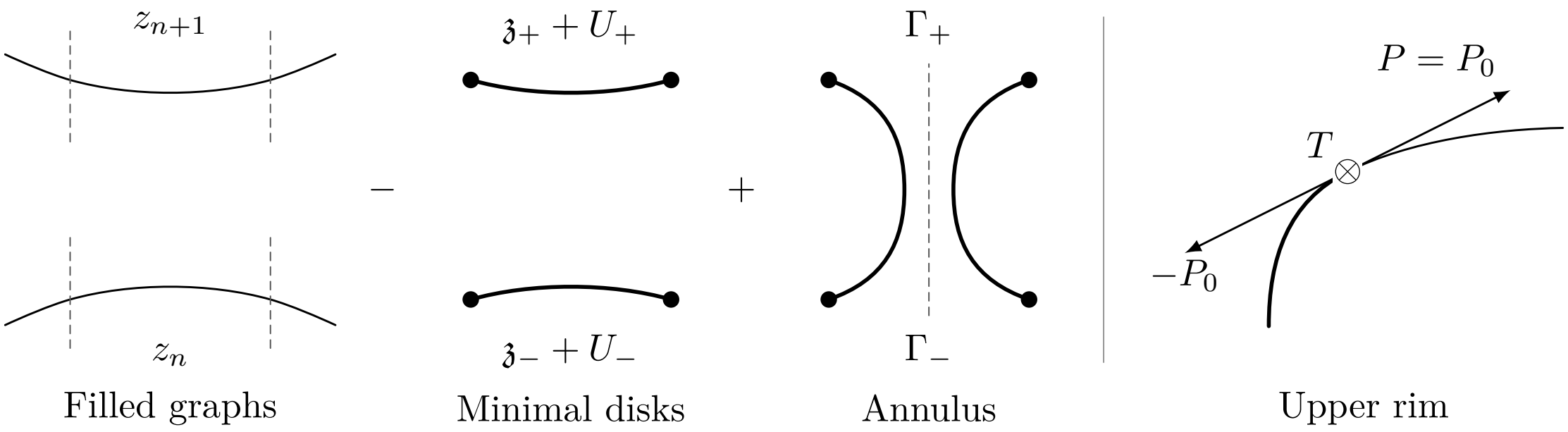

	\centering \DiagramVariation
	\caption{The local terms in the action and the conormals at a stationary point.}\label{fig:variation}
\end{figure}

For each neck use the branch of Lemma~\ref{lem:neckvalue} with the data \eqref{eq:neckframe} and denote its value by \(N_i\).
The factor \(2\pi r_n^2\) restores both the normalization of energy and the scale of area.
In this notation the formal action per unit coordinate area is
\begin{equation}\label{eq:action}
	\mathcal J=\frac1{|\T|}\left[
	\sum_{n\ge1}\int_{\T}\mathscr A(q,z_n,Dz_n)\,dq
	+\sum_{n\ge1}\sum_{p_i^0\in P_n}2\pi r_n^2 N_i\right].
\end{equation}
We differentiate only terms meeting the support of a finite test.
No sum of the constant areas is required. We will prove the bounds on these first and second variations in Sections~\ref{sec:repair} and~\ref{sec:fit}.
Figure~\ref{fig:variation} uses the notation of Lemma~\ref{lem:matching}.

Vary \(p_i,M_i,\psi_n\) independently, with the decompositions \eqref{eq:graph} and smooth extensions \(\dot T_n=\dot p_i\) near incident disks.
A variation of \(w_n\) alone is equivalent to \(\dot\psi_n=\dot w_n\circ T_n\).
Keeping \(w_n\) fixed gives on each moving rim
\[
	\delta(z_\pm\circ T_\pm)(p_i^0+re)=Dw_\pm(p_i+re)\cdot\dot p_i+\dot\psi_\pm(p_i^0+re).
\]
We take \(\dot\psi_\pm=0\) in the position equation.
To hold the pulled back heights fixed in Lemma~\ref{lem:matching}, we cancel the first term by a height variation.

We record how the first variation depends on the extension of a center velocity.
Suppose two extensions agree near the closed disks, and let \(V\) be their difference on a sheet.
Differentiating \(T^{-1}(T(y))=y\) at a fixed physical point \(q=T(y)\), we find that the two physical height velocities differ by
\begin{equation}\label{eq:extensionvelocity}
	\zeta_V(y)=\Delta\dot\psi(y)-D\psi(y)\cdot(DT(y))^{-1}V(y).
\end{equation}
Here \(\Delta\dot\psi\) is the difference of the reference velocities.
If it vanishes near the disks, the neck data have the same variations.
The difference of the two first variations is then the graph pairing with \(\zeta_V\), a zero-trace \(H^1\) function.
This identity holds at arbitrary admissible data and will be used before and after the final correction.

On one sheet write \(z=w+\psi\circ T^{-1}\), \(L=DT\), \(J_T=\det L\) and \(\operatorname{adj}L=J_T L^{-1}\).
Set \(e'=(\psi,L^{-T}D\psi)\).
Taylor expansion at the physical graph \(w\) gives
\begin{equation}\label{eq:reppull}
	\begin{aligned}
		\av_{q\in\T}\big[\mathscr A(q,z,Dz)-\mathscr A(q,w,Dw)\big]
		&=\av_{\T}J_T\big[H(w)(T)\psi+R_w(T,e')\big],\\
		R_w(q,e')&=\int_0^1(1-\theta)
		D^2_{z,P}\mathscr A\big(q,(w,Dw)(q)+\theta e'\big)[e',e']\,d\theta .
	\end{aligned}
\end{equation}
Indeed, integrate the linear term by parts before putting \(q=T(y)\).
The two boundary terms on each reference circle cancel because the correction is continuous and the background is smooth.

The variation of \(H(w)(T)J_T\) in a direction \(U\) equals \(\operatorname{div}(H(w)(T)(\operatorname{adj}L)U)\).
This follows by differentiating the determinant and using \(\operatorname{div}((\operatorname{adj}DT)_{\cdot j})=0\), which is equality of mixed derivatives in dimension two.
Hence, at fixed \(\psi\),
\begin{equation}\label{eq:piola}
	\delta_T\av_{\T}H(w)(T)J_T\psi
	=-\av_{\T}H(w)(T)(\operatorname{adj}L)U\cdot D\psi .
\end{equation}
Only the derivative of the correction occurs on the right, even when \(H(w)=1\).

We separate the logarithmic term for the Hessian and retain the next order of the disk heights for the position equation.

At the fixed site write \(\tau=\tau_n,\ \lambda=\lambda_n,\ v=\mu_i-1\).
Put \(\xi_\pm=\langle\psi_\pm\rangle_i=\tau Y_\pm\) and define the zero mean traces \(G_\pm\) by
\[
	\psi_\pm(p_i^0+r e)=\xi_\pm+r\tau G_\pm .
\]
For the local expansion suppose \(|v|\le1/2\), \(|Y_\pm|+\norm{G_\pm}_{k,\mu}\le C_*\), and set
\[
	\varepsilon_w=\max_\pm\norm{w_\pm}_{C^{k+6}},\qquad
	\delta_w=\norm{w_+-w_-}_{C^{k+6}} .
\]
Take \(\eta,\varepsilon_w,\tau\) small depending on \(c,C_*,k,\mu\).
Write
\[
	\zeta=(p,v,Y_\pm,G_\pm),\qquad
	F=O_*(a)\quad\text{if}\quad \sum_{j=0}^2\|D_\zeta^j F\|\le Ca .
\]
The center \(p\) varies in physical units at fixed traces.
For \(G_\pm\) derivatives include the \(C^{k-1,\mu}\) norm of the mean-zero density and its first derivative.
Higher orders require correspondingly smoother backgrounds.

For the affine approximation at \(p\) define
\[
	\begin{aligned}
		s_0&=\tfrac12\sum_{\sigma=\pm1}L_p(w_\sigma(p))^{-1}Dw_\sigma(p),
		& A_0&=1+|s_0|^2,\\
		B_\sigma&=\mathscr A_{PP}(p,w_\sigma(p),Dw_\sigma(p)),
		& P_\sigma^0&=-\frac{H(w_\sigma)(p)}{2\operatorname{tr} B_\sigma}.
	\end{aligned}
\]
The two affine approximations give the planar ellipses
\[
	e\longmapsto\big(L_p(w_\sigma(p))e,Dw_\sigma(p)\cdot e\big),\qquad \sigma=\pm1.
\]
Write \(\mathfrak c_0\) for their first harmonic correlation.
Define
\[
	\mathcal L_\sigma(G)=u(0),\qquad
	\operatorname{tr}(B_\sigma D^2u)=0\ \text{in }\mathbb D,\qquad u|_{S^1}=G.
\]
By \eqref{eq:area} the \(B_\sigma\) are uniformly positive definite.
The harmonic measure at zero has smooth density and satisfies \(\mathcal L_\sigma(G(\cdot+\pi))=\mathcal L_\sigma(G)\) by central symmetry.

\begin{lemma}\label{lem:neckestimates}
	Under the bounds above the local action admits the expansion
	\begin{equation}\label{eq:localest}
		\begin{aligned}
			2\pi r^2 N_i={}&M_i\big[w_+(p)-w_-(p)+\xi_+-\xi_-\big]\\
			&-\frac{M_i^2}{2\pi}(\Lambda_{\rm ax}+\tfrac12)+C_n^2 R_i^{\rm coarse},\\
			R_i^{\rm coarse}={}&O_*\left(\eta+\varepsilon_w+\frac r\tau\delta_w
			+\lambda\varepsilon_w^2+\tau(1+\lambda)^2\right).
		\end{aligned}
	\end{equation}
	For derivatives involving at least one \(Y_\pm\) or \(G_\pm\) the bound on \(R_i^{\rm coarse}\) can be replaced by \(C(\eta+\varepsilon_w+\tau\lambda)\).
	For either background separately,
	\[
		|D_{w_\pm}R_i^{\rm coarse}[\dot w_\pm]|
		\le C(1+\lambda\varepsilon_w+\tau(1+\lambda)^2)\norm{\dot w_\pm}_{C^{k+6}} .
	\]
	More precisely, the formula with the background coefficients evaluated at the center is
	\begin{equation}\label{eq:frozenneck}
		\begin{aligned}
			2\pi r^2 N_i={}&M_i\sum_{\sigma=\pm1}\sigma
			\big[w_\sigma(p)+\xi_\sigma+r^2 P_\sigma^0
			+r\tau\mathcal L_\sigma(G_\sigma)\big]\\
			&-\frac{M_i^2 A_0}{2\pi}
			\left(\Lambda_{\rm ax}+\tfrac12+\tfrac12\log(\mathfrak c_0/A_0)\right)
			+C_n^2R_i^{\rm fine} .
		\end{aligned}
	\end{equation}
	The remainder is \(O_*(\tau\lambda)\) and has the form
	\begin{equation}\label{eq:threeerrors}
		R_i^{\rm fine}=\tau E_1+\beta_n^2 E_2+\beta_n s_0\cdot E_3 .
	\end{equation}
	The coefficients are bounded analytic functions of the local data, including the integral Taylor remainders in \eqref{eq:neckjet} below and their first divided differences, with the same derivative and density bounds.
	The dependence on the physical center for a fixed \(C^{k+6}\) background is understood in the \(O_*\) sense.
	In these coefficients \(\tau,\beta_n\) can be treated as independent small parameters, with \(r/\tau=c/n\) bounded.
\end{lemma}

\begin{proof}
	Omit the sign in \(w=w_\pm\) and set \(z_0=w(p),\ P=Dw(p)\).
	Write
	\begin{equation}\label{eq:neckjet}
		\begin{aligned}
			w(p+r e)&=z_0+rP\cdot e+r^2 H_r(e),\\
			H_r(e)&=\int_0^1(1-t)e^T D^2w(p+tr e)e\,dt .
		\end{aligned}
	\end{equation}
	Thus \(H_0(e)=e^TD^2w(p)e/2\).
	The difference \(H_r-H_0\) equals \(r\) times the integral of \((1-t)t D^3w(p+utr e)[e,e,e]\) over \(0\le u,t\le1\).
	In \eqref{eq:neckframe} the data are
	\[
		\bar z=z_0+r^2\langle H_r\rangle+\tau Y,\qquad
		g=P\cdot e+r(H_r-\langle H_r\rangle)+\tau G .
	\]
	The disk mean formula gives an analytic \(U(0)=\mathcal V(p,r,\bar z,g)\).
	The vertical axis is the normal at \(p\), so the physical center height is
	\[
		z_0+\xi+r\mathcal P_{\rm ctr},\qquad
		\mathcal P_{\rm ctr}=r\langle H_r\rangle+\mathcal V(p,r,\bar z,g).
	\]

	Temporarily fix \(H_r\) as an independent input.
	At \(r=\tau=0\) the ellipse lies in the plane of slope \(L_p(z_0)^{-1}P\) through the origin.
	Hence \(\mathcal P_{\rm ctr}=\partial_{\bar z}\mathcal V=0\).
	In horizontal coordinates \(L_p(z_0)X\) the integrand is \(\mathscr A(p,z_0,D_Xu)\) and the plane is \(u=P\cdot X\).
	Linearizing gives
	\[
		\operatorname{tr}(BD_X^2\dot u)=0,\quad
		\dot u|_{S^1}=\dot g
		\quad\Longrightarrow\quad D_g\mathcal V[\dot g]=\mathcal L(\dot g).
	\]
	Dirichlet invertibility and uniqueness of the disk graph justify this linearization.
	At zero parameters we obtain
	\[
		\partial_\tau\mathcal P_{\rm ctr}=\mathcal L(G),\qquad
		\partial_r\mathcal P_{\rm ctr}[H_r]-\partial_r\mathcal P_{\rm ctr}[H_0]=\mathcal L(H_r-H_0)
	\]
	since \(\mathcal L(1)=1\).

	For the disk with boundary height \(w\), write \(q=p+rX,\ u(q)=w(q)+r^2V(X)\), \(V|_{S^1}=0\).
	Since \(D_q(u-w)=rD_XV\), \(D_q^2(u-w)=D_X^2V\), the equation \(H(u)=0\) at \(r=0\) becomes
	\[
		\operatorname{tr}(B D_X^2V)=H(w)(p),\qquad
		V(X)=\frac{(|X|^2-1)H(w)(p)}{2\operatorname{tr}B}.
	\]
	The rescaled equation extends in \(C^{k-2,\mu}\) to \(r=0\), with invertible Dirichlet linearization on \(C^{k,\mu}\).
	The nearby solution projects horizontally with derivative close to \(I\), hence coincides with the independent minimal graph by uniqueness.
	Since \(H_r=H_0+O(r)\), the coefficient of \(r\) is \(V(0)=P^0\).
	Thus
	\begin{equation}\label{eq:neckcenter}
		\mathcal P_{\rm ctr}=rP^0+\tau\mathcal L(G)+r\mathcal L(H_r-H_0)
		+O_*((r+\tau)^2).
	\end{equation}
	Taylor expansion at fixed \(H_r\) gives a sum of \(r^2,r\tau,\tau^2\) times analytic coefficients, also for the density.
	By \eqref{eq:neckjet}, the inputs \(z_0,P,D^2w(p),H_r,(H_r-H_0)/r\) are bounded through two \(p\) derivatives in the circle norm.
	Analyticity refers to these inputs.

	In the energy divided by \(C_n^2\), the last two terms of \eqref{eq:neckcenter} contribute \(O_*(\tau)\), since
	\[
		M_i r/C_n^2=c(1+v)/\tau,\qquad r/\tau=c/n.
	\]
	The translated Hessian contribution is exactly
	\begin{equation}\label{eq:translatedjet}
		\frac{(1+v)c^2}{n}\sum_{\sigma=\pm1}\sigma\mathcal L_\sigma(H_{\sigma,r}-H_{\sigma,0}).
	\end{equation}
	After separating \eqref{eq:translatedjet}, the coefficients in \eqref{eq:threeerrors} use \(H_{\sigma,r},H_{\sigma,0}\) without divided differences.
	These require second jets.
	The position test in Section~\ref{sec:cells} differentiates them once.

	Write \(O_{\rm an}(a)\) for \(a\) times a bounded analytic coefficient with the stated derivative and density bounds, termwise for sums.
	Since \(r=c\tau/n\), the shapes differ from the planar ellipses by \(O_{\rm an}(\tau)\).
	Near the centers,
	\[
		\begin{aligned}
			s-s_0&=O_{\rm an}(\tau),& \mathfrak c-\mathfrak c_0&=O_{\rm an}(\tau),\\
			D^2 U_\pm&=O_{\rm an}(\tau),& K(d)&=O_{\rm an}(\tau^2).
		\end{aligned}
	\]
	Indeed the disk values are analytic in the center, \(D^2U_\pm=0\) at planar data and \(K(d)\) is quadratic in \(\ell\), which vanishes there.
	These cancellations persist under differentiation since the \(\tau=0\) data remain planar and \(G_\pm\) occur with a factor \(\tau\).

	Put \(b_0=(1+v)/(2\pi c)\), so \(b=\tau b_0\) and
	\[
		bL=b_0\big[\beta_n+\tau(\log(2/b_0)-1+t_0)\big].
	\]
	The center equation obtained by differentiating \eqref{eq:neckpartial} and dividing by \(2b\) reads
	\[
		\widehat d+s=-\tfrac12(D_d\mathcal U(d)-D_d\mathcal U(0))
		+\frac{\rho}{b}D_d\mathfrak c(d,\varphi)
		-\tfrac b2 D_d K(d)+O_{\rm an}(\tau^2).
	\]
	The gradient difference is \(O_{\rm an}(\tau)\) by the preceding Hessian bound, and \(\rho/b=be^{-2t_0}/4\).
	Hence
	\[
		\widehat d+s=O_{\rm an}(\tau),\qquad
		d=-b_0\beta_n s_0+O_{\rm an}(\tau).
	\]
	In \eqref{eq:neckstationary} divided by \(b^2\), \(L|\widehat d+s|^2\) has a factor \(\tau\) since \(\tau L\) is bounded analytic.
	Also \(b^{-1}\mathcal U_2(d)\) is a quadratic form in \(d\) with bounded analytic coefficients by the integral Hessian formula.
	Thus its terms contain \(\tau\) or \(\beta_n^2\).

	Let \(\varphi_*\) maximize \(\mathfrak c(0,\varphi)\), and set \(f(t,\varphi)=At+\tfrac12 e^{-2t}\mathfrak c(0,\varphi)\).
	By the divided equations and \(Df(t_*,\varphi_*)=0\),
	\[
		\begin{aligned}
			(t_0-t_*,\varphi-\varphi_*)&=O_{\rm an}(\tau)+O_{\rm an}(\beta_n),\\
			f(t_0,\varphi)-f(t_*,\varphi_*)&=O_{\rm an}(\tau)+O_{\rm an}(\beta_n^2),\\
			\mathfrak c(d,\varphi)-\mathfrak c(0,\varphi)
			&=d\cdot\int_0^1D_d\mathfrak c(ud,\varphi)\,du .
		\end{aligned}
	\]
	Substitute the expansion of \(d\) above.
	Replacing \(A,\mathfrak c\) by \(A_0,\mathfrak c_0\) in the finite part costs \(O_{\rm an}(\tau)\).
	For the logarithmic part use
	\[
		\Lambda_{\rm ax}(A-A_0)=\Lambda_{\rm ax}\big(2s_0\cdot(s-s_0)+|s-s_0|^2\big),
		\qquad
		\tau\Lambda_{\rm ax}=\beta_n+\tau(\log(2/b_0)-1).
	\]
	As \(2\pi r^2b^2/C_n^2=(1+v)^2/(2\pi)\), this proves \eqref{eq:frozenneck} and \eqref{eq:threeerrors}.
	The last substitution for \(\tau\Lambda_{\rm ax}\) in the divided equations extends the coefficients to independent \(\tau,\beta_n\).

	To pass between the two expansions, use \(r^2/C_n=c^2/n\) and \(r\tau/C_n=c\).
	Subtracting \eqref{eq:localest} from \eqref{eq:frozenneck} gives
	\begin{equation}\label{eq:necktransfer}
		\begin{aligned}
			R_i^{\rm coarse}-R_i^{\rm fine}
			={}&(1+v)\sum_{\sigma=\pm1}\sigma
			\left(\frac{c^2}{n}P_\sigma^0+c\mathcal L_\sigma(G_\sigma)\right)\\
			&-\frac{(1+v)^2}{2\pi}
			\left[|s_0|^2(\Lambda_{\rm ax}+\tfrac12)
			+\tfrac12 A_0\log(\mathfrak c_0/A_0)\right].
		\end{aligned}
	\end{equation}
	By \eqref{eq:area}, the disk linearization and \(\langle G_\sigma\rangle=0\),
	\[
		\begin{aligned}
			P_+^0-P_-^0&=O_*(\delta_w),\qquad B_\sigma-I=O_*(\eta+\varepsilon_w),\\
			\mathcal L_\sigma(G_\sigma)&=(\mathcal L_\sigma-\av_\alpha)(G_\sigma)=O_*(\eta+\varepsilon_w),\\
			\mathfrak c_0-1&=O_*(\eta+\varepsilon_w),\qquad |s_0|^2=O_*(\varepsilon_w^2).
		\end{aligned}
	\]
	Since \(R_i^{\rm fine}=O_*(\tau\lambda)\) and the last line of \eqref{eq:necktransfer} is independent of the traces, this proves \eqref{eq:localest} and its trace refinement.
	For a unit \(C^{k+6}\) background variation, the integral inputs and \(\dot P_\sigma^0\) are bounded, and \(2s_0\cdot\dot s_0=O(\varepsilon_w)\), giving the asserted derivative bound.
\end{proof}

For a trace variation \(\chi\) on one rim,
\[
	C_n^2\dot Y=\tau h^2\langle\chi\rangle,\qquad
	C_n^2\dot G=(\tau h/c)(\chi-\langle\chi\rangle).
\]
The differentiated densities pair with \(L^2\) traces by Cauchy--Schwarz at every fixed order of circle regularity.
Conversely, for \(s'=n,n+1\),
\[
	\partial_\alpha G_\pm=
	\tau_n^{-1}D\psi_{s'}(p_i^0+r e)\cdot e' .
\]
Either one-sided trace gives the same tangential derivative.
Since \(r/\hat h_{s'}\le c\) and \(s'\hat h_{s'}\le 2\tau_n\), a bound \(C s'\hat h_{s'}\) for the \(C^{k-1,\mu}\) norm of the gradient in coordinates scaled by \(\hat h_{s'}\) gives a uniform \(C^{k,\mu}\) bound for \(G_\pm\) by its zero mean.

\subsection{The surface at a stationary point}

\begin{lemma}[Matching at the rims]\label{lem:matching}
	Fix \(C_*>0\).
	Suppose the data in \eqref{eq:graph} are stationary for \eqref{eq:action} under all the variations specified there, subject to the stated symmetries.
	Assume \(1/2\le M_i/C_n\le3/2\) and, on sheets \(s'=n,n+1\) incident to band \(n\),
	\[
		\begin{aligned}
			\norm{T_{s'}-\mathrm{id}}_{C^1}+\norm{w_{s'}}_{C^1}
			+\norm{\psi_{s'}}_\infty&\le\eps,\\
			\norm{w_{s'}}_{C^{k+1}}+\norm{G_+}_{k,\mu}+\norm{G_-}_{k,\mu}&\le C_*,\\
			\norm{D\psi_{s'}}_\infty+\norm{D(w_{n+1}-w_n)}_\infty&\le C_*\tau_n .
		\end{aligned}
	\]
	Here \(T_{s'}\) is smooth and is the prescribed translation near each incident disk.
	For sufficiently small \(\eps,\eta\) and sufficiently large \(J\), each filled disk is minimal and cancels the corresponding subtracted disk in the first variation.
	The annulus is a conformal harmonic immersion of axial flux \(M_i\), joining the exterior graphs smoothly.
	With
	\[
		Z_*=\tfrac12\langle(\mathcal G_+)_3+(\mathcal G_-)_3\rangle,\qquad
		\delta=\eps+\eta+r+\tau_n+b(1+\Lambda_{\rm ax})^2,
	\]
	we have in the frame of \eqref{eq:neckframe}
	\begin{equation}\label{eq:neckshape}
		Y=(b\cosh t\,e(\theta),Z_*+bt)+\mathcal E_Y,\qquad
		|\mathcal E_Y|+|D\mathcal E_Y|\le C\delta b\cosh t .
	\end{equation}
\end{lemma}

\begin{proof}
	With the average in \(\alpha\),
	\[
		g_\pm=(I-\av_\alpha)\int_0^1 Dw_\pm(p+ur e)\cdot e\,du+\tau_n G_\pm .
	\]
	Each angular term with two or more spatial derivatives carries \(r\).
	Bounding the order \(k\) H\"older seminorm of the background trace by its next derivative gives
	\[
		\|g_\pm\|_{k,\mu}\le C(\eps+\tau_n+r),\qquad
		\|Dz_{s'}\|_\infty\le C(\eps+\tau_n).
	\]
	Thus \eqref{eq:neckframe} allows Lemma~\ref{lem:neckvalue} uniformly in \(\bar z_\pm/r\).

	Sector rotation preserves the frame coordinates.
	Under the half-turn,
	\[
		(X,Z)\mapsto(-X,Z),\qquad d\mapsto-d,\qquad
		\gamma_\pm(\alpha)\mapsto\gamma_\pm(\alpha-\pi)+\pi .
	\]
	This preserves the angular means and \eqref{eq:neckconstraint}.
	By uniqueness the action is invariant under the group \(\mathcal G\) of Section~\ref{sec:setup}.
	Thus for every finite test \(V\),
	\[
		D\mathcal J_{\rm full}[V]
		=D\mathcal J_{\rm full}\left[(2R)^{-1}\sum_{g\in\mathcal G}gV\right]=0
	\]
	since the average descends to the quotient, including at fixed sites.

	By \eqref{eq:graph} we may prescribe each mass direction and each smooth rim trace independently.
	Extend these traces in disjoint collars before splitting off the mean.
	On finitely many sheets the height pairing is \(H^1\)-continuous by the area formula and the trace theorem.
	The trace map has a bounded right inverse in these collars, so the identity extends by density to \(H^{1/2}\) traces.
	To move both rims with fixed pulled back heights take
	\[
		\dot T_{s'}=\dot p_i\ \text{near the disk},\qquad
		\dot\psi_{s'}=-Dw_{s'}(T_{s'})\cdot\dot T_{s'} .
	\]
	For different extensions of this motion, \eqref{eq:extensionvelocity} applies with \(\Delta\dot\psi=-Dw(T)\cdot V\).
	At fixed reference correction it applies with \(\Delta\dot\psi=0\).
	Both differences give zero-trace tests.

	\emph{Disk subtraction.}
	Interior height tests leave the neck terms unchanged, so \(H(z_{s'})=0\) off the rims by \eqref{eq:area}.
	Transversality gives minimality of both the filled disks and the outer pieces.
	For \(q=p+rX,\ |X|\le1\), the rescaled horizontal projection of the filled disk has differential
	\[
		D_X\left(\frac{E_{\rm h}(p)^T}{r}
		\big(\Phi(q,z_{s'}(q))-S(p)\big)\right)
		=E_{\rm h}(p)^T\big(D_q\Phi+\mathbf n(q)Dz_{s'}(q)^T\big)
		=I+O(\eta+\eps+r+\tau_n).
	\]
	Segment integration gives injectivity and the common Jordan boundary \(X_\pm\) determines the projected domain.
	Strict monotonicity identifies the two minimal graphs at the stationary data.
	Thus for any common boundary velocity \(V\), with outward conormal \(\nu_{\rm out}\),
	\[
		\delta\operatorname{Area}_{\rm filled}
		=\int_{\partial D}V\cdot\nu_{\rm out}\,ds
		=\delta\operatorname{Area}_{\rm subtracted}.
	\]

	\emph{The flux and the rank of the annulus.}
	Since \(b=M_i/(2\pi r)\), the derivative of the physical neck energy in \(M_i\) is \(r(\Delta_3-2Lb)\).
	The derivatives of the solved parameters vanish from this formula by stationarity, and the constraint is independent of \(b\).
	We conclude that \(\Delta_3=2Lb\), or equivalently
	\[
		\langle(\mathcal G_\pm)_3\rangle_\theta
		=\mathfrak z_\pm+\langle Z_\pm\gamma_\pm'\rangle_\alpha
		= Z_*\pm bL .
	\]
	By \eqref{eq:neckflux} we may now use the original harmonic energy.
	The divided angular equation has a simple zero at \(\varphi=0\) for the two unit circles with \(b=\rho=0,\ d=0\).
	Analytic dependence of this zero and of the high modes gives
	\[
		|\varphi|+\sum_\pm\|\gamma_\pm-\mathrm{id}\|_{k,\mu}
		\le C(\eps+\eta+r+\tau_n+|d|+b+\rho)\le C'\delta .
	\]
	Here we used \eqref{eq:neckframe} and \eqref{eq:neckexp}.
	Successive differentiation of \(\gamma_\pm\circ\gamma_\pm^{-1}=\mathrm{id}\) at fixed data now gives
	\[
		\begin{aligned}
			\langle Y\rangle_\theta&=(td/L,Z_*+bt),\qquad (\cosh L)^{-1}=b(1+O(\delta)),\\
			\max_{a=\pm1}\|\gamma_\pm^{a}-\mathrm{id}\|_{k,\mu}
			&+\|\mathcal G_\pm-\langle\mathcal G_\pm\rangle-(e,0)\|_{k,\mu}\le C\delta .
		\end{aligned}
	\]
	The circular interpolation is \((\cosh t/\cosh L)e(\theta)\).
	Integrating by parts \(k\) times bounds the \(m\)-th Fourier coefficient of each boundary error by \(C\delta |m|^{-k}\) for \(m\ne0\).
	By \eqref{eq:neckinterpolation} the remaining nonzero modes and their first derivatives are bounded by
	\[
		C\delta\sum_{m\ne0}(1+|m|)|m|^{-k} e^{-|m|(L-|t|)}
		\le C\delta e^{-(L-|t|)}\le C'\delta b\cosh t .
	\]
	The series has the asserted bound since \(k\ge4\).
	Also \(|d|/L\le Cb\delta\) and \(|t|\le\cosh t\).
	This proves \eqref{eq:neckshape}.
	The model derivatives are orthogonal of length \(b\cosh t\), so the error preserves rank two.

	\emph{The horizontal multiplier.}
	Varying \(d\) leaves the single vector constraint
	\[
		\mathcal C=\sum_\pm\langle(\mathcal G_\pm)_{\rm h}\rangle_\theta=0 .
	\]
	Its differential is onto by the first harmonic calculation.
	Let \(B\in\R^2\) be the multiplier in \(\mathcal E-B\cdot\mathcal C\), with \(\mathcal E\) the normalized harmonic energy.
	At \(t=\pm L\) set \(P=\pm Y_t,\ T=Y_\theta\).
	At fixed \(\theta\), an angular variation induces \(-T\dot\gamma_\pm(\alpha)\).
	Testing in \(\alpha\) with the positive Jacobian \(\gamma_\pm'\) gives
	\begin{equation}\label{eq:neckangular}
		P\cdot T=B\cdot T_{\rm h}.
	\end{equation}
	The relative rotation is stationary and common rotation preserves both terms, so no constant is lost.
	By harmonicity
	\[
		Q=|Y_t|^2-|Y_\theta|^2-2iY_t\cdot Y_\theta,\qquad
		(\partial_t+i\partial_\theta)Q=0 .
	\]
	Periodicity makes \(\langle Q\rangle\) constant.
	By \eqref{eq:neckangular}, \(\langle\Im Q\rangle=0\).
	Linear rescaling of \(t\) at fixed ends gives
	\[
		0=\partial_L\mathcal E
		=-\frac1{2L}\int_{-L}^L\langle\Re Q\rangle\,dt=-\langle\Re Q\rangle ,
	\]
	since the interior variation vanishes by harmonicity.

	The imaginary boundary values of \(Q\) at \(t=\pm L\) are \(\mp2B\cdot e'(\theta)+O(\delta |B|)\) in \(C^{k-1,\mu}\) by \eqref{eq:neckangular}.
	The leading terms are the imaginary parts of the holomorphic function
	\[
		\frac{2}{\sinh L}\big(\cosh t\,B\cdot e(\theta)
		-i\sinh t\,B\cdot e'(\theta)\big).
	\]
	Its real part is \(2\coth L\,B\cdot e\) at both ends.
	For the residual \(u+iv'\), extend \(v'\) by \eqref{eq:neckinterpolation} and use
	\[
		u_m=-\partial_t v'_m/(im),\qquad m\ne0 .
	\]
	The boundary multipliers have moduli \(\coth(2|m|L),\operatorname{csch}(2|m|L)\), uniformly bounded for \(L\ge1\).
	Absolute summation gives on both rims
	\begin{equation}\label{eq:neckhopf}
		\Re Q=2B\cdot e(\theta)+O((\delta+e^{-2L})|B|).
	\end{equation}

	For the outer graph's outward unit conormal \(\nu_{\rm out}\) write
	\[
		P_0=-|T|\nu_{\rm out},\qquad F=P-P_0
	\]
	in the local frame (Figure~\ref{fig:variation}).
	Thus \(F\) gives the combined boundary variation.
	With \({\rm exp}\) denoting differentiation at fixed angles and modulus,
	\[
		\dot{\mathcal E}=\dot{\mathcal E}_{\rm exp}
		-B\cdot\dot{\mathcal C}_{\rm exp}.
	\]
	Indeed the full derivative of \(\mathcal C\) vanishes, and the derivatives of the solved parameters drop out of the Lagrangian \(\mathcal E-B\cdot\mathcal C\).
	At fixed center and frame the resulting density for the two pieces together is \(F-(B,0)\).
	Set \(\nu=E(p)^T\mathbf n(q)\).
	Variation of graph height in each rim, followed by \eqref{eq:neckangular} and \(|P_0|=|T|\), gives
	\[
		(F-(B,0))\cdot\nu=0,\qquad
		F\cdot T=B\cdot T_{\rm h},\qquad
		F\cdot(P+P_0)=\Re Q .
	\]
	By \eqref{eq:neckshape} and the slope bound, the three rows are
	\[
		\nu=e_3+O(\delta),\qquad T=(e',0)+O(\delta),\qquad P+P_0=(2e,0)+O(\delta)
	\]
	since \(\nu_{\rm out}\) points into the hole.
	The matrix is uniformly invertible.
	Subtracting its product with \((B,0)\) and using \eqref{eq:neckhopf} gives
	\[
		F=(B,0)+O((\delta+e^{-2L})|B|).
	\]

	For the remaining two variations write \(X^{\rm phys}_\pm\) for the actual boundary points in \(\R^3\) at the chosen parameters.
	Move \(p\) with the pulled back heights fixed.
	Then \(\dot X^{\rm phys}_\pm=D_q\Phi(q,z_\pm(q))\dot p\).

	The explicit derivative of the horizontal constraint is bounded independently of the ratio of the height to the radius.
	Indeed, at fixed pulled back height \(z_\pm=z_\pm(p+r e(\alpha))\), its terms before taking the means are
	\[
		X_\pm(\alpha)=E_{\rm h}(p)^T\int_0^1D_q\Phi(p+ur e,z_\pm)e\,du,
	\]
	since \(E_{\rm h}(p)^T(\Phi(p,z_\pm)-S(p))=0\).
	Differentiating this formula, including the frame, gives \(|\dot{\mathcal C}_{\rm exp}|\le C|\dot p|\) by the uniform bounds on the first two spatial derivatives.

	Rigid changes of the frame and origin leave the original harmonic energy unchanged.
	Restoring the physical scale and ignoring the common area normalization, stationarity gives
	\[
		\begin{aligned}
			0&=r\sum_\pm\int_0^{2\pi}
			(E(p)F)\cdot\dot X_\pm^{\rm phys}\,d\theta
			-2\pi r^2 B\cdot\dot{\mathcal C}_{\rm exp}\\
			&=4\pi r B\cdot\dot p+O(r(\delta+e^{-2L})|B||\dot p|),
		\end{aligned}
	\]
	where \(E(p)^T\dot X_\pm^{\rm phys}=(\dot p,0)+O(\delta|\dot p|)\).
	The two rims have the same velocity to leading order.
	Taking \(\dot p=B\) gives \(B=0\), hence \(F=0\).
	Since \(\Im Q=0\) at the ends and \(\langle Q\rangle=0\), we have \(Q=0\).
	Thus the annulus is a conformal minimal immersion with
	\[
		r\int_0^{2\pi}(Y_t)_3\,d\theta=2\pi rb=M_i,\qquad
		P/|T|=-\nu_{\rm out}.
	\]

	By \eqref{eq:neckshape} the pieces are graphs on opposite sides of the rim.
	Their common tangent and opposite conormals give matching gradients and cancellation of the boundary variations.
	The resulting \(C^{1,\mu}\) weak minimal graph is smooth by interior elliptic regularity.
\end{proof}

\begin{proposition}\label{prop:geo}
	Under the hypotheses of Lemma~\ref{lem:matching} the full graphs are strictly ordered.
	For every fixed \(C_0\) and every \(q\) within \(C_0h_n\) of the center \(p_i\) one has
	\begin{equation}\label{eq:neckgap}
		z_{n+1}(q)-z_n(q)=2a_i A_i\log(2r_n/a_i)+O_{C_0}(a_i),
	\end{equation}
	where \(A_i\) is the value of \(A\) at that neck.
	In particular the separation is comparable to \(b_n\) everywhere.
	After the disks are removed, the harmonic annuli join the outer graphs smoothly to form a minimal immersion with no self-intersections on the full torus of periods \(2\pi R,2\pi\).
	Each annulus lies over its closed coordinate disk and its tube height \(z\) satisfies
	\begin{equation}\label{eq:neckconfine}
		z_n(q)\le z\le z_{n+1}(q),
	\end{equation}
	with strict inequalities in the interior of the annulus.
\end{proposition}

\begin{proof}
	\emph{Separation of the filled graphs.}
	Let \(\gamma_\pm^0\) be the disk angles at the solved \(d,\varphi\) and \(b=\rho=0\).
	By Lemma~\ref{lem:angles}, \(\|\gamma_\pm-\gamma_\pm^0\|_{k,\mu}\le C(b+\rho)=O(b)\).
	The disk mean formula and the mass equation therefore give
	\[
		\bar z_\pm+rU_\pm(\pm d)=rZ_*\pm a_i L+O(a_i).
	\]
	Since \(z_\pm(p)=\bar z_\pm+rU_\pm(0)\), Taylor expansion using \(d=-bLs+O(b^2(1+\Lambda_{\rm ax})^2)\) and \(r|d|^2=O(a_i)\) yields
	\[
		z_\pm(p)=rZ_*\pm a_i L(1+DU_\pm(0)\cdot s)+O(a_i).
	\]
	Subtracting gives \(2a_i A_i\Lambda_{\rm ax}+O(a_i)\) since \(DU_+(0)+DU_-(0)=2s\) and \(L=\Lambda_{\rm ax}+O(1)\).
	The full graphs are Lipschitz across their circles, since their values agree from the two sides and their piecewise gradients are bounded.
	In physical coordinates the hypotheses give
	\[
		\norm{D(z_{n+1}-z_n)}_\infty
		\le \norm{D(w_{n+1}-w_n)}_\infty+
		\sum_{s'=n,n+1}\norm{DT_{s'}^{-1}}_\infty\norm{D\psi_{s'}}_\infty
		\le C\tau_n.
	\]
	On a path of length \(O(h_n)\) the change of their difference is consequently \(O(h_n\tau_n)=O(a_i)\).
	This proves \eqref{eq:neckgap}.
	The centers of the band cover the parameter torus to distance \(O(h_n)\) by applying \(T_n\) to the reference covering.
	Since \(A_i\ge1,\ \Lambda_{\rm ax}=\lambda_n+O_c(1)\) and \(\inf_n\lambda_n\to\infty\) with \(J\), the full graphs are strictly ordered with the stated separation.

	\emph{Embeddedness of an annulus.}
	By \eqref{eq:neckframe} and \eqref{eq:neckshape}, \(r|Z_*|\le C(\eps+r)\), \(rbL=O(a_i\Lambda_{\rm ax})\), so the annulus lies in the tube.
	Write \(Q_{\rm h}=(q-p)/r\).
	For \(S(p)+E_{\rm h}(p)X+Z\mathbf n(p)\), expansion about the central normal line gives
	\[
		q=p+L_p(Z)^{-1}X+O(|X|^2),\qquad z=Z+O(|X|^2),
	\]
	since the horizontal derivative of the height vanishes on the line.
	The remainders have \(X\) derivatives of order \(O(|X|)\) and \(Z\) derivatives of order \(O(|X|^2)\), by the uniform bounds for the tubular coordinates.
	Thus
	\[
		Q_{\rm h}=b\cosh t\, e(\theta)+O(\delta b\cosh t)
	\]
	with the same derivative error, since
	\[
		L_p(Z)^{-1}=I+O(\eta+|Z|),\qquad |X|+|DX|+|DZ|\le Crb\cosh t\le C'r.
	\]
	Writing \(Q_{\rm h}=\varrho e(\alpha)\) on \(|t|\ge1\), we obtain
	\[
		\alpha_\theta=1+O(\delta),\quad \alpha_t=O(\delta),\quad
		\left.\partial_{|t|}\varrho\right|_{\alpha}
		=b\sinh |t|+O(\delta b\cosh t)>0 .
	\]
	The angle has degree one by closeness to the circle.
	Each half in this range projects injectively up to its outer circle of radius \(r\).
	The smallest singular value of the projection differential is bounded below by \(c'rb\cosh t\), since \(\sinh |t|/\cosh t\ge\tanh 1\), giving a uniform slope bound.
	For \(|t|\le1\) the projected radius is \(O(a_i)<r\).
	Thus only the two rims reach the boundary of the coordinate disk.

	Fix \(K_0>\cosh 2\).
	If \(|q-p|\le K_0a_i\), then \(|t|\le T_0=\operatorname{arcosh}(2K_0)\).
	On this fixed cylinder \eqref{eq:neckshape} gives
	\[
		b^{-1}\big(Y-(0,0,Z_*)\big)
		=(\cosh t\,e,t)+O_{C^1,K_0}(\delta).
	\]
	Thus the waist is embedded by \(C^1\) stability of embeddings on the fixed compact cylinder.
	At \(|q-p|=K_0a_i\),
	\[
		t_\pm=\pm\operatorname{arcosh}(K_0)+O_{K_0}(\delta),\qquad
		z=rZ_*+a_i t_\pm+O_{K_0}(\delta a_i+a_i^2),
	\]
	so the upper branch is strictly higher.

	\emph{Comparison with the filled disks.}
	Over \(|q-p|\le K_0a_i\), the annulus has height \(rZ_*+O_{K_0}(a_i)\) by \eqref{eq:neckshape} and the tubular expansion.
	The filled graphs have heights \(rZ_*\pm a_iL+O_{K_0}(a_i+\delta^2a_iL)\) there by the center estimates and their slope bounds.
	For small \(\delta\) and large \(\inf L\) the central part lies strictly between them.

	On \(K_0a_i\le|q-p|\le r\) denote the two branches by \(u_\pm\).
	On both boundary circles
	\[
		z_n\le u_-\le u_+\le z_{n+1},
	\]
	strictly on the inner circle.
	For consecutive \(u,v\) test the difference of \eqref{eq:area} with \(v'=(u-v)^+\).
	Along the segment between graphs, bounded slopes give \(\mathscr A_{PP}\ge c'I\) and bounded mixed and height derivatives.
	Thus
	\[
		c'\int |Dv'|^2\le C\int\big(|v'||Dv'|+(v')^2\big).
	\]
	Extension by zero across the inner disk gives, uniformly in the radii ratio,
	\[
		\|v'\|_2\le Cr\|Dv'\|_2,\qquad c'\|Dv'\|_2^2\le C(r+r^2)\|Dv'\|_2^2.
	\]
	Hence \(v'=0\) for small \(r\).
	By the interior tangency principle for minimal surfaces the contact set is open and closed, hence empty by strict inner order.
	This proves injectivity and \eqref{eq:neckconfine}.

	For equal or consecutive bands the projected disks are disjoint under the common incident sheet map.
	For \(m\ge n+2\), \eqref{eq:neckconfine} and \(z_{n+1}<z_m\) separate bands \(n,m\), and likewise the nonincident sheets.
	Incident exterior graphs meet the annulus only at the rims.
	These comparisons descend through all sector identifications.
\end{proof}

\section{The Green function and the square lattice}\label{sec:symbols}

We compute the interaction obtained by eliminating the mean-zero graph variables (Lemmas~\ref{lem:circleenergy} and~\ref{lem:repflat}).
At a change of mesh, each coarse frequency gives rise to two fine frequencies.
Lemma~\ref{lem:multiplier} gives the estimates for the resulting \(3\times3\) matrix.

\subsection{The second variation of the interaction}

Let \(G\) be the Green function on \(\T\) with
\begin{equation}\label{eq:green}
	\Delta G=2\pi(\delta_0-|\T|^{-1}),\qquad \int_\T G=0 .
\end{equation}
We use the same convention with the appropriate area on other tori.
We use area averages for Fourier coefficients and total mass for convolution, so \(G*\) has multiplier \(-2\pi/|\kappa|^2\) at \(\kappa\ne0\).
In this section and the next we suppress the superscript \({\rm a}\) on the arrays of site displacements \(u_n\) and relative mass increments \(v_n\).
Put
\[
	\nu_n=h_n^2\sum_{p\in P_n}(1+v_{np})\delta_{p+u_{np}},\qquad
	\mathcal Q(\sigma)=\frac{1}{2|\T|}\langle \sigma,G*\sigma\rangle .
\]
Take \(u_n\) odd and \(v_n\) even of mean zero.
In the diagonal contribution at a site of band \(n\) we use the limit of \(G(z)-\log(|z|/r_n)\) at zero.
The diagonal convention agrees with circle averaging up to a term which will be evaluated in Section~\ref{sec:repair}.
With \(\nu_0=0\) we have, on finitely supported variations,
\begin{equation}\label{eq:telescoping}
	\sum_{n\ge0} \mathcal Q((n+1)\nu_{n+1}-n\nu_n)
	\equiv\sum_{n\ge1}\omega_n \mathcal Q(\nu_{n+1}-\nu_n).
\end{equation}
Indeed \(\omega_{n-1}+\omega_n=2n^2\), so truncation at \(K\) leaves just \((K+1)\mathcal Q(\nu_{K+1})\) as the difference.

At the undeformed arrays, each term on the right is stationary under these variations.
Reflection in any site preserves the two arrays, so all position forces vanish.
The regular potentials agree on each band by translation, using also a quarter-turn about a coarse point to exchange the two fine cosets at a transition.

Put \(d=h_n\), \(\theta=\theta_{j(n)}\) and use the coarse coordinates \(z=d^{-1}e^{-i\theta}p\).
Then
\[
	\Gamma=(2\pi/d)e^{-i\theta}\Lambda\subset\Lambda,\qquad
	\Omega=\C/\Gamma,\qquad N=|\Omega|=|\T|/d^2 .
\]
The inclusion follows from the integral initial period and the Gaussian integer ratios of old to new generators.
By \eqref{eq:green}, \(G_\Omega(z)=G(de^{i\theta}z)\), with regularizing radius \(r_{n(i)}/d\).
In the frame of this lattice keep the physical displacement \(\delta_i\).
The path of positions and signed masses is
\[
	z_i+t\delta_i/d,\qquad d^2 Q_i^0(1+tv_i),\qquad
	Q_i^0=s_i(h_{n(i)}/d)^2,\quad s_i=\pm1.
\]
The position Hessian of \(\mathcal Q(\nu_{n+1}-\nu_n)\) thus has prefactor \(d^4d^{-2}/|\T|=1/N\).
With our Fourier averages, the sum over the \(N\) coarse cells cancels this factor.
The signs may be reversed simultaneously.
At a transition take \(\alpha_{\rm f}=(1+i)/2\).
Conjugation gives the other ratio.

The period lattice \(\Gamma\) is square.
For \(z\notin\Gamma\) and a horizontal vector \(h\in\C\), we have
\[
	d(G_x-iG_y)_z(h)=-\wp_\Gamma(z)h-\frac{\pi}{|\Omega|}\bar h.
\]
This follows from \eqref{eq:green}, since \(\partial_z(G_x-iG_y)+\wp_\Gamma\) is elliptic without poles and changes sign under a quarter-turn.
Write \(z_j\) for the scaled sites and \(\delta_j\) for their displacements in the above convention.
Neutrality and the vanishing of the mean displacement on each band give
\[
	\sum_{j<k}Q_j^0Q_k^0|\delta_j-\delta_k|^2
	=\Big(\sum_jQ_j^0\Big)\sum_jQ_j^0|\delta_j|^2
	-\Big|\sum_jQ_j^0\delta_j\Big|^2=0.
\]
The regular self-interaction is translation invariant.
Consequently, before division by the number of cells, the second variation of this pair is
\begin{equation}\label{eq:pairwp}
	-\Re\sum_{j<k}Q_j^0Q_k^0\wp_\Gamma(z_j-z_k)(\delta_j-\delta_k)^2.
\end{equation}
In particular each unordered pair occurs once.

\subsection{Fourier decomposition and the endpoint matrix}

For \(\xi=(x,y)\in[-\pi,\pi]^2\), put \(r=\max(|x|,|y|)\).
For \(a,b\in\{0,1\}\) define
\[
	S_{ab}(\xi)=
	\sum_{\substack{m\in\Z+a/2\\ n\in\Z+b/2}}'
	\frac{e^{i(mx+ny)}}{(m+in)^2},
	\quad
	(A,B_x,B_y,B_d)=(S_{00},S_{10},S_{01},S_{11}),
\]
where the prime omits the origin and the subscript \(d\) indicates the diagonal half-period.
The sums are taken over symmetric squares.
We first identify these sums with the multipliers on the finite torus.
Put \(K(z)=z^{-2}\) for \(z\ne0\) and \(K(0)=0\).
For a nontrivial character \(\chi(z)=e^{i\xi\cdot z}\) choose a unit lattice vector \(e\) with \(\chi(e)\ne1\).
On \(h+\Lambda\), \(h=(a+ib)/2\), we have
\[
	(1-\chi(e))S_{ab}(\xi)
	=\sum_{z\in h+\Lambda}\chi(z)\big(K(z)-K(z-e)\big).
\]
The summand is \(O(|z|^{-3})\) and the boundary strip costs \(O(R^{-1})\) for squares of radius \(R\).
This gives local uniform convergence off the trivial character, with the same limit for rotated squares.
When \(\chi|_\Gamma=1\), grouping by cosets gives
\[
	S_{ab}(\xi)=\sum_{z\in(h+\Lambda)/\Gamma}'\chi(z)\wp_\Gamma(z).
\]
Indeed \(\sum_{\gamma\in\Gamma} K(\gamma)=0\) by quarter-turn symmetry in each centered square.
Subtracting \(K(\gamma)\) from \(K(z+\gamma)\) makes the tail absolutely summable.
The zero coset contributes zero.
This last argument applies also at \(\xi=0\).
At the trivial character the four values are \(0,E,-E,0\), where \(E=\wp_\Lambda(1/2)\).
We take the Fourier phase at each site, including its translation.
For offsets \(a_\alpha\) and signed masses \(\sigma_\alpha\) in coarse units, let \(S_{\alpha\gamma}\) denote the sum on \(a_\alpha-a_\gamma+\Lambda\).
In each real Fourier component \(U_\alpha\in\C\) of the displacement, \eqref{eq:pairwp} gives
\[
	\Re\sum_{\alpha,\gamma}\sigma_\alpha\sigma_\gamma
	\left(S_{\alpha\gamma}(\xi)U_\alpha U_\gamma
	-S_{\alpha\gamma}(0)U_\alpha^2\right).
\]
Pairing opposite offsets gives cosines. Thus the real and imaginary parts of a Fourier amplitude in \(\C^2\) give two copies of this form.
In either copy identify a horizontal vector \((v_1,v_2)\) with \(v_1+iv_2\).
A complex symmetric matrix \(M\) then represents the real form \(\Re(z^{\mathsf T}Mz)\), whose operator is \(z\mapsto\overline{Mz}\).
In particular its least singular value is that of \(M\).
The reality condition on the Fourier amplitudes will be imposed after inversion.
The masses are \((-1,1)\) on ordinary pairs and \((-1,1/2,1/2)\) at transitions.

For \(r>0\), the matrix of \eqref{eq:pairwp} for an ordinary pair shifted by \(1/2\) is
\[
	\begin{pmatrix}
		D&-B_x\\
		-B_x&D
	\end{pmatrix},
	\qquad D=A+E.
\]
At a transition use offsets \(0,1/2,i/2\), with displacements \(u,w_1,w_2\).
The coarse diagonal is \(A\) and the mixed entries are \(-B_x/2,-B_y/2\).
The fine block is
\[
	\frac14
	\begin{pmatrix}
		A&B_d\\
		B_d&A
	\end{pmatrix}
	+\frac12
	\begin{pmatrix}
		E&0\\
		0&-E
	\end{pmatrix},
\]
since the positional sum on the diagonal half-period vanishes.
In the variables \(u,w_\pm=(w_1\pm w_2)/2\) this gives
\[
	M_0=
	\begin{pmatrix}
		A&-U&-V\\
		-U&P&E\\
		-V&E&Q
	\end{pmatrix},
	\qquad
	\begin{aligned}
		P&=(A+B_d)/2,& Q&=(A-B_d)/2,\\
		U&=(B_x+B_y)/2,& V&=(B_x-B_y)/2.
	\end{aligned}
\]

The two extensions of the coarse character to \(\alpha_{\rm f}\Lambda\), in fine coordinates, have frequencies
\[
	\xi_+=((x+y)/2,(y-x)/2),\qquad
	\xi_-=\xi_++(\pi,\pi)\pmod{2\pi}.
\]
The extra coarse frequency \((0,2\pi)\) has signs \(+,-\) at \(1/2,i/2\).
Thus the main and folded amplitudes are \(w_+,w_-\), respectively.
On each fine band translation by \(\alpha_{\rm f}\) makes these branches orthogonal.
For \(z\in b+\Lambda\) and \(m\in\Z^2\),
\[
	e^{i(\zeta+2\pi m)\cdot z}=e^{2\pi i m\cdot b}e^{i\zeta\cdot z},
	\qquad B_x(\zeta+2\pi m)=(-1)^{m_1}B_x(\zeta).
\]
Normalize phases at the first fine band.
On successive ordinary bands the ratio of the phase factors is \((-1)^{m_1}\), cancelling the change in \(B_x\).

Choose the representatives of \(\xi_\pm\) in \([-\pi,\pi]^2\).
Since the absolute components of \(\xi_+\) sum to \(r\),
\[
	r/2\le\|\xi_+\|_\infty\le r,\qquad \|\xi_-\|_\infty\ge\pi/2.
\]
In coarse coordinates the multiplier of each ordinary fine matrix is \(2(1/2)^2\alpha_{\rm f}^{-2}=-i\), from the number of sites, the two masses and the kernel in \eqref{eq:pairwp}.

For \(q=|\xi|>0\), put
\[
    Z=Z(\xi)=\sqrt{D^2-B_x^2}.
\]
We use square roots with positive real part. Lemma~\ref{lem:multiplier} justifies this choice.
With the factor \(-i\) on the fine lattice, define
\begin{equation}\label{eq:matrix}
	M=
	\begin{pmatrix}
		A+Z&-U&-V\\
		-U&P-iZ(\xi_+)&E\\
		-V&E&Q-iZ(\xi_-)
	\end{pmatrix}.
\end{equation}

In Section~\ref{sec:flat} we obtain \(M\) by eliminating the interiors of three half-chains with a common edge weight.
The estimates below are independent of the period lattice.

\begin{lemma}\label{lem:multiplier}
    Let \(0<r=\|\xi\|_\infty\le\pi\) and \(q=|\xi|\).
    Then \(2\pi<E<7\), the three roots \(Z(\xi),Z(\xi_\pm)\) are well defined and \(|\Im Z|\le(\Re Z)/6\).
    The entries of \(M\) are uniformly bounded.
    For some absolute constants \(c_0,C>0\) we have
\begin{equation}\label{eq:lattice}
	\begin{aligned}
		\Re(D-B_x)&\ge c_0 q^2,& \Re(D+B_x)&\ge c_0,\\
		\Re(Z^2)&\ge c_0 q^2,& \Re(D\overline Z)&\ge c_0 q,\\
		|Z|+|Z(\xi_+)|&\le Cq,& |\det M|&\ge c_0 q.
	\end{aligned}
\end{equation}
    Put \(T=-\pi e^{-2i\arg(x+iy)}\).
    As \(q\to0\), uniformly in direction,
\[
	(A,B_x,B_y,B_d)=(T,T+E,T-E,T)+O(q^2).
\]
    For sufficiently small \(q>0\),
\begin{equation}\label{eq:cone}
	\Re(D-B_x)-|\Im(D-B_x)|\ge c_0 q^2 .
\end{equation}
\end{lemma}

\subsection{Half-period identities and summation by rows}

We begin the proof of Lemma~\ref{lem:multiplier} by expressing \(Z^2\) as an absolutely convergent series.
Write \(\chi(\nu)=e^{i\xi\cdot\nu}\). For \(0<\|\xi\|_\infty\le\pi\) put
\[
    L_\xi(z)=\sum_{\nu\in\Lambda}\frac{\chi(\nu)}{(z-\nu)^2}.
\]
The first difference argument used for \(S_{ab}\) gives locally uniform convergence off \(\Lambda\) and
\(L_\xi(z+\nu)=\chi(\nu)L_\xi(z)\).
At zero the Laurent expansion starts with
\[
    L_\xi(z)=z^{-2}+A+c_1(\xi)z+c_2(\xi)z^2+O(z^3),
    \qquad c_2(\xi)=3\sum_{\nu\in\Lambda\setminus\{0\}}\frac{\chi(\nu)}{\nu^4}.
\]
For \(\xi=0\) take \(L_0=\wp_\Lambda\), with the same formula for \(c_2(0)\).
The elliptic function
\[
    (\wp_\Lambda(z)+A)^2-L_\xi(z)L_\xi(-z)
\]
has no pole. Its constant value is \(2(c_2(0)-c_2(\xi))\).
For \(h=(a+ib)/2\notin\Lambda\), the equality \(h+\Lambda=-h+\Lambda\) gives \(L_\xi(\pm h)=e^{\pm i\xi\cdot h}S_{ab}(\xi)\).
Evaluating at the three half-periods gives
\begin{equation}\label{eq:latperiod}
    \begin{aligned}
        \mathscr W(\xi)&:=D^2-B_x^2=(A-E)^2-B_y^2=A^2-B_d^2\\
        &=6\sum_{\nu\in\Lambda\setminus\{0\}}\frac{1-\cos(\xi\cdot\nu)}{\nu^4}.
    \end{aligned}
\end{equation}
The series converges absolutely and uniformly, with \(\mathscr W(0)=0\).

Split \(\alpha_{\rm f}\Lambda\) into \(\Lambda\) and \(\alpha_{\rm f}+\Lambda\).
The two fine characters agree on the first coset and differ by a sign on the second.
Translation by \(1/2\) gives the cosets of \(1/2\) and \(i/2\). In fine coordinates the translation is by \((1-i)/2\), on which the extra phase is one.
Since \(\alpha_{\rm f}^{-2}/2=-i\), before reducing \(\xi_-\) modulo \(2\pi\) we get
\[
    P=-iA(\xi_+),\quad Q=-iA(\xi_-),\qquad
    U=-iB_d(\xi_+),\quad V=-iB_d(\xi_-).
\]
Reduction may change the signs in the last two identities. Taking squares and using \eqref{eq:latperiod} gives
\begin{equation}\label{eq:latfine}
    \begin{aligned}
        4PQ&=\mathscr W,\qquad UV=EA,\qquad
        U^2=P^2+\mathscr W(\xi_+),\quad V^2=Q^2+\mathscr W(\xi_-),\\
        \mathscr W(\xi_+)+\mathscr W(\xi_-)&=E^2-\mathscr W/2 .
    \end{aligned}
\end{equation}
Indeed, \(U^2+V^2=A^2+E^2-\mathscr W\) and \(P^2+Q^2=A^2-\mathscr W/2\).
Letting \(\xi\to0\) gives \(\mathscr W(\pi,\pi)=E^2\).

We next sum along the horizontal rows of \(\Lambda\).
For \(0<x\le\pi\) put
\[
    p_\ell=x-2\pi\ell,\qquad
    F_\ell(y)=\frac1{\exp(|p_\ell|+iy\,\operatorname{sgn}p_\ell)-1}.
\]
For \(a=0,1\) and \(c_0'=\pi^2/3,\ c_1'=\pi^2\) we have
\begin{equation}\label{eq:latrows}
    S_{a0}(x,y)=c_a'-\pi x+(1-a)x^2/2
        -2\pi\sum_{\ell\in\Z}(-1)^{a\ell}|p_\ell|F_\ell(y).
\end{equation}
To justify the change in the order of summation, take the horizontal difference \(K(\nu)-K(\nu-1)\).
It is absolutely summable and gives the factor \(1-e^{ix}\ne0\) on each row.
For the row at height zero use
\(\sum_{m\ne0}e^{imx}/m^2=\pi^2/3-\pi x+x^2/2\) on \([0,2\pi]\).
Four times this series at \(x/2\) minus the original series gives the half-integer row.
For \(n\ne0\), integration by residues gives
\[
    \int_\R\frac{e^{ipt}}{(t+in)^2}\,dt
    =-2\pi|p|e^{-|np|}\mathbf 1_{\{np<0\}} .
\]
Poisson summation on \(\Z+a/2\) gives the frequencies \(p_\ell\) with signs \((-1)^{a\ell}\).
Summing the resulting geometric series in \(n\) gives \eqref{eq:latrows}.
Applying the same calculation to \eqref{eq:latperiod} gives
\begin{equation}\label{eq:latfour}
    \mathscr W(x,y)-\mathscr W(x,0)
    =2\pi\sum_{\ell\in\Z}|p_\ell|^3\big(F_\ell(0)-F_\ell(y)\big).
\end{equation}
Here we used \(6(t+in)^{-4}=\partial_t^2(t+in)^{-2}\), and the row at \(n=0\) cancels.

Put \(z=x+iy\). In \eqref{eq:latrows} the term with \(\ell=0\) is
\(-2\pi x/z+\pi x+O(q^2)\).
The other terms, paired at \(\ell,-\ell\), are smooth and even under \((x,y)\mapsto(-x,-y)\) near zero, with normally convergent derivatives.
The linear term \(\pi x\) cancels in both row sums. Thus
\[
    A=C_A-2\pi x/z+O(q^2),\qquad
    B_x=C_B-2\pi x/z+O(q^2)
\]
with real constants. On \(y=x\), \(A\) is purely imaginary, so \(C_A=\pi\).
Along this diagonal \(A\to i\pi\) and \(\mathscr W\to0\).
Taking imaginary parts in \(B_x^2=(A+E)^2-\mathscr W\) gives \(C_B=\pi+E\).
Since \(\pi-2\pi x/z=T\), this proves the two expansions for \(x>0\).
The identities \(S_{ab}(-\xi)=S_{ab}(\xi)\) and \(S_{ab}(y,x)=-\overline{S_{ba}(x,y)}\) now give \(B_y=T-E+O(q^2)\) and cover all directions by continuity off the origin.
Near \((\pi,\pi)\), \(A\) is smooth by \eqref{eq:latrows}, even about that point by periodicity and zero there by a quarter-turn.
Hence \(Q=-iA(\xi_-)=O(q^2)\) and \(B_d=A-2Q=T+O(q^2)\).

Taking the difference \(B_x-A\) in \eqref{eq:latrows} at \(y=0\) gives, as \(x\downarrow0\),
\[
    E=\pi^2\left(\frac23+16\sum_{\substack{m\ge1\\m\ {\rm odd}}}\frac{m}{e^{2\pi m}-1}\right).
\]
The sum is at most \(d/(1-d)^3\), where \(d=e^{-2\pi}<1/500\).
It follows that \(2\pi<E<7\).

\subsection{Estimates for an ordinary pair}

\begin{lemma}\label{lem:latsector}
    For \(H_{\rm lat}(r)=64\pi^4e^{-2\pi}\sin^2(r/2)\) we have
    \begin{equation}\label{eq:latsector}
        H_{\rm lat}(r)\le\Re \mathscr W\le E^2,\qquad
        |\Im \mathscr W|\le H_{\rm lat}(r)/3,\qquad
        xy(x^2-y^2)\Im \mathscr W\ge0.
    \end{equation}
    The function \(\Re \mathscr W\) is nondecreasing in each of \(|x|,|y|\).
    Off the origin, \(\Re A\) has the sign of \(y^2-x^2\) and \(|\Re A|\le E/2\).
    In the interior of the square \(\Im A\) has the sign of \(xy\).
\end{lemma}

\begin{proof}
    For \(t=e^{-|p_\ell|}\) we have
    \[
        \Re(F_\ell(0)-F_\ell(y))
        =\frac{t(1+t)(1-\cos y)}{(1-t)(1-2t\cos y+t^2)}
        \ge t(1-\cos y).
    \]
    This is strictly increasing in \(|y|\) on \([0,\pi]\).
    In \eqref{eq:latfour} the term with \(\ell=0\) is \(O(x^2)\) uniformly in \(y\) as \(x\downarrow0\).
    Interchanging the axes conjugates \(\mathscr W\) by \eqref{eq:latperiod}.
    Hence \(\mathscr W(0,r)\le\Re \mathscr W\le \mathscr W(\pi,\pi)\).
    At \((0,r)\) keep just \(p_\ell=\pm2\pi\) to obtain the lower bound.

    Similarly, \(\Re A\) increases with \(|y|\) by \eqref{eq:latrows} and decreases with \(|x|\) by symmetry.
    It vanishes on the diagonals.
    At \((\pi,0)\) we have \(B_x=B_d=0\) by pairing opposite half-integers.
    Hence \(A(\pi,0)=-E/2\) by \eqref{eq:latperiod}.
    To determine the sign of \(\Im A\), take \(0<y\le x<\pi\). Then
    \[
        \Im A(x,y)=\pi\sin y\sum_\ell\frac{p_\ell}{\cosh p_\ell-\cos y}>0.
    \]
    Pair \(2m\pi+x\) with \(x-2(m+1)\pi\), \(m\ge0\).
    The function \(v/(\cosh v-\cos y)\) decreases for \(v\ge x\), since \(v\sinh v-\cosh v\) increases and \(x\sinh x-\cosh x+\cos x>0\) by differentiation.
    Reflection in either axis conjugates \(A\), and interchange preserves \(\Im A\).

    For \(0<y<x<\pi\) put \(g(v)=v^3/\big((\cosh v-\cos x)(\cosh v-\cos y)\big)\).
    Since \(\mathscr W(x,0)\) is real, \eqref{eq:latfour} gives
    \[
        \frac{\Im \mathscr W(x,y)}{\pi\sin y}
        =\sum_\ell\frac{p_\ell^3}{\cosh p_\ell-\cos y}
        =(\cos y-\cos x)\sum_\ell g(p_\ell).
    \]
    The second equality follows by subtracting the sum at \(y=x\), where it vanishes.
    For \(v\ge\pi\), \(g\) is positive and decreasing, since \(3/v<2\tanh(v/2)\).
    Pairing as above gives a nonnegative sum provided \(g(x)\ge g(2\pi-x)\).
    The ratio \(g(x)/g(2\pi-x)\) is decreasing in \(y\), since its only \(y\)-dependent factor is
    \((\cosh(2\pi-x)-\cos y)/(\cosh x-\cos y)\).
    For \(y=x\), \(v^3/(\cosh v-\cos v)^2\) is decreasing for \(v>0\), since \((\cosh v-\cos v)/v^2\) has nonnegative Taylor coefficients.
    Pairing instead at \(x\pm2m\pi\), \(m\ge1\), gives the upper bound \(g(x)\) for the sum.
    With \(t=y/x\), we obtain
    \[
        0\le\Im \mathscr W(x,y)\le\pi\sin y\,(\cos y-\cos x)g(x)
        \le4\pi\sin^2(x/2)\frac{t(1-t^2)}{1+t^2}.
    \]
    Here \(\cosh x-\cos y\ge(x^2+y^2)/2\) for \(x\ge y\) by the power series, and
    \(1-\cos y\ge t^2(1-\cos x)\) by concavity of the sine.
    The last fraction has its maximum at \(t^2=\sqrt5-2\), with value less than \(61/200\).
    Now \(3(61/200)e^{2\pi}<16\pi^3\).
    For instance, one can use \(3.14<\pi<22/7\), \(20<e^3<20.1\) and \(e^{2/7}<4/3\), bounding the exponential series geometrically after degree ten.
    This proves \eqref{eq:latsector} by reflection and continuity.
\end{proof}

Since \(r\le q\le\sqrt2\,r\), the root \(Z=\sqrt{\mathscr W}\) with positive real part satisfies
\begin{equation}\label{eq:latroot}
    \Re Z\ge\sqrt{H_{\rm lat}(r)}\ge c q,\qquad
    |\Im Z|=\frac{|\Im \mathscr W|}{2\Re Z}\le\frac{\sqrt{H_{\rm lat}(r)}}6 .
\end{equation}
Also \(\mathscr W=O(q^2)\) by the expansion of \(D-B_x\).
These bounds apply at the fine frequencies as well.
In particular, \(|Z|+|Z(\xi_+)|\le Cq\).
All entries of \(M\) are bounded by the expansions and continuity away from zero.
Since \(A=P+Q=-i(A(\xi_+)+A(\xi_-))\), Lemma~\ref{lem:latsector} gives
\(|\Im A|\le E\). Hence
\[
    \Re(D\overline Z)\ge (E/2-E/6)\Re Z\ge c q .
\]

For \(0<x\le\pi\), the increase in \(\Re(D\pm B_x)\) from \((x,0)\) to \((x,y)\) is
\[
    2\pi\sum_{\ell\in\Z}\big(1\pm(-1)^\ell\big)|p_\ell|
    \sum_{m\ge1}e^{-m|p_\ell|}(1-\cos my).
\]
On the axis \(D\pm B_x\) are real and their product is \(\mathscr W(x,0)\ge cx^2\).
As \(D+B_x\to2(E-\pi)>0\) as \(x\downarrow0\), continuity gives \(c\le D+B_x\le C\) and \(D-B_x\ge cx^2\) there.
For the minus sign the term \(\ell=m=1\) alone adds at least \(cy^2\), since \(\pi\le|p_1|\le2\pi\).
Reflection and continuity off the origin give the first line of \eqref{eq:lattice}.

To prove \eqref{eq:cone}, write \(D-B_x=\mathscr W/(D+B_x)\).
By \eqref{eq:latsector}, \(|\arg \mathscr W|\le\arctan(1/3)\), and
the expansion \(D+B_x=2(E+T)+O(q^2)\) is uniform.
If \(|x|\ge|y|\), the two imaginary parts of \(\mathscr W\) and \(E+T\) have the same weak sign and \(|\arg(E+T)|\le\arcsin(\pi/E)<\pi/6\).
Otherwise \(\Re T\ge0\), so \(|\arg(E+T)|\le\arctan(\pi/E)\).
Since \(\arctan(1/3)+\arctan(\pi/E)<\pi/4\), the quotient lies in a fixed sector \(|\arg(D-B_x)|\le\pi/4-\varepsilon\) for small \(q\).
Now \(\Re(D-B_x)\ge c_0q^2\) gives \eqref{eq:cone}, after decreasing \(c_0\).

\subsection{The determinant at a change of mesh}

It remains to prove the lower bound for \(|\det M|\) in \eqref{eq:lattice}.
We first compare the values of \(Z\) at the two fine frequencies.
Divide the coefficients by \(E\) and put
\[
    z=\frac ZE,\quad j=\frac{Z(\xi_+)}E,\quad k=\frac{Z(\xi_-)}E,\quad s=j+k,
    \qquad a=\frac AE,\quad b=\frac PE,\quad d=\frac QE .
\]
Thus \(a=b+d\), \(4bd=z^2\) and \(j^2+k^2=1-z^2/2\).
Write \(z=X+iY\) and \(s=\sigma+i\tau\).

\begin{lemma}\label{lem:latorder}
    We have
    \begin{equation}\label{eq:latrange}
        0<X\le\frac6{\sqrt{35}},\qquad
        \frac1{\sqrt2}\le\sigma\le\sqrt{\frac{72}{35}},\qquad
        |Y|,|\tau|\le X/6 .
    \end{equation}
    If \(\Re a>0\), then
    \begin{equation}\label{eq:latorder}
        \Re(kb+jd)\ge \tfrac25\sigma\Re a .
    \end{equation}
\end{lemma}

\begin{proof}
    For \(v=z,j,k\), \eqref{eq:latroot} gives \(\Re(v^2)\le(\Re v)^2\le(36/35)\Re(v^2)\).
    Since \(0<\Re(z^2)\le1\) and \(1/2\le\Re(j^2+k^2)\le1\), Cauchy--Schwarz gives the stated bounds for \(X,\sigma\). Also \(|Y|\le X/6\).

Since \(|\xi_{+,1}|+|\xi_{+,2}|=r\le\pi\), we have
\(|\xi_{-,1}|=\pi-|\xi_{+,1}|\ge|\xi_{+,2}|\), and likewise with the coordinates interchanged.
    By monotonicity,
    \[
        \Re(k^2)\ge\Re(j^2),\qquad
        \Re k\ge(\sqrt{35}/6)\Re j .
    \]
The product of the two components of \(\xi_+\) is \((y^2-x^2)/4\) and the difference of their squares is \(xy\).
For \(\xi_-\) the sign of the difference is reversed, and that of the product is unchanged away from the axes.
By \eqref{eq:latsector}, \(\Im z\) and \(\Im k\) have the same weak sign, opposite to that of \(\Im j\).
The sign inequalities on the axes and the boundary follow by continuity.
    It follows from \(j^2+k^2=1-z^2/2\) that
    \[
        (\Re k)|\Im k|\le(\Re j)|\Im j|.
    \]
    Since \((\Re j)/(\Re k)<2\) and \(\|\xi_+\|_\infty\le r\), we obtain
    \(|\tau|\le|\Im j|\le\sqrt{H_{\rm lat}(r)}/(6E)\le X/6\).

    Suppose now that \(\Re a>0\), so \(|y|>|x|\).
    First let \(0<|x|<|y|<\pi\).
    The components of each fine frequency have the same sign.
    By Lemma~\ref{lem:latsector} and \(P=-iA(\xi_+)\), \(Q=-iA(\xi_-)\),
    \(\Re b,\Re d>0\), and \(\Im b,\Im d\) have the signs of \(xy,-xy\), respectively.
    Taking imaginary parts in \((b-d)^2=a^2-z^2\) gives
    \[
        \Re(b-d)\Im(b-d)=(\Re a)(\Im a)-\tfrac12\Im(z^2).
    \]
    The right hand side has the sign of \(xy\), as does \(\Im(b-d)\).
    Hence \(\Re b\ge\Re d\).
    Also \((\Im k)(\Im b)\le0\) and \((\Im j)(\Im d)\le0\).
    By continuity the inequalities hold up to the axes and the boundary. Using \(\Re k\ge(\sqrt{35}/6)\Re j\), we get
    \[
        \Re(kb+jd)\ge(\Re k)\Re b+(\Re j)\Re d
        \ge\min\{\Re k,\sigma/2\}\Re a\ge\tfrac25\sigma\Re a .\qedhere
    \]
\end{proof}

\begin{proof}[Completion of the proof of Lemma~\ref{lem:multiplier}]
    Put \(F=(b-ij)(d-ik)\), \(w=z-is\) and \(\Delta=E^{-3}\det M\).
    By \eqref{eq:latfine}, \(F\) and \((b+ij)(d+ik)\) have sum \(1-s^2\) and product \(U^2V^2/E^4=a^2\).
    Expanding \eqref{eq:matrix} along the first row and using \(U^2/E^2=b^2+j^2\), \(V^2/E^2=d^2+k^2\), we get
    \[
        \Delta=(a+z)(F-1)-(a+is)F+2a=a-z+wF.
    \]
    If \(\Delta=0\), substituting \(a=z-wF\) into \(F^2-(1-s^2)F+a^2=0\) yields
    \[
        (F-1)\big((1+w^2)F-z^2\big)=0.
    \]
    If \(F=1\), then \(a=is\), so the two factors of \(F\) sum to zero and have product one.
    One of them must be \(i\), whereas both have imaginary part at most \(1/2\) by \(|\Re A|\le E/2\).

    Suppose \((1+w^2)F=z^2\). Write \(w=u-iv\), with \(u=X+\tau\), \(v=\sigma-Y\). By~\eqref{eq:latrange},
    \[
        u\ge5X/6,\qquad \sigma/X\ge\sqrt{35/72}>25/36,\qquad
        v>3\sigma/4,\qquad 3/8<\sigma v<5/2 .
    \]
For the upper bound use \(\sigma v\le(72+6\sqrt2)/35\).
Since \(\Im(1+w^2)=-2uv\), the identity \((1+w^2)F=z^2\) gives
\[
    \left|2uvF-\tfrac i2 z^2\right|=\tfrac12|z|^2 .
\]
Taking the extreme real and imaginary parts on this circle gives
    \begin{equation}\label{eq:latbounds}
        2uv\Re F\le (X-Y)^2/2,\qquad
        -Y^2\le 2uv\Im F\le X^2 .
    \end{equation}

    For \(t=Y/X\in[-1/6,1/6]\) we have
    \((1-t)^2<\tfrac85(25/36-t)\), by convexity and the endpoint values.
    Hence \eqref{eq:latbounds} gives
    \[
        \frac{u\Re F}{X}\le\frac{(1-t)^2}{4(\sigma/X-t)}<\frac25,\qquad
        v\Im F\le\frac35 X,\qquad
        \Im F\ge-\frac{X}{60v}>-\frac{\sigma X}{20}.
    \]
    Thus \(\Re a=X-u\Re F-v\Im F>0\).
    Since \(kb+jd=i(F+(s^2-1)/2)\) and \(0<\tfrac25\sigma v<1\),
    \[
        \begin{aligned}
            \tfrac25\sigma\Re a-\Re(kb+jd)
            &=\tfrac25\sigma(X-u\Re F)+\sigma\tau+
              (1-\tfrac25\sigma v)\Im F\\
            &>\left(\tfrac6{25}-\tfrac16-\tfrac1{20}\right)\sigma X>0 .
        \end{aligned}
    \]
    This contradicts \eqref{eq:latorder} and proves nonvanishing.

    Finally, \(A=B_x=0\) at \((\pi,\pi)\) by a quarter-turn and the half-integer phases, respectively.
Thus \(Z(\xi_-)=E+O(q)\) by \eqref{eq:latrows}.
    Adding the second row of \(M\) to the first gives
    \((Z,-iZ(\xi_+),0)+O(q^2)\) in the first row.
    The first two cofactors are \( (P-iZ(\xi_+))(Q-iZ(\xi_-))-E^2\) and \(U(Q-iZ(\xi_-))-EV\). Both equal \(-iET-E^2+O(q)\). We obtain
    \[
        \det M=(-iET-E^2)(Z-iZ(\xi_+))+O(q^2).
    \]
    The first factor has modulus at least \(E(E-\pi)\).
    By \eqref{eq:latroot},
    \[
        \Re\big((1+i)(Z-iZ(\xi_+))\big)
        \ge\tfrac56\big(\Re Z+\Re Z(\xi_+)\big)\ge c q.
    \]
    Compactness away from zero now gives the asserted bound on the punctured square.
\end{proof}

Reflection in the second coordinate conjugates the matrices and gives the same estimates for the other change of mesh.

\section{The inverse on the infinite sequence of bands}\label{sec:flat}

Since \(L_jh^{(j)}\to0\), we follow each low frequency through all subsequent refinements and use a single reflection for both lattices.
Write \(J_\theta\) for reflection in the line making angle \(\theta\) with the first coordinate axis.
Fix \(c\) as in Section~\ref{sec:setup} and put
\begin{equation}\label{eq:flat}
	\mathcal A=\sum_{n\ge1}\omega_n\big[\mathcal Q(\nu_{n+1}-\nu_n)-\mathcal Q(\nu^0_{n+1}-\nu^0_n)\big]
	-\frac12\sum_{n\ge1} n^2 h_n^2\ell_n\,\av_{P_n} v_n^2 .
\end{equation}
Here \(\nu_n^0\) is the undeformed array.
We first take finitely supported variations and extend the Hessian by continuity.
For now the \(\ell_n\) may be arbitrary above a sufficiently large constant.
We shall use \(\ell_n=2\log(4\pi c/\tau_n)\).
This factor differs from the normalization \(\lambda_n\) used in the height equation.

For \(\kappa\) a shortest representative modulo the reciprocal lattice put
\[
	\widehat u_n(\kappa)=\av_{p\in P_n}u_n(p)e^{-i\kappa\cdot p},\qquad
	\xi=h_ne^{-i\theta_j}\kappa,\qquad q=|\xi|.
\]
Group both ends of \(e=(n,n+1)\) by the left character.
For \(q<\delta\) the first right amplitude uses the same \(\kappa\).
Write \(\Delta\) for right main minus left, and use the subscript \(\mathrm f\) for the folded amplitude, zero on ordinary edges.
At a transition we normalize as in Section~\ref{sec:symbols}.
For \(q<\delta\) take \(g\) with \(h_ne^{-i\theta_j}g=(0,2\pi)\), and evaluate the Fourier sum above at \(\kappa+g\), whether or not it is a shortest representative.
Then
\[
	u_{n+1,{\rm f}}=e^{ig\cdot p_n^*}\widehat u_{n+1}(\kappa+g).
\]
Indeed \(e^{ig\cdot(p-p_n^*)}\) equals \(1,-1\) on the two fine cosets in that order.
The factor \(e^{ig\cdot p_n^*}\) is a sign since \(2p_n^*\in\Lambda_j\).
We use the same convention for the mass.
This change of coordinates preserves the norms and cancels in the Schur complement.

Let \(E_e^2\) be the sum over coarse characters of the following quantities, plus \(h_n^2\) times the two endpoint mean squares of \(v\).
At \(0<q<\delta\) use
\[
	|\Delta u|^2+q^2(|u_n|^2+|u_{n+1}|^2)
	+|\Delta v|^2/|\kappa|^2+|u_{n+1,{\rm f}}|^2.
\]
At \(q=0\) only the last term occurs, since the main amplitudes vanish by oddness or the mean constraint.
For \(q\ge\delta\) use the sum of squares of all position amplitudes on the two sides.
Use the same symbols for the fields and their amplitudes when working at a specified frequency.
Complete the space of finitely supported arrays in the norm
\begin{equation}\label{eq:energy}
	\|(u,v)\|_{\mathcal E}^2=
	\sum_e\omega_n E_e^2+\sum_n n^2 h_n^2\ell_n\,\av_{P_n}|v_n|^2 .
\end{equation}

\begin{proposition}\label{prop:flat}
	For each sufficiently small fixed \(\delta>0\) there exist \(L_*,\ell_*>0\) with the following property.
	If \(L_j\ge L_*\) for all \(j\) and \(\ell_n\ge\ell_*\) for all \(n\), then \(A_{\rm flat}=D^2\mathcal A(0)\) defines an isomorphism from \(\mathcal E\) onto \(\mathcal E^*\).
	The norms of \(A_{\rm flat}\) and \(A_{\rm flat}^{-1}\) are bounded independently of the lengths \(L_j\) and of the numbers \(\ell_n\).
\end{proposition}

\begin{proof}
	Work first on finitely supported complex arrays with
	\[
		\av_{P_n}u_n=0,\qquad \av_{P_n}v_n=0\qquad(n\ge1).
	\]
	Use real parts of Hermitian pairings.
	We pass to the completion in \eqref{eq:energy} and impose symmetry at the end.

	\smallskip
	\noindent\emph{Ordinary edges.}
	In the coordinates of the lattice the horizontal form of one edge, before multiplication by \(\omega_n\), is
	\[
		\tfrac12(D+B_x)[\Delta u]+\tfrac12(D-B_x)[u_n+u_{n+1}],
	\]
	where brackets denote the real quadratic form represented by a complex number as in Section~\ref{sec:symbols}.
	In fixed coordinates, with \(\mathbf e=\kappa/|\kappa|\), the first coefficient is
	\[
		EJ_{\theta_j}+\pi(I-2\mathbf e\mathbf e^{\mathsf T})+O(q^2)
	\]
	by the expansion in Lemma~\ref{lem:multiplier}, since \(T=-\pi e^{-2i\arg(x+iy)}\).
	In either lattice frame \(S=J_{\pi/8}\) acts by \(v\mapsto e^{\pm i\pi/4}\bar v\).
	By \eqref{eq:cone},
	\[
		\begin{aligned}
			\Re\big((D-B_x)v(Sv)\big)
			&\ge 2^{-1/2}(\Re(D-B_x)-|\Im(D-B_x)|)|v|^2
			\ge c' q^2 |v|^2,\\
			\langle J_{\theta_j}v,Sv\rangle&=2^{-1/2}|v|^2.
		\end{aligned}
	\]

	\smallskip
	\noindent\emph{The mass terms.}
	At \(0<q<\delta\) just one representative \(\kappa\) is low.
	At this frequency both bands have zero undeformed coefficient and
	\[
		\delta\widehat\nu_n(\kappa)=v_n(\kappa)-i\kappa\cdot u_n(\kappa),
		\qquad \widehat{G*f}(\kappa)=-2\pi|\kappa|^{-2}\widehat f(\kappa).
	\]
	The two fine cosets enter with equal signs.
	The pole contribution, including the position term \(-2\pi\omega_n|\mathbf e\cdot\Delta u|^2\), is
	\begin{equation}\label{eq:pole}
		-2\pi\omega_n\left|\frac{\Delta v}{i|\kappa|}-\mathbf e\cdot\Delta u\right|^2 .
	\end{equation}

	We justify the required uniform estimates for the regular part of the kernel.
	In coarse units the potential of a translated point array of character \(\xi\) has quasiperiodic kernel
	\[
		\sum_{a\in2\pi\Z^2}'\frac{-2\pi e^{i(a+\xi)\cdot z}}{|a+\xi|^2},
	\]
	as distributions, omitting a zero denominator.
	Each representative has array coefficient one.
	Near \(\xi=0\) remove the \(a=0\) term.
	Let \(\chi\) be a smooth cutoff supported in \(B_{1/8}\), equal to one near zero.
	For the remaining kernel \(K_\xi\) set
	\[
		H_\xi(z)=K_\xi(z)-
		\sum_{p\in\Lambda}e^{i\xi\cdot p}\chi(z-p)\log|z-p|.
	\]
	The point masses cancel in \(\Delta H_\xi\).
	For \(a\ne0\),
	\[
		\widehat{e^{-i\xi\cdot z} H_\xi}(a)
		=-\frac{\widehat{e^{-i\xi\cdot z}\Delta H_\xi}(a)}{|a+\xi|^2}.
	\]
	Integration by parts gives rapid decay also after fixed \(\xi\)-derivatives.
	The constant coefficient comes solely from the cutoff.
	The diagonal finite part adds \(\log c\) or \(\log(c/\sqrt2)\).
	Away from zero the omitted \(a=0\) term is smooth.

	At \(\xi=0\) inversion kills the regular gradients at zero and at all half-periods, including the undeformed potential gradient.
	Restoring the mesh and denoting the incident amplitudes by \(U_e,V_e\), the regular blocks of a single character before multiplication by \(\omega_n\) satisfy
	\[
		\begin{aligned}
			|H_{vv}^{\rm reg}|&\le C_\delta h_n^2|V_e|^2,\\
			|H_{uv}^{\rm reg}|&\le C_\delta h_n |U_e||V_e|
			\begin{cases} q,&0\le q<\delta,\\1,&q\ge\delta.\end{cases}
		\end{aligned}
	\]
	Here the regular blocks for \(q\ge\delta\) include the full mass and mixed terms.
	Let \(A_e\) denote the polarized edge form before multiplication by \(\omega_n\).
	Summing these estimates over the characters and using the position matrices gives \(|A_e(X,Y)|\le C_\delta E_e(X)E_e(Y)\).
	Set \(\mathfrak D[v]=\sum_n n^2h_n^2\ell_n\av_{P_n}|v_n|^2\).
	Parseval and \(\omega_n h_n^2\le 2k^2h_k^2\) for \(k=n,n+1\) give
	\[
		\sum_{e,\xi}\omega_n h_n^2|V_e|^2\le4\ell_*^{-1}\mathfrak D[v].
	\]

	\smallskip
	\noindent\emph{Separating the mass perturbation.}
	Set \(q_c=\delta/\sqrt2\).
	Let \(\widetilde A\) keep the full position form and \(-\mathfrak D\), and keep the mixed and mass terms of \eqref{eq:pole} only for \(0<q<q_c\).
	On \(q_c\le q<\delta\) we have \(|\Delta v|/|\kappa|\le C h_n |V_e|/\delta\).
	Thus
	\[
		\begin{aligned}
			\sum_{q_c\le q<\delta}\omega_n |\Delta v|^2/|\kappa|^2
			&\le C\delta^{-2}\ell_*^{-1}\mathfrak D[v],\\
			\|A_{\rm flat}-\widetilde A\|_{\mathcal E\to\mathcal E^*}
			&\le C_\delta(\ell_*^{-1/2}+\ell_*^{-1}).
		\end{aligned}
	\]
	For the mixed terms use Cauchy--Schwarz.
	If \(\ell_*\ge C\delta^{-2}\), the mass norm squared is uniformly equivalent to
	\[
		\mathfrak D[v]+\sum_{0<q<q_c}\omega_n|\Delta v|^2/|\kappa|^2.
	\]
	All three branches adjoining a transition of frequency \(q\ge\delta\) have frequency at least \(q_c\).
	Their mass terms in \(\widetilde A\) are therefore diagonal.

	\smallskip
	\noindent\emph{Low frequencies through all subsequent groups.}
	Delete the transitions with \(q\ge\delta\), retaining the mass diagonal.
	On the main branch the low representative remains shortest.
	In the coordinates of Section~\ref{sec:symbols} the main and folded frequencies satisfy
	\[
		|\xi_+|=q/\sqrt2,\qquad
		\xi_-=(\pi,\pi)+O(q)\pmod{2\pi}.
	\]
	Start each low chain at its first low group, with a free left end.
	Attach at each transition the entire next group of the folded branch, with a free right end.
	For the trivial coarse character keep only that branch.
	Uniqueness of restriction to the coarse lattice makes the chains disjoint.
	Each endpoint still has an ordinary neighbor.

	At a transition let \(m=u_n-u_{n+1}\) for the main amplitudes and \(d_o=u_{n+1,{\rm f}}\).
	In the transition matrix \(M_0\), the constant-order terms of \(A,P,U\) are \(T\), those of \(Q,V\) are \(0,E\).
	Thus in fixed coordinates the horizontal contribution is
	\[
		\omega_n\left(\pi (I-2\mathbf e\mathbf e^{\mathsf T})[m]
		-2E\langle J_{\theta_j}m,d_o\rangle\right)
		+O(\omega_n q^2)\sum |u|^2 .
	\]
	The bracket for a real matrix denotes its quadratic form.
	On a trivial character \(m=0\), and the horizontal contribution is zero, as follows directly from the half-period values with the mean displacement zero.
	At \((\pi,\pi)\) a quarter-turn gives \(A=0\) and pairing the half-integer offsets gives \(B_x=0\).
	Smoothness of the regular kernel there implies that the ordinary folded block is
	\[
		E\operatorname{diag}(J_{\theta_{j+1}},J_{\theta_{j+1}})+O(q)
	\]
	before multiplication by its edge weight.

	For either endpoint \(i\) of a group of length \(L\) and frequency \(q>0\), one has
	\[
		i^2q^2|u_i|^2\le C(q+L^{-1})
		\left(\sum_k k^2q^2|u_k|^2+
		\sum_k k(k+1)|\Delta u_k|^2\right)
	\]
	with the sums restricted to sites and edges of that group.
	Indeed, take \(b=\min(\lfloor L/2\rfloor,\lceil1/q\rceil)\) and sum inwards over the first \(b\) sites.
	By telescoping,
	\[
		|u_i|^2\le\frac2b\sum |u_k|^2+2b\sum|\Delta u_k|^2,\qquad
		k\ge i/2,\quad b^{-1}+bq^2\le C(q+L^{-1}).
	\]
	Use the estimate on both main endpoints, with frequencies \(q,q/\sqrt2\).
	The folded terms have diagonal control.
	On ordinary edges retain the sum coefficient exactly, losing only \(O(q^2)|\Delta u|^2\).
	Hence the total discarded position form on the low chains is bounded by \(C(\delta+L_*^{-1})\) times their squared energy norm.

	\smallskip
	\noindent\emph{Elimination and reflection.}
	Let \(-B_{\rm mass}\) be the mass block of \(\widetilde A\) on these chains.
	Put \(a_e=\Delta v/(i|\kappa|)\) for \(0<q<q_c\) and \(a_e=0\) otherwise.
	Write \(b_e=\mathbf e\cdot\Delta u\) for \(0<q<\delta\), taking it to be zero elsewhere.
	By construction,
	\[
		B_{\rm mass}[v]=2\pi\sum_{e,\xi}\omega_n|a_e|^2+\mathfrak D[v].
	\]
	This is coercive in the mass norm of \eqref{eq:energy}.
	In the following sums over edges we include all their characters.
	Eliminating \(v\) in the singular mixed term gives a nonnegative Schur correction \(B_{\rm Schur}\) satisfying
	\[
		\begin{aligned}
			B_{\rm Schur}[u]&=\sup_v\left(4\pi\sum_e\omega_n\Re(a_e\overline{b_e})-B_{\rm mass}[v]\right)\\
			&\le 2\pi\sum_e\omega_n|b_e|^2 .
		\end{aligned}
	\]
	The last inequality is completion of squares, without any independence assumption on the mass differences.

	In the resulting model the folded diagonal at a site is \(EJ_{\theta_{j+1}}\) times the sum of its incident ordinary edge weights.
	There is at least one such edge.
	The first diagonal is \(\omega_{n+1}EJ_{\theta_{j+1}}\), so elimination adds to the transition difference coefficient, in units of \(\omega_n\),
	\begin{equation}\label{eq:turn}
		-E\frac{\omega_n}{\omega_{n+1}}
		J_{\theta_j}J_{\theta_{j+1}}J_{\theta_j}
		=E\frac{n}{n+2}J_{\theta_{j+1}}.
	\end{equation}
	Indeed \(2\theta_j-\theta_{j+1}\) is perpendicular to \(\theta_{j+1}\) modulo \(\pi\).
	For \(q=0\) there is no main displacement.

    On the main chains put \(S=J_{\pi/8}\) and \(d_e u=\sqrt{\omega_n}\Delta u\).
    Denote by \(\Pi\) the orthogonal projection onto \(\mathbf e\) on each edge.
    The bound on the Schur correction reads
    \(0\le B_{\rm Schur}[u]\le2\pi\|\Pi du\|^2\).
    Thus the symmetric form
    \[
        Q_*(u,v)=B_{\rm Schur}(u,v)+\pi\langle(I-2\Pi)du,dv\rangle
    \]
    satisfies \(-\pi\|du\|^2\le Q_*(u,u)\le\pi\|du\|^2\).
    Since \(S\) is orthogonal and \(dS=Sd\), polarization gives
    \[
        4|Q_*(u,Su)|\le
        \pi\big(\|d(u+Su)\|^2+\|d(u-Su)\|^2\big)=4\pi\|du\|^2.
    \]
    For either lattice angle \(\theta\), we have
    \(\langle J_\theta z,Sz\rangle=|z|^2/\sqrt2\).
    Applying this identity also to the term in \eqref{eq:turn}, we find
	\[
		B_{\rm red}(u,Su)
		\ge\left(\frac{EL_*}{\sqrt2(L_*+2)}-\pi\right)\|du\|^2
		+c'\!\!\sum_{\rm ordinary}\omega_n q^2 |u_n+u_{n+1}|^2 .
	\]
    Here \(n\ge L_*\) at a transition. For \(L_*\ge12\) the first coefficient exceeds \(36/(7\sqrt2)-\pi>0\).
	Each transition endpoint also has an ordinary edge of comparable weight and frequency.
	On that edge,
	\[
		2q^2(|u_n|^2+|u_{n+1}|^2)
		=q^2(|u_n+u_{n+1}|^2+|\Delta u|^2).
	\]
    This proves coercivity of \(B_{\rm red}(\cdot,S\cdot)\). Apply Lax--Milgram and undo the two bounded eliminations.
    For small \(\delta\) and large \(L_*\), a Neumann series restores all discarded position terms, whose norm is \(O(\delta+L_*^{-1})\).
    Thus the operator used in the patching argument is the exact restriction of \(\widetilde A\) with the high transitions removed.

	\smallskip
	\noindent\emph{The remaining transitions.}
	The unused characters give free chains on single groups with \(q\ge\delta\).
    Testing the position form against \(J_{\theta_j}\) on an ordinary edge gives
    \[
        \tfrac12\Re(D+B_x)|\Delta u|^2+
        \tfrac12\Re(D-B_x)|u_n+u_{n+1}|^2
        \ge c_\delta(|u_n|^2+|u_{n+1}|^2)
    \]
    by \eqref{eq:lattice}, before multiplication by \(\omega_n\).
	The mass block is diagonal.
	These chains and the low models exhaust the band characters.

	At each deleted transition add a model with one coarse and two fine half-chains.
	Freeze \(\omega_k\) and the factors \(k^2\) of the mass diagonal at \(\omega_n\), extending the actual \(\ell_k\) arbitrarily above \(\ell_*\).
	For each branch of frequency \(q'\) and spacing \(h'\),
	\[
		q'\ge q_c,\qquad 1/|\kappa'|\le h'/q_c,\qquad
		\|X\|_{\rm branch}^2\asymp_\delta
		\omega_n\sum_k(|u_k|^2+(h')^2\ell_k |v_k|^2).
	\]
	This includes a right branch with \(q_c\le q'<\delta\).

We compute the endpoint form, dividing out the frozen weight.
In each branch use its own frequency and divide out the rotation factor. With zero boundary value the interior matrix is
\[
    2D I-B_x(\mathcal S+\mathcal S^*)
    =(D+Z)(I-\varrho\mathcal S^*)(I-\varrho\mathcal S),
    \qquad \varrho=\frac{B_x}{D+Z},
\]
where \(\mathcal S\) is the unilateral shift and \(\mathcal S^*\mathcal S=I\).
Here the factorization uses \(B_x^2=(D-Z)(D+Z)\). For \(q'\ge q_c\), \eqref{eq:lattice} gives
\[
    |D+Z|^2-|D-Z|^2=4\Re(D\overline Z)\ge c_\delta,
    \qquad |\varrho|^2=\frac{|D-Z|}{|D+Z|}\le 1-c_\delta .
\]
Both factors have bounded inverses by geometric series.
The extension \(z_k=\varrho^k z_0\) solves the interior equation and gives the endpoint coefficient \(D-B_x\varrho=Z\).
The two fine branches contribute \(-iZ(\xi_+),-iZ(\xi_-)\).
Adding these three entries to \(M_0\) gives exactly \eqref{eq:matrix}.
Its entries are bounded and \(|\det M|\ge c_0\delta\), so back substitution gives a uniform inverse for either rotation.
The mass inverse is diagonal.

	\smallskip
	\noindent\emph{Patching the inverses.}
	Choose \(L_{\rm cut}\ge2\) and \(L_*\ge10L_{\rm cut}\).
	At distance \(k\) from a high transition use the following cutoffs for the original and added models, respectively,
	\[
		\phi(k)=\tfrac\pi2\min\{1,\max\{0,(k-L_{\rm cut})/L_{\rm cut}\}\},\quad
		\chi_1=\sin\phi,\qquad\chi_2=\cos\phi .
	\]
	Elsewhere use \(\chi_1=1\).
	Each transition belongs entirely to one model.
	The cutoffs vary only on ordinary edges with \(q'\ge q_c\), including the start of a low chain with a high parent.

	Let \(A_{\oplus}=\bigoplus_a A_a\) on the Hilbert sum of model spaces.
	Use restriction \(R=(R_a)_a\) and extension \(I=(I_a)_a\) with the same cutoffs and the actual phases.
	By diagonal equivalence on the overlap,
	\[
		\|R\|+\|I\|+\|A_{\oplus}^{-1}\|\le C_\delta,\qquad
		IR=\operatorname{Id}_{\mathcal E}
		\quad(\chi_1^2+\chi_2^2=1).
	\]
Compare the forms before elimination. For an ordinary off-diagonal block \(C_{m,m+1}\) the commutator is
\((\chi_i(m+1)-\chi_i(m))C_{m,m+1}\).
Diagonal blocks commute with the cutoffs, and \(\chi_1\) vanishes at the artificial free ends.
	For \(|m-n|\le 2L_{\rm cut}+2\),
	\[
		|\Delta\chi_i|\le C/L_{\rm cut},\qquad
		\left|\frac{\omega_m}{\omega_n}-1\right|
		+\left|\frac{m^2}{\omega_n}-1\right|\le C L_{\rm cut}/L_* .
	\]
	The mass factors \(\ell_m\) coincide.
	The edge bound, Cauchy--Schwarz and overlap at most two thus give
	\[
		\|\widetilde A I-R^*A_{\oplus}\|\le C_\delta(L_{\rm cut}^{-1}+L_{\rm cut}/L_*).
	\]
	For \(P=IA_{\oplus}^{-1}I^*\) we obtain
	\[
		\begin{aligned}
			\widetilde A P-\operatorname{Id}_{\mathcal E^*}
			&=(\widetilde A I-R^*A_{\oplus})A_{\oplus}^{-1}I^*,\\
			\|\widetilde A P-\operatorname{Id}\|
			&=\|P\widetilde A-\operatorname{Id}\|
			\le C_\delta(L_{\rm cut}^{-1}+L_{\rm cut}/L_*),
		\end{aligned}
	\]
	by symmetry.
	Choose \(L_{\rm cut}\), then \(L_*\), to make the error less than \(1/2\).
	The resulting bound for \(\widetilde A^{-1}\) is independent of \(\ell_*\) above the chosen threshold.
	Increase \(\ell_*\) until \(\|\widetilde A^{-1}\|\,\|A_{\rm flat}-\widetilde A\|<1/2\).

Finally the two real isometries of the original arrays given by complex conjugation and by \((u,v)(p)\mapsto(-u(-p),v(-p))\) commute and preserve the form.
The first interchanges opposite characters, with the phases of the translated sites.
This includes a self-conjugate coarse character, even if its two extensions are interchanged.
Uniqueness of the inverse on the complexified arrays gives invariance of the common fixed space.
	The inverse therefore restricts to the common fixed space.
\end{proof}

\section{The linearized equation and the nonlinear correction}\label{sec:repair}

We first invert the Hessian in energy, then use transmission estimates to recover piecewise regularity.
The two reduced blocks are
\[
	(m_n,n\Delta c_n)\longmapsto(n\Delta c_n,m_n),\qquad
	d\longmapsto (2\pi)^{-1}A_{\rm flat}d .
\]
The background bounds are sheetwise.
The correction is square summable with weights.

\subsection{Weighted spaces and transmission across the circles}

Write \(d=(u^{\rm a},v^{\rm a})\) for the variables of \eqref{eq:energy}, with \(v^{\rm a}\) of mean zero on each band.
We use the parity conditions of Section~\ref{sec:setup}.
Recall that \(E_e^2\) contains both endpoint density terms with factor \(h_n^2\) before multiplication by \(\omega_n\).
In \eqref{eq:flat} use
\[
	\ell_n=2\log(4\pi c/\tau_n)=2\lambda_n+2\log(4\pi c)-2,
	\qquad\inf_n\ell_n\longrightarrow\infty\quad(J\to\infty).
\]

Let \(\Lambda_j^*\) be the reciprocal lattice, with the convention \(\kappa\cdot p\in2\pi\Z\) for \(\kappa\in\Lambda_j^*\) and \(p\in\Lambda_j\).
Set \(\mathrm{dist}_j(\kappa)=\operatorname{dist}(\kappa,\Lambda_j^*)\) for \(\kappa\in\Z^2\).
If \(n\) is the band of depth \(\mathsf{d}\) in group \(j\), starting with depth zero, put \(a(\mathsf{d})=e^{\gamma \mathsf{d}}-1\) and
\begin{equation}\label{eq:rho}
	\begin{aligned}
		d_n(\kappa)&=
		\begin{cases}
			\mathrm{dist}_0(\kappa),& j=0,\\
			\min\{\mathrm{dist}_j(\kappa),\mathrm{dist}_{j-1}(\kappa)+a(\mathsf{d})\},&j\ge1,
		\end{cases}\\
		\rho_n(\kappa)&=(1+d_n(\kappa))^6,\qquad
		\mathfrak m_n(\kappa)=n^\alpha\rho_n(\kappa).
	\end{aligned}
\end{equation}
Here \(0<\alpha<1/2\) and \(\gamma>0\) are small fixed constants.
At depth zero the two extensions of a parent character receive the same weight.
Farther into the group the weight separates them gradually.
We use the same symbols for the corresponding Fourier multipliers.
They are independent of the representative modulo \(\Lambda_j^*\).

By \eqref{eq:scales}, for fixed \(\gamma>0\) and large \(J\),
\[
	L_j\ge\frac{c_1J^4 2^{j/2}}{(1+j)^2\log J},\qquad
	\log(1+\sqrt2\pi/h_n)\le C(j+\log J).
\]
Thus \(a(L_j-1)\ge\sqrt2\pi/h_n\) and \(d_n=\mathrm{dist}_j\) at the last band of each group.
Both extensions to the next group have this same weight \(\rho_n\).
On an ordinary edge \(1\le\rho_{n+1}/\rho_n\le e^{6\gamma}\), since
\(1+a(\mathsf{d}+1)=e^\gamma(1+a(\mathsf{d}))\).
For a low representative the two weights agree. For \(j\ge1\) every nonzero vector of the parent reciprocal lattice has length at least \(\sqrt2\pi/h_n\), whereas \(2|\kappa|<2\delta/h_n\).

Let \(A_{\rm flat}\) denote the Hessian of \eqref{eq:flat} at zero.

\begin{lemma}[Change of weights]\label{lem:conjugate}
	For sufficiently small \(\alpha,\gamma>0\) and sufficiently large \(J\),
	\begin{equation}\label{eq:repconj}
		\big|A_{\rm flat}(\mathfrak m^{-1}d,\mathfrak m d')-A_{\rm flat}(d,d')\big|
		\le C(\alpha+\gamma)\|d\|_{\mathcal E}\|d'\|_{\mathcal E}.
	\end{equation}
	The form \(A_{\rm flat}(\mathfrak m^{-1}\cdot,\mathfrak m\cdot)\) extends to a uniformly invertible operator from \(\mathcal E\) to its dual.
\end{lemma}

\begin{proof}
	Consider a fixed physical frequency \(\kappa\) from the first band \(n_0\) where it is low.
	It continues with the same representative at all subsequent bands.
	For a finitely supported scalar or vector sequence \(b\), summation by parts gives
	\[
		\begin{aligned}
			\sum_{n\ge n_0}|b_n|^2
			&=\sum_{n\ge n_0}(n-n_0+1)(|b_n|^2-|b_{n+1}|^2)\\
			&\le 2\left(\sum_{n\ge n_0}|b_n|^2\right)^{1/2}
			\left(\sum_{n\ge n_0}n^2|b_{n+1}-b_n|^2\right)^{1/2}.
		\end{aligned}
	\]
	Apply this to \(b=\widehat u^{\rm a}\) and \(b=\widehat v^{\rm a}/|\kappa|\), starting each chain at its first low band.
	At refinement continue at the same physical frequency.
	The chains stay disjoint and the trivial character is absent by parity and zero mean.
	Thus
	\begin{equation}\label{eq:rephardy}
		\sum_n\sum_{\kappa\ {\rm low}}
		\left(|\widehat u^{\rm a}_n(\kappa)|^2+
		\frac{|\widehat v^{\rm a}_n(\kappa)|^2}{|\kappa|^2}\right)
		\le C\|d\|_{\mathcal E}^2 .
	\end{equation}
	This inequality passes to the completion of the finitely supported sequences.

	On \(e=(n,n+1)\) let \(\rho_e=\rho_n\) act on both endpoints by coarse character.
	For \(\nu=\pm1\) set
	\[
		H_e^\nu d=(n^\alpha\rho_e)^{-\nu}(\mathfrak m^\nu d)|_e,\qquad
		|H_e^\nu-I|\le
		\begin{cases}
			0&\text{on the left},\\
			C\alpha/n&\text{on the low extension},\\
			C(\alpha/n+\gamma)&\text{otherwise}.
		\end{cases}
	\]
	For low differences use \(\sqrt{\omega_n}/n\le\sqrt2\) and \eqref{eq:rephardy}.
	The edge squares control the other terms, including folded displacements and \(h_n\) times the densities.
	Hence
	\begin{equation}\label{eq:repedges}
		\begin{aligned}
			\sum_e\omega_n E_e((H_e^\nu-I)d)^2
			&\le C(\alpha+\gamma)^2\|d\|_{\mathcal E}^2,\\
			\sum_e\omega_n E_e(H_e^\nu d)^2
			&\le C\|d\|_{\mathcal E}^2 .
		\end{aligned}
	\end{equation}
	By Proposition~\ref{prop:flat} the unweighted edge pairing \(A_e\) satisfies
	\[
		|A_e(d,d')|\le C E_e(d) E_e(d'),\qquad
		A_e(\mathfrak m^{-1}d,\mathfrak m d')=A_e(H_e^{-1}d,H_e^{+1}d').
	\]
	Indeed the common factors cancel on every character, including the pole pairing \(\Delta\widehat v/|\kappa|\) with \(\Delta\widehat u\).
	The band diagonal commutes with the weights.
	Expanding \(H_e^\nu=I+(H_e^\nu-I)\) gives \eqref{eq:repconj} by \eqref{eq:repedges}.

	After fixing the low cutoff choose \(C(\alpha+\gamma)\|A_{\rm flat}^{-1}\|<1/2\), then increase \(J\).
	A Neumann series gives the inverse.
	The positive multiplier is used on finite tests before extension.
	By \eqref{eq:repedges} and \((n^\alpha\rho_e)^{-1}\le1\), \(\mathfrak m^{-1}\) is bounded on \(\mathcal E\).
\end{proof}

We record two consequences used for pointwise estimates.
For every \(p>2\) one has
\begin{equation}\label{eq:repcount}
	\sum_{\xi}(1+d_n(\xi))^{-p}
	\le 2\sum_{\kappa\in\Z^2}(1+|\kappa|)^{-p},
\end{equation}
where \(\xi\) ranges over band characters.
Use \(d_n\ge\mathrm{dist}_{j-1}\) and the two extensions of each parent character, or a single representative in group zero.

For sites on \(e\) at distance \(\le C_0 h_n\), each coarse character satisfies
\[
	h_n(|u_i^{\rm a}|+|v_i^{\rm a}|)+|u_i^{\rm a}-u_{i'}^{\rm a}|
	\le C E_e(d)
\]
on that component.
Indeed the low phase change is \(\le C_0 h_n|\kappa|\), with \(|\kappa|\ge1\).
Across bands add the amplitude difference and the folded amplitude.
High frequencies use the endpoint squares.
Fourier inversion and \eqref{eq:repcount} give
\begin{equation}\label{eq:reppoint}
	\max_i(|u_i^{\rm a}|+|v_i^{\rm a}|)
	+\max_{i,i'}\frac{|u_i^{\rm a}-u_{i'}^{\rm a}|}{h_n}
	\le C\,\frac{E_e(\rho_e d)}{h_n},
\end{equation}
where the second maximum is over these pairs.
For \(d\) with \(\mathfrak m d\in\mathcal E\), the last quotient is bounded by \(C\|\mathfrak m d\|_{\mathcal E}/(n^\alpha\tau_n)\) by \eqref{eq:repedges}.
We use
\[
	K_*=\sup_n\frac1{n^\alpha\tau_n}\le C_\alpha J^5,
	\qquad \lim_{n\to\infty}\frac1{n^\alpha\tau_n}=0 .
\]
Indeed, in group zero we have \(h_1\asymp J^{-5}\) and \(n\ge1\).
In group \(j\ge1\), the length of the preceding group gives \(n\ge c_2 2^{j/2}/(1+j)^2\).
Consequently \(n^\alpha\tau_n\ge c'J^{-5}2^{\alpha j/2}(1+j)^{-2(1+\alpha)}\).
For fixed \(\alpha>0\) the factor after \(J^{-5}\) has positive infimum and tends to infinity.

In this section \(s\) indexes a sheet.
Write \(I_s\) for its incident sites, identifying the band of each site as part of its index.
In \eqref{eq:graph} keep \(w_s\) fixed and decompose
\[
	\psi_s=c_s+t_s^\circ,\qquad \av_{\T}t_s^\circ=0,
	\qquad M_i=C_n(1+m_n+v^{\rm a}_{ni})\quad(i\in P_n).
\]
The mean is taken on the reference torus.
We use normalized area for integrals and mean square norms unless the measure is indicated.
The graph is continuous across each reference circle, with separate derivatives on its two sides.

Normalize translates of a smooth radial bump of support diameter \(O(\hat h_s)\), positive up to twice the covering radius, to form a partition \(\theta_i\).
Take radial cutoffs \(\chi_i\) equal to one on twice the incident disks and supported on three times the disks.
By separation their supports are disjoint.
Put
\[
	\chi_i^0=\theta_i(1-\textstyle\sum_j\chi_j)+\chi_i,\qquad
	\sum_i\chi_i^0=1,\qquad |D^a\chi_i^0|\le C_a\hat h_s^{-a}.
\]
This partition has bounded overlap and is equivariant under coarse translations and inversion.

Write \(x=(d,m,c_\cdot,t^\circ)\) for a direction.
Denote the entries of its two site arrays by \(x_{u,ni}\) and \(x_{v,ni}\).
The corresponding extension of the position variation is
\[
	U_s[x]=\sum_{i\in I_s}\chi_i^0\,x_{u,n(i)i},
\]
where \(n(i)\) is the band containing \(i\).
Here and below variables in a direction stand for increments.
If the background map is \(\bar T_s\), a correction \(x\) replaces it by \(\bar T_s+U_s[x]\).
We require \(\bar T_s\) to be translation by the background displacement near each closed disk.
It need not be obtained from the partition used for directions.

Let \(\mathscr H\) be the completion in the norm
\begin{equation}\label{eq:repenergy}
	\|x\|_{\mathscr H}^2=\|d\|_{\mathcal E}^2+
	\sum_n\big(|m_n|^2+n^2|\Delta c_n|^2\big)
	+\sum_s\|\nabla t_s^\circ\|_2^2,
\end{equation}
where \(\Delta c_n=c_{n+1}-c_n\).
We start with finite support in the sheet and band indices and smooth mean-zero graph directions.
On \(d\) let \(\mathfrak M=\mathfrak m\), on \(m_n,c_n\) take multiplication by \(n^\alpha\), and on \(t_s^\circ\) take \(s^\alpha\rho_s^\circ\), where \(\rho_s^\circ=\rho_{\max(1,s-1)}\).
The last multiplier is constant on each character of the coarse translations of the sheet.
It commutes with differentiation and restriction to the family of circles.

Denote the orthogonal character projections by \(\Pi_\xi\).
For fields on a sheet, arrays on a coset of its coarse grid, or families of functions on its circles set
\[
	\|B\|_{\nu,s}^2
	=\sum_\xi \rho_s^\circ(\xi)^{2\nu}\|\Pi_\xi B\|_2^2,
	\qquad \nu=+1,-1.
\]
On circles take mean squares in angle and over sites, summing the squares over cosets.
The two signs are dual in the unweighted pairing.
Each character component has equal local norms on translated coarse cells.

In the charts obtained by scaling lengths by \(\hat h_s^{-1}\), take a piecewise \(C^{a,\mu}\) norm on fixed size neighborhoods, on the two sides of each circle separately.
Denote its supremum by \(\|\cdot\|_{C^{a,\mu}_{\hat h_s}}\).
Define
\begin{equation}\label{eq:sharp}
	\begin{aligned}
		\|B\|_{\sharp,s,a}^2
		&=\sum_\xi\rho_s^\circ(\xi)^2
		\|\Pi_\xi B\|_{C^{a,\mu}_{\hat h_s}}^2,\\
		\|B\|_{\sharp,s}&=\|B\|_{\sharp,s,k-1}.
	\end{aligned}
\end{equation}
Use \(C^{a,\mu}(S^1)\) on circles and positive weighted mean square for scalar arrays.
At refinement the two extension amplitudes are, up to phases, the half sum and half difference of the coset amplitudes.
Their weights agree by \eqref{eq:rho}.
At ordinary edges the weight ratio is at most \(e^{6\gamma}\).
Thus either incident sheet gives equivalent trace and array norms, including the negative mean square norm.

We use the Banach space of corrections given by
\[
	\|x\|_{\mathscr X}^2
	=\|\mathfrak M x\|_{\mathscr H}^2+
	\sum_s s^{2\alpha}\|\nabla t_s^\circ\|_{\sharp,s}^2 .
\]
Here \(\mathfrak M x\in\mathscr H\) and the gradients belong to the full piecewise H\"older spaces.
Completeness follows by identifying the two limits distributionally on each sheet.
The \(H^1\) traces agree across each circle.

For a linear functional \(r\) on finite tests, the first part of its \(\mathscr Y\) norm is \(\|r[\mathfrak M\,\cdot\,]\|_{\mathscr H^*}\).
On mean-zero graph tests \(\varphi_s\) we require a representation
\begin{equation}\label{eq:repform}
	r[\varphi]=\sum_s\left\{
	\av_{\T}(\mathfrak b_s^{\rm div}\cdot\nabla\varphi_s+\mathfrak b_s^{\rm vol}\varphi_s)
	+\frac{\hat h_s}{|\T|}\sum_{i\in I_s}\langle \mathfrak b_{si}^{\rm rim}\varphi_s\rangle_i
	\right\}.
\end{equation}
The three coefficients represent the gradient, volume and circle terms, respectively.
Only their combined action on mean-zero tests is prescribed.
Add to the first part the infimum, over all such representations, of
\[
	\left(\sum_s s^{2\alpha}
	\big(\|\mathfrak b_s^{\rm div}\|_{\sharp,s}^2+\|\mathfrak b_s^{\rm vol}\|_{\sharp,s}^2+
	\|\mathfrak b_s^{\rm rim}\|_{\sharp,s}^2\big)\right)^{1/2}.
\]
The resulting \(\mathscr Y\) is Banach by the closed conditions \eqref{eq:repform} on finite tests and quotient by representations of zero.
We retain the dual term since \(\hat h_s\#I_s/|\T|\asymp\hat h_s^{-1}\).

We give several estimates for these spaces.
Put \(\hat\tau_s=s\hat h_s\), and let \(x=\mathfrak M^{-\nu}X\), initially for finite smooth \(X\).
With \(u_n^{\rm a},v_n^{\rm a}\) restricted to the bands incident on \(s\), write
\[
	\begin{aligned}
		Q_{\nu,s}(x)={}&|m_s|+|c_s|+s|\Delta c_s|
		+\|t_s^\circ\|_{\nu,s}+\|\nabla t_s^\circ\|_{\nu,s}\\
		&+\|U_s[x]\|_{\nu,s}+\hat\tau_s\|DU_s[x]\|_{\nu,s}\\
		&+\sum_{\substack{n=s-1,s\\ n\ge1}}
		\big(\|u_n^{\rm a}\|_{\nu,s}
		+\tau_n\sqrt{\ell_n}\|v_n^{\rm a}\|_{\nu,s}\big).
	\end{aligned}
\]
Then
\begin{equation}\label{eq:repdirections}
	\sum_s s^{2\nu\alpha}Q_{\nu,s}(x)^2
	\le C\|X\|_{\mathscr H}^2 .
\end{equation}
For \(b_s=c_s(X)\) the scalar estimate preceding \eqref{eq:rephardy} gives
\[
	\sum_s |b_s|^2\le4\sum_s s^2|\Delta b_s|^2,\qquad
	|s^{1+\nu\alpha}\Delta(s^{-\nu\alpha}b_s)-s\Delta b_s|
	\le C\alpha |b_{s+1}|.
\]
Apply Poincar\'e after projecting the graph.
Low displacements use \eqref{eq:rephardy}, all remaining amplitudes the diagonal squares and adjacent weight comparability.

For the interpolation, a fixed character gives on one scaled cell a combination of boundedly many fixed smooth functions with coefficients equal to the nearby amplitudes with phases.
The derivative satisfies the exact identity
\[
	DU_s[x]=\sum_{i,i'\in I_s}(u_i^{\rm a}-u_{i'}^{\rm a})
	\otimes D\chi_i^0\,\chi_{i'}^0
\]
by \(\sum_iD\chi_i^0=0\).
Each nearby difference in \(\hat\tau_s DU_s[x]\) has coefficient \(O(s)\).
Apply the character estimate before \eqref{eq:reppoint} and \eqref{eq:repedges} on \((s-1,s)\), using \((1,2)\) for \(s=1\).
This proves \eqref{eq:repdirections} and boundedness of \(\mathfrak M^{-1}\) in the energy norm \eqref{eq:repenergy}.
For \(\nu=+1\), bounded scaled derivatives of the partition give also
\[
	\sum_s s^{2\alpha}\big(\|U_s[x]\|_{\sharp,s,a}^2+
	\hat\tau_s^2\|DU_s[x]\|_{\sharp,s,a}^2\big)
	\le C_a\|X\|_{\mathscr H}^2.
\]

For a mean-zero graph \(t\) on sheet \(s\) and one incident band, the traces satisfy
\begin{equation}\label{eq:reptrace}
	\|\langle t\rangle_i\|_{\nu,s}
	+\left\|\frac{t-\langle t\rangle_i}{r_n}\right\|_{\nu,s}
	\le C\|\nabla t\|_{\nu,s}.
\end{equation}
On each character use the doubled disk \(B_i\), with ordinary area.
The scaled trace inequality, also applied after subtracting the disk mean, gives
\[
	\begin{aligned}
		\langle |t|^2\rangle_i&\le C\int_{B_i}(r_n^{-2}|t|^2+|\nabla t|^2),\\
		\langle |t-\langle t\rangle_i|^2\rangle_i&\le C\int_{B_i}|\nabla t|^2 .
	\end{aligned}
\]
Site averaging contributes \(O(r_n^2)\).
Bounded overlap and Poincar\'e give \eqref{eq:reptrace} for both signs.

The identity \(\partial_\theta t(p_i^0+r_n e)=r_n\nabla t\cdot e'\) gives
\[
	\|(t-\langle t\rangle_i)/r_n\|_{\sharp,s,k}
	+\|t\|_{\sharp,s,k}\le C\|\nabla t\|_{\sharp,s}.
\]
For the first term use zero angular mean.
For the second use equality of cell mean squares on each character, global Poincar\'e and integration of the gradient on segments split at the circles.

\begin{lemma}[Transmission across the circles]\label{lem:transmission}
	Suppose that \(t_s^\circ\in H^1(\T)\) has mean zero and that its Dirichlet pairing with mean-zero tests on sheet \(s\) is given by \eqref{eq:repform}.
	For coefficients of finite norm on the right we have
	\begin{equation}\label{eq:repelliptic}
		\|\nabla t_s^\circ\|_{\sharp,s}
		\le C\big(\|\nabla t_s^\circ\|_{+,s}
		+\|\mathfrak b_s^{\rm div}\|_{\sharp,s}+\|\mathfrak b_s^{\rm vol}\|_{\sharp,s}+\|\mathfrak b_s^{\rm rim}\|_{\sharp,s}\big).
	\end{equation}
	The constant is independent of \(s\) and \(J\).
	On any of the fixed scaled periodic cells, with \(\mathfrak b_s^{\rm div}=0\), a piecewise \(C^{k_1-2,\mu}\) volume density and \(C^{k_1-1,\mu}\) circle densities give a unique continuous, piecewise \(C^{k_1,\mu}\) solution of mean zero, for \(k_1\ge2\).
	Its norm is bounded by the sum of the data norms, with the volume density taken modulo constants.
\end{lemma}

\begin{proof}
	Average under inversion if necessary, taking even scalar data and odd divergence field.
	Project to one coarse character.
	To allow arbitrary tests subtract the total load per unit area, zero off the trivial character,
	\[
		\bar f=\av_\T \mathfrak b_s^{\rm vol}+\frac{\hat h_s}{|\T|}\sum_i\langle \mathfrak b_{si}^{\rm rim}\rangle_i,\qquad
		|\bar f|\le C(\|\mathfrak b_s^{\rm vol}\|_\infty+\hat h_s^{-1}\|\mathfrak b_s^{\rm rim}\|_\infty).
	\]
	Write \(X=(q-q_0)/\hat h_s,\ t(X)=t_s^\circ(q)/\hat h_s\).
	With exterior minus interior jumps, integration by parts gives weakly
	\[
		\begin{aligned}
			-\Delta_X t&=-\operatorname{div}_X \mathfrak b_s^{\rm div}+\hat h_s(\mathfrak b_s^{\rm vol}-\bar f),\\
			[t]&=0,\qquad
			[\partial_r t]=[\mathfrak b_s^{\rm div}]\cdot e_r-\frac{\hat h_s}{2\pi r_n}\mathfrak b_{si}^{\rm rim} .
		\end{aligned}
	\]
	The scaled radii \(r\in\{c,c/\sqrt2\}\) and uniform separation allow fixed disjoint collars.
	By H\"older extension on either side and the Schauder estimate for the Poisson equation, subtract particular solutions with \(C^{k,\mu}\) norms controlled by the piecewise \(C^{k-2,\mu}\) source.

	For the remaining jumps \(f,g\) in value and radial derivative take the exterior and interior Poisson extensions of
	\[
		\pm f/2-\tfrac r2 |D_\theta|^{-1}(g-\bar g),
		\qquad \bar g=\av_\theta g ,
	\]
	adding \(r\bar g\log(|X|/r)\) outside in coordinates centered on the circle.
	The radial derivatives of the Poisson terms at \(r\) are \(\mp r^{-1}|D_\theta|\) applied to the traces.
	Thus the jumps are \(f,g\), and the Poisson and Hilbert transform estimates bound the piecewise \(C^{k,\mu}\) norms by \(C(\|f\|_{k,\mu}+\|g\|_{k-1,\mu})\).

	The remainder is weakly harmonic across the circle.
	Apply interior estimates to its gradient, omitting the jump correction off the collars.
	Each fixed chart meets boundedly many scaled cells of equal gradient mean square on this character.
	Thus the local \(L^2\) norm of \(\nabla_X t\) is bounded by \(C\|\Pi_\xi\nabla t_s^\circ\|_2\), independently of the number of circles.
	Weighted square summation gives \eqref{eq:repelliptic}.

	On the finitely many fixed cells the mean-zero energy inverse is bounded by trace and Poincar\'e.
	Apply the same estimates with \(\mathfrak b_s^{\rm div}=0,\ k=k_1\).
\end{proof}

\subsection{The flat inverse and estimates for products}

For the reference form take \(w_s=0\), \(T_s=\mathrm{id}+U_s\) with the partition above, and replace the area density by \(1+z+|P|^2/2\).
Thus, with \(L=DT_s\), the contribution of a sheet is
\[
	\av_\T\left[(1+c_s+t_s^\circ)\det L+
	\tfrac12\nabla t_s^\circ\cdot\big((\det L)L^{-1}L^{-T}\big)\nabla t_s^\circ\right].
\]
In place of the neck terms of \eqref{eq:action} we take
\[
	\begin{aligned}
		&\sum_n n(1+m_n)\Delta c_n\\
		&\quad+\sum_n\av_{P_n}
		\left[n(1+v^{\rm a}_{ni})
		\langle t_{n+1}^\circ-t_n^\circ\rangle_i
		-\frac{n^2h_n^2}{4\pi}\ell_n(v^{\rm a}_{ni})^2\right].
	\end{aligned}
\]
All circle averages here are on the reference circles.
At \(d=0,\ m=c_\cdot=0\) let \(t_s^{\rm ref}\) be the stationary mean-zero graph.
For arbitrary tests \(\varphi\), it is characterized by
\begin{equation}\label{eq:repairref}
	\begin{aligned}
		\av_{\T}\nabla t_s^{\rm ref}\cdot\nabla\varphi
		={}&s\av_{P_s}\langle\varphi\rangle_i
		-(s-1)\av_{P_{s-1}}\langle\varphi\rangle_i
		-\av_{\T}\varphi .
	\end{aligned}
\end{equation}
Here and in what follows the incoming term is omitted at \(s=1\).
The right hand side vanishes on constants.
The trace bound and the mean-zero Poincar\'e inequality give existence and uniqueness by the Dirichlet pairing.
Coarse translations preserve the equation, so \(t_s^{\rm ref}\) is coarse periodic.
Rescale its cell by \(\hat h_s^{-1}\) and divide the height by \(s\hat h_s^2\).
The volume term then has size \(1/s\), and the coefficients of the circular measures are bounded, since \(h_{s-1}/h_s\le\sqrt2\).
The fixed-cell assertion of Lemma~\ref{lem:transmission} gives
\[
	\|t_s^{\rm ref}\|_\infty\le C\hat\tau_s\hat h_s,\qquad
	\|\nabla t_s^{\rm ref}\|_{\sharp,s}\le C\hat\tau_s .
\]
Only the trivial coarse character occurs here.
We use \(t_s^{\rm ref}\) separately on each sheet. Its sequence need not have finite Dirichlet energy.

The elimination on a sheet and the calculation on a periodic cell in Section~\ref{sec:eliminate} use the same identity.

\begin{lemma}[Energy of circular loads]\label{lem:circleenergy}
	Let \(\mathcal C\) be a flat torus with Green function \(G_{\mathcal C}\) normalized by \eqref{eq:green}.
	On pairwise disjoint embedded closed disks of centers \(q_i\) and radii \(R_i\), let \(\sigma_i\) be the probability measures on the boundary circles.
	Put \(\nu=\sum_i c_i\sigma_i+\zeta\,dq\), where \(\zeta\) is constant and \(\nu(\mathcal C)=0\).
	The stationary value of \(\tfrac12\av_{\mathcal C}|Dz|^2+|\mathcal C|^{-1}\langle\nu,z\rangle\) is
	\begin{equation}\label{eq:slowpair}
		\frac{1}{4\pi|\mathcal C|}\sum_{i,j}c_i c_j
		\left(G_{ij}-\frac{\pi(R_i^2+R_j^2)}{2|\mathcal C|}\right),
	\end{equation}
	where \(G_{ij}=G_{\mathcal C}(q_i-q_j)\) off the diagonal and \(G_{ii}=\lim_{z\to0}(G_{\mathcal C}(z)-\log(|z|/R_i))\).
	The radius correction is constant under variations preserving both \(\sum_i c_i\) and \(\sum_i c_iR_i^2\).
\end{lemma}

\begin{proof}
	Modulo constants the solution of \(\Delta z=\nu\) is \(G_{\mathcal C}*\nu/(2\pi)\).
	Testing with \(z\) gives the value \(\langle\nu,z\rangle/(2|\mathcal C|)\), with the uniform part absent by normalization.

	For the kernel off the pole, or its regular part on a lifted disk, use
	\[
		\Delta f=-2\pi/|\mathcal C|\quad\Longrightarrow\quad
		\int f\,d\sigma_i=f(q_i)-\pi R_i^2/(2|\mathcal C|)
	\]
	by adding a quadratic polynomial and applying the mean value formula.
	Apply this in both variables.
	The diagonal logarithmic average is
	\[
		\log R_i+\lim_{\rho\uparrow1}\av_t\log|1-\rho e^{it}|=\log R_i
	\]
	by harmonicity for \(\rho<1\) and domination by \(C+|\log|t||\) on \([-\pi,\pi]\) near \(\rho=1\).
	The correction inside the weighted sum in \eqref{eq:slowpair} is \(-\pi(\sum_i c_i)(\sum_i c_i R_i^2)/|\mathcal C|\), proving the last assertion.
\end{proof}

Let \(\mathscr L_0\) denote the Hessian of this reference functional at the configuration just specified.

\begin{lemma}\label{lem:repflat}
	Let \(\alpha,\gamma>0\) be sufficiently small and \(J\) sufficiently large.
	The form \(\mathscr L_0(\mathfrak M^{-1}\cdot,\mathfrak M\cdot)\) gives a uniformly bounded isomorphism from \(\mathscr H\) onto \(\mathscr H^*\).
	The operator \(\mathscr L_0\) is a uniformly bounded isomorphism from \(\mathscr X\) onto \(\mathscr Y\).
\end{lemma}

\begin{proof}
	The height coordinates and inverse are
	\[
		d^c_n=n\Delta c_n,\qquad c_n=-\sum_{j\ge n}d^c_j/j,\qquad
		\sum |c_n|^2\le4\sum |d^c_n|^2.
	\]
	This is an isometry onto \(\ell^2\) by completion from finite support.
	The Jacobian integral is fixed, so the only constant block exchanges \(m,d^c\), up to \(O(\alpha)\) after conjugation by \eqref{eq:repdirections}.
	The Dirichlet block is unchanged.

	We estimate the mixed terms in both orders of the directions.
	In a position direction \(U=U_s[x]\), the mixed form on a graph test \(\varphi\) is
	\[
		-\av_{\T} U\cdot\nabla\varphi+
		\av_{\T}\nabla t_s^{\rm ref}\cdot
		\big((\operatorname{div}U)I-DU-DU^T\big)\nabla\varphi .
	\]
	The first integral follows by differentiating the Jacobian in the linear height term and integrating by parts.
	The second follows from differentiating \(\det L\, L^{-1}L^{-T}\) at \(L=I\).
	Multiplication by \(\nabla t_s^{\rm ref}\) preserves each coarse character and has norm at most \(C\hat\tau_s\) in mean square.
	Both terms are bounded after summing over \(s\) by \eqref{eq:repdirections}.

	For a relative density \(v=v^{\rm a}\) put \(L_n(v)[\varphi]=\av_{P_n} v_i\langle\varphi\rangle_i\).
	The coupling on sheet \(s\) is the negative of
	\begin{equation}\label{eq:repload}
		(s-1)\big(L_s(v_s)-L_{s-1}(v_{s-1})\big)+L_s(v_s).
	\end{equation}
	Replace circle probabilities by scaled smooth radial probabilities on their disks.
	The difference kills constants.
	Subtracting the disk mean, the local trace bound on the doubled disk \(B_i\) gives, on each coarse character,
	\[
		|(L_n-\widetilde L_n)(v)[\varphi]|
		\le C\av_{P_n}|v_i|\|\nabla\varphi\|_{L^2(B_i)}
		\le C h_n\|v\|_2\|\nabla\varphi\|_2 ,
	\]
	with ordinary area on \(B_i\).

	Write \(p\) for the Fourier transform of the fixed smooth density on the unit disk, with \(p(0)=1\).
	The Fourier coefficient of the smoothed load at \(\kappa\) is
	\[
		p(r_n\kappa)\av_{P_n}v_i e^{-i\kappa\cdot p_i^0}.
	\]
	Use \(\|L\|_{\dot H^{-1}}^2=\sum_{\kappa\ne0}|\widehat L(\kappa)|^2/|\kappa|^2\).
	Each coarse character of \(e=(s-1,s)\) has at most one representative with \(0<\hat h_s|\kappa|<\delta\).
	There the folded amplitude averages to zero and the remaining phases agree with \eqref{eq:energy}.
	Since \(p(r_n\kappa)=1+O(\hat h_s^2|\kappa|^2)\) by radial symmetry, the difference divided by \(|\kappa|\) is bounded by
	\[
		\frac{|\widehat v_s(\kappa)-\widehat v_{s-1}(\kappa)|}{|\kappa|}
		+C\hat h_s\big(|\widehat v_s(\kappa)|+|\widehat v_{s-1}(\kappa)|\big).
	\]
	The zero coefficient vanishes by the mean condition.
	For the other representatives use
	\[
		\sum_{\substack{\kappa\text{ in the character}\\
		\hat h_s|\kappa|\ge\delta}}
		\frac{|p(r_n\kappa)|^2}{|\kappa|^2}
		\le C_\delta\hat h_s^2 .
	\]
	Indeed the scaled frequencies have spacing \(2\pi\), \(r_n/\hat h_s\ge c/\sqrt2\) and \(p\) decreases rapidly.
	Each grid average selects one amplitude up to phase.
	Including the smoothing error and estimating the single load on its own lattice gives
	\[
		\begin{aligned}
			\|\Pi_\xi(L_s-L_{s-1})\|_{\dot H^{-1}}&\le C E_e(0,\Pi_\xi v),\\
			\|L_s\|_{\dot H^{-1}}^2&\le C\left(\sum_{\kappa\ {\rm low}}
			|\widehat v_s(\kappa)|^2/|\kappa|^2+h_s^2\|v_s\|_2^2\right).
		\end{aligned}
	\]
	The second bound includes \(s=1\).

	On \(e=(s-1,s)\), the coarse weights satisfy
	\[
		\rho_s^\circ=\rho_e,\qquad
		\frac{s^{\pm\alpha}\rho_s^{\circ\,\pm1}}
		{(s-1)^{\pm\alpha}\rho_e^{\pm1}}
		=\left(\frac{s}{s-1}\right)^{\pm\alpha}\le 2^\alpha .
	\]
	Apply \eqref{eq:repedges} to the difference in \eqref{eq:repload} after extracting \(H_e^\nu\), since \(s-1\le\sqrt{\omega_{s-1}}\).
	For the single load use \(\rho_s^\circ\asymp\rho_s\), \eqref{eq:rephardy} and the diagonal density energy.

	\emph{Schur complement.}
	For finite variations in \(d\), sheet \(s\) carries area and circle probabilities with coefficients \(+C_{s-1}(1+v_i^{\rm a})\), \(-C_s(1+v_i^{\rm a})\).
	The total is \(|\T|(1+s-1-s)=0\), so the choice of additive graph constant is immaterial.
	Band totals and radii are fixed.
	By Lemma~\ref{lem:circleenergy} and \eqref{eq:telescoping}, the reduced value relative to the reference array is \(\mathcal A/(2\pi)\).
	Indeed \(1/(4\pi|\T|)\) in \eqref{eq:slowpair} is \(1/(2\pi)\) times the normalization of \(\mathcal Q\).

	The pulled-back Dirichlet coefficients depend smoothly in \(L^\infty\) on the finitely many moving centers.
	A Neumann series gives differentiability of the stationary graph with derivative \(-D^{-1}C\), where \(D\) is the Dirichlet map and \(C\) maps arrays to the graph dual.
	Conjugate the array and mixed blocks to \(B_w,C_w,\widetilde C_w\), respectively.
	The intermediate weights commute with \(D^{-1}\), giving
	\[
		S_w:=B_w-\widetilde C_wD^{-1}C_w
		=\frac1{2\pi}A_{\rm flat}(\mathfrak m^{-1}\cdot,\mathfrak m\cdot).
	\]
	The bounds on \(S_w\) and both mixed maps now bound \(B_w\), so the identity passes to the energy completions.
	For right hand sides \(f,g\) the solution in conjugated coordinates is
	\[
		d=S_w^{-1}(f-\widetilde C_wD^{-1}g),\qquad
		t=D^{-1}(g-C_wd).
	\]
	Each operation is uniformly bounded by the estimates above and Lemma~\ref{lem:conjugate}.

	\emph{Strong norms.}
	In \eqref{eq:repform} the graph row has coefficients
	\[
		\mathfrak b_s^{\rm div}=\nabla t_s^\circ-U+
		\big((\operatorname{div}U)I-DU-DU^T\big)\nabla t_s^{\rm ref},\quad
		\mathfrak b_s^{\rm vol}=0,\quad \mathfrak b_{si}^{\rm rim}=\pm C_n v_{ni}^{\rm a}/\hat h_s .
	\]
	The strong interpolation bounds and \(C_n/\hat h_s\le C\tau_n\) give boundedness into \(\mathscr Y\).

	For \(r\in\mathscr Y\) solve the conjugated energy equation with datum \(r[\mathfrak M\,\cdot\,]\), obtaining \(X\).
	Set \(x=\mathfrak M^{-1}X\) and test with \(\mathfrak M^{-1}y\) for each finite smooth \(y\).
	Then
	\[
		\mathscr L_0(x,y)=r[y],\qquad
		\|X\|_{\mathscr H}\le C\|r[\mathfrak M\,\cdot\,]\|_{\mathscr H^*}.
	\]
	The mixed coefficients above cost at most \(C\|X\|_{\mathscr H}\).
	Move them to the right, sum \eqref{eq:repelliptic} with weights \(s^{2\alpha}\) in squares and take the infimum over representations.
	This gives \(\|x\|_{\mathscr X}\le C\|r\|_{\mathscr Y}\), with uniqueness by energy.
\end{proof}

For \(j\ge1\),
\[
	d_n(\kappa)=\min_{g\in\Lambda_{j-1}^*}
	\big(|\kappa-g|+a(\mathsf{d})\mathbf 1_{\{g\notin\Lambda_j^*\}}\big).
\]
The penalty is subadditive, hence so is \(d_n\), also in group zero.
Thus
\[
	\rho_n(\kappa+\kappa')\le C\big(\rho_n(\kappa)+\rho_n(\kappa')\big).
\]
Characters add under multiplication.
For nonnegative sequences of local norms \(a_\xi,b_\xi\) and \(\rho=\rho_s^\circ\), Young's inequality and \eqref{eq:repcount} give
\[
	\begin{aligned}
		\|\rho(a*b)\|_{\ell^2}
		&\le 2^5\big(\|\rho a\|_{\ell^2}\|b\|_{\ell^1}
		+\|a\|_{\ell^1}\|\rho b\|_{\ell^2}\big),\\
		\|a\|_{\ell^1}&\le\|\rho^{-1}\|_{\ell^2}\|\rho a\|_{\ell^2}.
	\end{aligned}
\]
Thus for fixed \(a\ge0\) the norms of \eqref{eq:sharp} satisfy
\begin{equation}\label{eq:repproduct}
	\begin{aligned}
		\|FG\|_{\sharp,s,a}&\le C_a\|F\|_{\sharp,s,a}\|G\|_{\sharp,s,a},\\
		\|FG\|_{\nu,s}&\le C\|F\|_{\sharp,s}\|G\|_{\nu,s},
		\qquad \|F\|_\infty\le C\|F\|_{\sharp,s}.
	\end{aligned}
\end{equation}
For the second estimate combine the supremum and mean square norms characterwise.
The negative sign follows by pairing \(G\) with \(\overline F H\), since \(\rho(-\xi)=\rho(\xi)\).
This applies also to cosets and their circles.

For Banach-valued arrays write \([u]_\rho^2=\sum_\xi\rho(\xi)^2\|\widehat u(\xi)\|^2\).
Iterating the scalar convolution bound gives, for each bounded multilinear operation \(L\),
\[
	[L(u_1,\ldots,u_q)]_\rho\le C^{q-1}\|L\|\prod_{j=1}^q[u_j]_\rho .
\]
This holds for operator-valued coefficients as well.
For \(\|L_q\|\le M R^{-q}\) the resulting majorant is geometric on \(C\sum_j[u_j]_\rho<R/2\), even with a factor \((1+q)^p\) from fixed derivatives.
In particular it applies to the analytic map into the space of angular densities before pairing with a weak trace.

We shall also compose functions of finite differentiability with the displacements.
For this purpose we express the frequency weight in terms of finite differences.
Work at the band defining \(\rho_s^\circ\), with mesh \(h=\hat h_s\) and group \(j\ge1\).
Choose orthogonal generators \(b_1,b_2\) of \(\Lambda_{j-1}\) of length \(H=\sqrt2 h\), and a generator \(b_3\) of \(\Lambda_j\) of length \(h\) outside \(\Lambda_{j-1}\).
Put \(a_{\rm cut}=\min(a(\mathsf{d}),h^{-1})\) at this band.
Writing \(d\) temporarily for the frequency distance of this band, we have
\begin{equation}\label{eq:repdifference}
	1+d(\kappa)\asymp 1+\sum_{i=1}^2 H^{-1}|e^{i\kappa\cdot b_i}-1|
	+a_{\rm cut}|e^{i\kappa\cdot b_3}-1|.
\end{equation}
The first two differences measure \(\mathrm{dist}_{j-1}\) by reduction of phases to \([-\pi,\pi]\).
If this exceeds \(c_3/h\), both sides are comparable to \(h^{-1}\).
Otherwise write \(\kappa=\kappa_0+g\), \(g\in\Lambda_{j-1}^*\) nearest.
For small fixed \(c_3\),
\[
	a_{\rm cut}|e^{i\kappa\cdot b_3}-1|=
	\begin{cases}
		O(|\kappa_0|),&g\in\Lambda_j^*,\\
		a_{\rm cut}|1+e^{i\kappa_0\cdot b_3}|,&g\notin\Lambda_j^* .
	\end{cases}
\]
In the second case \(\mathrm{dist}_j\asymp h^{-1}\) and the modulus is comparable to one.
This includes \(a_{\rm cut}=0\).
In group zero use the current generators with divisor \(h\).

For a step \(b\) among \(b_1,b_2,b_3\), let \(\mathcal T_b\) denote translation by \(b\).
Set \(\Delta_b^{\rm sc}=A_b(\mathcal T_b-I)\), where \(A_{b_1}=A_{b_2}=H^{-1}\) and \(A_{b_3}=a_{\rm cut}\).
In group zero use \(A_b=h^{-1}\) for the two generators.
Parseval gives
\[
	\|V\|_{+,s}\asymp\|V\|_2+\sum_b\|(\Delta_b^{\rm sc})^6 V\|_2,\qquad |A_b b|\le1.
\]
Fix one such step \(b\).
For a function \(F(y,V)\) periodic in \(y\) and smooth on a bounded convex neighborhood of the range of \(V\), one has
\[
	\begin{aligned}
		\Delta_b^{\rm sc}[F(\cdot,V)](y)
		&=\int_0^1 DF\big(y+tb,(1-t)V(y)+tV(y+b)\big)\\
		&\hspace{30mm}{}\cdot (A_b b,\Delta_b^{\rm sc}V(y))\,dt .
	\end{aligned}
\]
Iterate six times with \(\Delta_b^{\rm sc}(fg)=(\Delta_b^{\rm sc} f)\mathcal T_b g+f\Delta_b^{\rm sc} g\).
At most one factor has difference order exceeding three.
By \eqref{eq:repcount} and \eqref{eq:repdifference},
\[
	\begin{aligned}
		\|(\Delta_b^{\rm sc})^i V\|_\infty
		&\le C\Big(\sum_\xi(1+d(\xi))^{-2(6-i)}\Big)^{1/2}
		\|V\|_{\sharp,s,0} &&(0\le i\le3),\\
		\|(\Delta_b^{\rm sc})^i V\|_2&\le C\|V\|_{+,s} &&(4\le i\le6).
	\end{aligned}
\]
Translations and convex averages preserve these bounds.
Consequently
\[
	\|F(\cdot,V)\|_{+,s}\le C\|F\|_{C^6}(1+\|V\|_{\sharp,s,0})^6 ,
\]
using the discrete positive norm for arrays.

For smooth \(V\) bounded in \(\|\cdot\|_{\sharp,s,k+12}\), repeat after scaled derivatives through order \(k+2\).
Each character has equal mean squares on all coarse cells.
For the difference estimate below, assume in addition that the bounded convex neighborhood in the second variable contains \(0\).
By scaled \(H^{k+2}\) embedding and integration along \(tV\),
\[
	\begin{aligned}
		\|F(\cdot,V)\|_{\sharp,s}&\le C\|F\|_{C^{k+8}},\\
		\|F(\cdot,V)-F(\cdot,0)\|_{\sharp,s}
		&\le C\|F\|_{C^{k+9}}\|V\|_{\sharp,s,k+12}.
	\end{aligned}
\]
This covers \(H(w_s),DH(w_s)\) at \(y+V\).
For \(w_s(p_i+r_ne)\) take discrete bounds through \(k+2\) angular derivatives and use \(H^{k+2}(S^1)\subset C^{k,\mu}\).
Two integral Taylor derivatives and two center derivatives cost \(k+2+6+2+2\le k+16\) in total.
Piecewise graph gradients use \eqref{eq:repproduct} directly.

\subsection{Perturbation of the flat equations}

Write \(\bar z\) for the full background data, including \(\bar T_s=\mathrm{id}+\bar U_s\).
In the hypotheses below the other symbols in \eqref{eq:graph} refer to their background values.
Use
\[
	\|d\|_{\mathcal B_0}
	=\sup_{e=(n,n+1)}h_n^{-1}E_e(\rho_e u^{\rm a},0)
	+\sup_n\|\rho_n v_n^{\rm a}\|_2 .
\]
There is no density difference in this background norm.
Such a difference enters the norm of a direction through the graph coupling \eqref{eq:repload}.
For the background the graph gradient will be estimated independently.

Fix \(C_*>0\) and impose the bounds
\begin{equation}\label{eq:background}
	\begin{aligned}
		\eta+\|d\|_{\mathcal B_0}+\sup_n|m_n|&\le\eps,\\
		\|\bar U_s\|_{\sharp,s,k+12}
		+\|D\bar U_s\|_{\sharp,s,k+12}&\le\eps,\\
		\|w_s\|_{C^{k+16}}+
		\frac{|c_s|+\|\nabla(t_s^\circ-t_s^{\rm ref})\|_{\sharp,s}}{\hat\tau_s}
		&\le\eps,\\
		\|w_{n+1}-w_n\|_{C^{k+16}}&\le C_* b_n
	\end{aligned}
\end{equation}
for all sheets and bands, with \(t_s^{\rm ref}\) as in \eqref{eq:repairref}.
We take \(\bar U_s\) smooth across the circles and prescribed near each closed disk as above.
Set
\begin{equation}\label{eq:backgroundsmall}
	\eps_*=\eps+\sup_n\left(
	\ell_n^{-1/2}+\tau_n(1+\lambda_n)^2+
	\lambda_n\max_{s=n,n+1}\|w_s\|_{C^{k+16}}^2\right).
\end{equation}
In particular, the common smooth slope can be much larger than \(\tau_n\).

We separate the bound for the Hessian from the smallness of the residual.
This allows the same estimate to be applied at every point of the ball used for the correction.

\begin{lemma}[Perturbation of the Hessian]\label{lem:perturb}
	Fix \(c,k,\mu,C_*\) and sufficiently small positive \(\alpha,\gamma\).
	For \(J\) sufficiently large, let \(\bar z\) satisfy \eqref{eq:background} with \(\eps_*\) in \eqref{eq:backgroundsmall} sufficiently small.
	Use \(\bar T_s+U_s[x]\) for the moving coordinates and keep \(w_s\) fixed.
	Then
	\[
		\|D^2\mathcal J(\bar z)-\mathscr L_0\|_{\mathscr X\to\mathscr Y}
		\le C\eps_* ,
	\]
	and \(D^2\mathcal J(\bar z)\) is uniformly invertible between these spaces.
	The graph component of the difference admits coefficients in \eqref{eq:repform} with cost at most \(C\eps_*\|x\|_{\mathscr X}\) on a direction \(x\).
	For each fixed sheet these coefficients can be chosen continuously along affine segments of admissible data.
\end{lemma}

\begin{proof}
	Let \(x\in\mathscr X\), \(y=\mathfrak M Y\) for finite smooth \(Y\), and \(S_s^-=Q_{-,s}(y)\).
	In \(S_s^+=Q_{+,s}(x)\) replace graph and interpolation norms by their strong versions.
	By \eqref{eq:repdirections},
	\[
		\sum_s s^{2\alpha}(S_s^+)^2\le C\|x\|_{\mathscr X}^2,\qquad
		\sum_s s^{-2\alpha}(S_s^-)^2\le C\|Y\|_{\mathscr H}^2.
	\]
	For terms on band \(n\) one may sum the two incident values of \(S^\pm\), since each sheet is counted at most twice and the powers at neighboring indices are comparable.

	\emph{Linear height term.}
	Put \(t=t_s^\circ,\ T=\mathrm{id}+\bar U_s,\ L=DT,\ J_T=\det L,\ \psi=c_s+t\).
	By \eqref{eq:background}, \(\|D\bar U_s\|_\infty<1/2\), so the lift is bi-Lipschitz by contraction.
	For the linear term \(I\) of \eqref{eq:reppull}, \eqref{eq:piola} gives
	\[
		\partial_{c_s} I=\av_\T H(w),\qquad
		\delta_U I=-\av_\T H(w)(T)(\operatorname{adj}L)U\cdot Dt .
	\]
	A second position derivative in \(V\) gives the negative mean of
	\[
		\begin{aligned}
			&\big(D H(w)(T)\cdot V\big)(\operatorname{adj}L)U\cdot Dt\\
			&\qquad+H(w)(T)\big(D\operatorname{adj}_L[DV]\,U\big)\cdot Dt .
		\end{aligned}
	\]
	Since \(H(0)=1\) and \(D\operatorname{adj}_L\) is constant in dimension two, the composition bounds give
	\[
		\begin{aligned}
			\|DH(w)(T)\|_{\sharp,s}+\|H(w)(T)\operatorname{adj}L-I_2\|_{\sharp,s}&\le C\eps,\\
			\|H(w)(T)Dt-Dt_s^{\rm ref}\|_{\sharp,s}&\le C\eps\hat\tau_s .
		\end{aligned}
	\]
	Thus the error is bounded by \(C\eps S_s^+S_s^-\) by \eqref{eq:repproduct}.
	For a graph test the divergence coefficient is \(-(H(w)(T)\operatorname{adj}L-I_2)U\), of cost \(C\eps S_s^+\).

	\emph{The quadratic remainder of the area.}
	Use local variables \(E'=(\psi,Dt)\) and \(P'=(\bar U_s,D\bar U_s)\).
	In \eqref{eq:reppull} the term \(J_T R_w(T,e')\), with \(e'=(\psi,L^{-T}Dt)\), is quadratic in the explicit factors \(E'_a\), with coefficients \(C_{ab}(y,P',E')\).
	For the flat comparison use \(\tfrac12 J_T|L^{-T}Dt|^2\) and differentiate at \(P'=0,\ E'=(t_s^{\rm ref},Dt_s^{\rm ref})\).
	By the graph bounds, \(\|E'\|_{\sharp,s}\le C\hat\tau_s\) and the difference from its flat value has norm at most \(C\eps\hat\tau_s\).
	The size of \(P'\) in the strong norm is at most \(\eps\).

	By \eqref{eq:area}, at \(z=P=0\) we have
	\[
		\mathscr A_{zz}=\frac{2\eta\cos\vartheta}{1+2\eta\cos\vartheta},
		\qquad \mathscr A_{zP}=0,\qquad
		\mathscr A_{PP}=\operatorname{diag}(l_2/l_1,l_1/l_2).
	\]
	These differ from \(0,0,I\) by \(O(\eta)\) with all fixed spatial derivatives.
	The composition estimate following \eqref{eq:repdifference} controls the change to \((w,Dw)(T)\) by \(C\|w\|_{C^{k+16}}\).
	For the dependence on \(E'\) and \(D\bar U_s\), expand the inverses and square roots near the flat values in the algebra \eqref{eq:repproduct}.
	At \(E'=0\) the coefficients and their first two \(P'\) derivatives therefore differ from the flat ones by \(O(\eps)\).
	The remaining change is \(O(\hat\tau_s)\), with bounded derivatives in \(E'\).

	Each \(P'\) derivative leaves both explicit height factors in place, whereas an \(E'\) derivative can remove one.
	Changing a retained factor to its flat value costs \(C\eps\hat\tau_s\).
	Consequently the Hessian differences satisfy
	\[
		\begin{aligned}
			\|\Delta^{\rm Hess}_{E'E'}\|_{\sharp,s}&\le C(\eps+\hat\tau_s),\\
			\|\Delta^{\rm Hess}_{P'E'}\|_{\sharp,s}&\le C(\eps+\hat\tau_s)\hat\tau_s,\\
			\|\Delta^{\rm Hess}_{P'P'}\|_{\sharp,s}&\le C(\eps+\hat\tau_s)\hat\tau_s^2,
		\end{aligned}
	\]
	where \(\Delta^{\rm Hess}_{AB}\) denotes the difference of the two Hessian coefficients in the indicated directions.
	Thus each \(DU_s\) carries a factor \(\hat\tau_s\).
	Using \eqref{eq:repdirections} with Cauchy's inequality proves the required dual estimate for the area.
	In the graph test the coefficients of \(\varphi_s,D\varphi_s\) give \(\mathfrak b_s^{\rm vol},\mathfrak b_s^{\rm div}\) in \eqref{eq:repform}.
	The strong interpolation bounds, \(\|t\|_{\sharp,s}\le C\|\nabla t\|_{\sharp,s}\) for a mean-zero direction, and \eqref{eq:repproduct} give a cost at most \(C\eps_*\|x\|_{\mathscr X}\).

	\emph{The explicit terms at a neck.}
	On band \(n\) put \(h=h_n\), \(r_n=ch\), \(\tau=\tau_n\), and \(\mu_i=1+m_n+v^{\rm a}_{ni}\).
	The estimate \eqref{eq:repcount} on each band and the background bound give \(\|\mu_i-1\|_\infty\le C\eps\).
	Hence \(M_i=C_n\mu_i>0\).
	Write \(-,+\) for \(s=n,n+1\), respectively.
	The constant and nonconstant parts of the microscopic boundary data in \eqref{eq:localest} are
	\begin{equation}\label{eq:repneckdata}
		Y_\pm=\frac{c_s+\langle t_s^\circ\rangle_i}{\tau},\qquad
		G_\pm=\frac{t_s^\circ-\langle t_s^\circ\rangle_i}{r_n\tau}.
	\end{equation}
	They are uniformly bounded in the positive array norms, with \(C^{k,\mu}\) in the angle for \(G_\pm\), by \eqref{eq:background}, \eqref{eq:reptrace} and comparability of \(\hat\tau_s,\tau\).
	The physical center is \(p_i=p_i^0+u^{\rm a}_{ni}\).
	Since \(T_s\) is translation near the incident disks, the traces in \eqref{eq:repneckdata} are taken on fixed reference circles.
	The position, \(\mu_i,Y_\pm,G_\pm\) are affine functions of the correction.

	Use the expansion \eqref{eq:localest} in physical units.
	The linear term in the two mean traces after summation and area normalization is
	\[
		n(1+m_n)\Delta c_n+
		n\av_{P_n}\mu_i\langle t_{n+1}^\circ-t_n^\circ\rangle_i.
	\]
	The first term yields the exact constant block.
	The second differs from the reference term by
	\[
		n m_n\av_{P_n}\langle t_{n+1}^\circ-t_n^\circ\rangle_i .
	\]
	The average of the circles of an incident band selects only the trivial coarse character on each sheet, since the set is invariant under the coarse translations.
	Its graph still has mean zero, now on every coarse cell.
	Using Poincar\'e on that cell and the scaled trace inequality gives
	\[
		\left|\av_{P_n}\langle t_s^\circ\rangle_i\right|
		\le Ch_n\|\Pi_0\nabla t_s^\circ\|_2 .
	\]
	This remains true for two cosets by averaging the two bounds.
	The multiplier on this character equals one apart from the power of the sheet index.
	Thus the extra mixed term costs at most \(C\tau_n\) in the energy pairing on these sheets.
	Its circular coefficient for a graph test has size at most \(C\tau_n|x_{m,n}|\) in \eqref{eq:repform}.

	For \(n\av_{P_n}\mu_i\Delta w_n(p_i)\), \(\Delta w_n=w_{n+1}-w_n\), the discrete composition estimate gives
	\[
		[n\mu_iD^2\Delta w_n(p_i)]_\rho+[nD\Delta w_n(p_i)]_\rho
		\le C n b_n=C\tau_n^2\lambda_n .
	\]
	At most one relative density occurs, costing \((\tau_n\sqrt{\ell_n})^{-1}\) and leaving \(O(\tau_n\sqrt{\lambda_n})\).
	Mean mass uses \(|m_n|\) directly.

	For the self term let \(\Lambda_{\rm ax,i}=\log(4\pi c/(\tau_n\mu_i))\).
	Since \(\partial_{\mu_i}\Lambda_{\rm ax,i}=-1/\mu_i\), the second relative mass derivative per neck is
	\[
		\partial_{\mu_i}^2\left[-\frac{C_n^2\mu_i^2}{2\pi}
		\left(\Lambda_{\rm ax,i}+\tfrac12\right)\right]
		=-\frac{C_n^2}{2\pi}(\ell_n-2\log\mu_i-2).
	\]
	The \(\ell_n\) term agrees on mean-zero densities, has zero mixed mean term and costs \(O(\tau_n^2\ell_n)\) on means.
	For the rest use the logarithm series and
	\[
		C_n^2/h_n^2=\tau_n^2,\qquad
		[\log\mu]_\rho\le C,\qquad
		\tau_n\|\delta\mu\|_{\pm,n}\le C S_n^\pm/\sqrt{\ell_n}.
	\]
	The last bound uses \(\tau_n\sqrt{\ell_n}\le C\) on constants.
	Hence this error costs \(C S_n^+S_n^-/\ell_n\).

	\emph{The local remainder.}
	For the estimates on site arrays, use \(\zeta_i=(p_i,\mu_i,Y_+,Y_-,G_+,G_-)\).
	The mass coordinate differs from \(v\) in Section~\ref{sec:neck} by the constant one, so the two sets of differentials agree.
	Write \(\|\cdot\|_{\rm coef}\) for the sum of the positive array norms through two \(\zeta_i\)-derivatives, with operator norms on the open slots.
	For a \(G_\pm\) slot include the \(C^{k-1,\mu}\) density and its derivative in a strong direction, using \(C^{k,\mu}\) angular inputs.

	For the higher derivatives of the background put \(\varepsilon_{w,+}=\max_{s=n,n+1}\|w_s\|_{C^{k+16}}\).
	Apply discrete composition to periodic functions at \(p_i^0+u^{\rm a}_{ni}\), using \([u^{\rm a}_n]_\rho\le C\eps\) by \(\mathcal B_0\).
	By \eqref{eq:neckjet},
	\[
		\|(w_s(p_i),Dw_s(p_i),H_r,(H_r-H_0)/r)\|_{\rm coef}
		\le C \varepsilon_{w,+},\qquad k+2+6+3+2\le k+16 .
	\]
	Jet differences retain \(\|\Delta w_n\|_{C^{k+16}}\).
	The centered quotients in \eqref{eq:neckframe} extend smoothly at \(\eta=0\).

	Apply the multilinear estimate after \eqref{eq:repproduct} to the analytic maps of Lemmas~\ref{lem:angles}--\ref{lem:neckestimates}.
	Besides the geometric deviations the small arguments are
	\[
		\mu_i-1,\quad \tau Y_\pm,\quad \tau G_\pm,\quad b,\quad b\Lambda_{\rm ax,i},
		\qquad b\partial_b(b\Lambda_{\rm ax,i})=b\Lambda_{\rm ax,i}-b .
	\]
	On functions of \(b\) the mass derivative is \(\mu_i^{-1}b\partial_b\).
	Multiplication and subtraction of the angular mean have adjoints preserving the density space.

In the proof of \eqref{eq:threeerrors}, the bounded entries \(Y_\pm,G_\pm\) enter the shapes only through \(\tau Y_\pm,\tau G_\pm\).
Taylor expansion on the segment from \((0,0)\) to \((r_n,\tau)\), with \(H_r,Y,G\) fixed, holds in the coefficient norm.
Indeed each derivative of a shape along this segment costs \(O(\tau)\), since \(r_n=c\tau/n\).
The same argument applies to the angular densities.
In \eqref{eq:translatedjet} retain the factor \(r_n\) in \(H_r-H_0\).

	In \eqref{eq:necktransfer} the two \(P_\pm^0\) occur with opposite signs and the constant density kills both \(G_\pm\) and their variations.
	The growing logarithm multiplies \(|s_0|^2\), with \(\|s_0\|_{\rm coef}\le C \varepsilon_{w,+}\).
	Collect \(R_i^{\rm coarse}\) and \(R_i^{\rm fine}\) over the sites of band \(n\) into arrays \(R^{\rm coarse}\) and \(R^{\rm fine}\).
	By \eqref{eq:threeerrors} we have
	\[
		\begin{aligned}
			\|R^{\rm coarse}-R^{\rm fine}\|_{\rm coef}
			&\le C(n^{-1}\|\Delta w_n\|_{C^{k+16}}+\eta+\varepsilon_{w,+}+\lambda_n \varepsilon_{w,+}^2),\\
			\|R^{\rm fine}\|_{\rm coef}
			&\le C(\tau_n+\beta_n^2+\beta_n \varepsilon_{w,+}),\qquad
			\|R^{\rm coarse}\|_{\rm coef}\le C\eps_* .
		\end{aligned}
	\]

	Let \(Z_n^+\) be the sum of the positive array norms of \(\delta\zeta_i[x]\), using \(C^{k,\mu}\) in the angle.
	For \(\delta\zeta_i[y]\) let \(Z_n^-\) be the corresponding sum in the negative norms, with \(L^2\) in the angle.
	By \eqref{eq:repdirections}, \eqref{eq:reptrace} and \eqref{eq:repneckdata},
	\[
		\begin{aligned}
			\sum_n n^{2\alpha}\tau_n^2(Z_n^+)^2
			&\le C\|x\|_{\mathscr X}^2,\\
			\sum_n n^{-2\alpha}\tau_n^2(Z_n^-)^2
			&\le C\|Y\|_{\mathscr H}^2 .
		\end{aligned}
	\]
	Use equivalent trace weights on the two sheets.
	For weak angular tests pair the \(L^2\) trace with the differentiated density, reversing the two derivatives for a scalar test against a strong angular direction.
	Since \(D^2\zeta_i=0\), the dual bound is
	\[
		C\eps_*\sum_n\tau_n^2 Z_n^+Z_n^-
		\le C\eps_*\|x\|_{\mathscr X}\|Y\|_{\mathscr H}.
	\]
	For the graph representation denote the \(Y_\pm\) coefficient and the \(G_\pm\) density of \(D^2R_i^{\rm coarse}[\delta\zeta_i[x],\,\cdot\,]\) by \(a_{Y,i}^\pm,a_{G,i}^\pm\).
	Their positive norms are at most \(C\eps_* Z_n^+\).
	The corresponding entry of \eqref{eq:repform} is
	\[
		\mathfrak b_{si}^{\rm rim}=\frac{C_n^2}{\hat h_s\tau_n}a_{Y,i}^\pm+
		\frac{C_n^2}{\hat h_s r_n\tau_n}
		\big(a_{G,i}^\pm-\langle a_{G,i}^\pm\rangle_i\big).
	\]
The two factors are \(\tau_n h_n^2/\hat h_s\) and \(\tau_n h_n/(c\hat h_s)\).
Thus the strong norm costs \(C\eps_*\tau_n Z_n^+\), square summable with weight \(n^{2\alpha}\) by the preceding estimate.
In the dual norm the mean subtraction in the second term gives the factor \(r_n\) in \eqref{eq:reptrace}.

	The coefficients involve only finitely many neighbors and are continuous on admissible segments by the above formulas.
	The strong representation holds directly for \(x\in\mathscr X\) and the dual bound extends by energy density.
	Lemma~\ref{lem:repflat} and a Neumann series give the inverse.
\end{proof}

\subsection{Correction on the full sequence}

\begin{proposition}\label{prop:repair}
	Assume the hypotheses of Lemma~\ref{lem:perturb}.
	If \(r=D\mathcal J(\bar z)\in\mathscr Y\) and \(K_*\|r\|_{\mathscr Y}\) is sufficiently small, there is a correction \(x\in\mathscr X\) such that
	\[
		D\mathcal J(\bar z+x)=0,\qquad
		\|x\|_{\mathscr X}\le C\|r\|_{\mathscr Y}.
	\]
	The equation holds on all finite tests in the prescribed symmetry class.
	Writing \(x_d,x_m,x_c,x_t\) for the components of the correction, we have on \(e=(n,n+1)\)
	\begin{equation}\label{eq:repcorrection}
		\frac{E_e(\rho_e x_d)}{h_n}+|x_{m,n}|
		+\frac{|x_{c,n}|+\|\nabla x_{t,n}\|_{\sharp,n}}{\hat\tau_n}
		\le\frac{C\|r\|_{\mathscr Y}}{n^\alpha\tau_n}.
	\end{equation}
	The constants are independent of the band and group indices and of \(J\).
\end{proposition}

\begin{proof}
	For \(x\in\mathscr X\) apply \eqref{eq:repedges} to the array part of \(X=\mathfrak M x\) with \(\nu=-1\).
	Then
	\[
		n^\alpha\sqrt{\omega_n}\, E_e(\rho_e x_d)\le C\|x\|_{\mathscr X},
		\qquad \|\rho_n x_{v,n}\|_2\le h_n^{-1}E_e(\rho_e x_d),
	\]
	where \(x_{v,n}\) is the relative density component.
	By \(h_n\sqrt{\omega_n}\ge\tau_n\), \(\hat\tau_n\asymp\tau_n\), \eqref{eq:repdirections} and strong interpolation, both the left side of \eqref{eq:repcorrection} and the \(k+12\) interpolation bounds are at most \(C\|x\|_{\mathscr X}/(n^\alpha\tau_n)\).
	Write \(r=D\mathcal J(\bar z)\) and take \(r_X=2\|\mathscr L_0^{-1}\|_{\mathscr Y\to\mathscr X}\|r\|_{\mathscr Y}\).
	By Lemma~\ref{lem:repflat}, the inverse norm is uniformly bounded.
	On \(\|x\|_{\mathscr X}\le r_X\), the translations near disks persist and \(\eps\) in \eqref{eq:background} increases by at most \(C K_*\|r\|_{\mathscr Y}\).
	The smooth \(w_s\) and their differences remain fixed.

	For \(x,x'\) in the ball, integrate \((D^2\mathcal J-\mathscr L_0)(x-x')\) along the segment from \(\bar z+x'\) to \(\bar z+x\) on finite tests.
	Apply Lemma~\ref{lem:perturb} to the dual pairing and Minkowski's inequality to its graph coefficients on each finite set of sheets.
	By exhaustion,
	\[
		\begin{aligned}
			&\|D\mathcal J(\bar z+x)-D\mathcal J(\bar z+x')
			-\mathscr L_0(x-x')\|_{\mathscr Y}\\
			&\qquad\le C(\eps_*+K_*\|r\|_{\mathscr Y})\|x-x'\|_{\mathscr X}.
		\end{aligned}
	\]
	Taking \(x'=0\) gives \(D\mathcal J(\bar z+x)\in\mathscr Y\).
	For small data \(x\mapsto x-\mathscr L_0^{-1}D\mathcal J(\bar z+x)\) is a \(1/2\)-contraction of the ball into itself, with initial displacement at most \(r_X/2\).
	Its fixed point satisfies \eqref{eq:repcorrection}.
	Stationarity extends from finite smooth tests, preserved by \(\mathfrak M^{\pm1}\), by \(H^1\) density and trace.
\end{proof}

We conclude with a sufficient bound for the residual in Proposition~\ref{prop:repair}.
Suppose it is the sum over \(n\) of
\[
	\av_{P_n}(a_{ni}'\cdot\dot u_{ni}^{\rm a}+b_{ni}'\dot v_{ni}^{\rm a})
	+p_n'\dot m_n+q_n'\dot c_n
\]
and the graph functional \eqref{eq:repform}.
Let \(e_n\) bound the absolute values of these four coefficients and the local scaled \(C^{k-1,\mu}\) norms of \(\mathfrak b_n^{\rm div},\mathfrak b_n^{\rm vol},\mathfrak b_n^{\rm rim}\), using angle norms for the circle entries.
Then
\begin{equation}\label{eq:cost}
	\|r\|_{\mathscr Y}
	\le C\left(\sum_n n^{2\alpha}h_n^{-14} e_n^2\right)^{1/2}.
\end{equation}
Each projection is a translation average with phases.
With \(O(h_n^{-2})\) characters and maximum weight \(O(h_n^{-6})\), the strong cost on one sheet before \(n^\alpha\) is \(Ch_n^{-7}e_n\).
Parseval bounds the positive mean square norms by \(Ch_n^{-6}e_n\).
The two extra losses occur on separate tests,
\[
	(\tau_n\sqrt{\ell_n})^{-1}\le C/h_n,\qquad
	\hat h_n |I_n|/|\T|\le C/h_n,\qquad
	\|\varphi_n|_{\rm circles}\|_{-,n}\le C\|\nabla\varphi_n\|_{-,n},
\]
using \eqref{eq:reptrace} for the last bound.
For \(y=\mathfrak M Y\) the resulting dual bound is \(C\sum_n h_n^{-7}e_n Q_{-,n}(y)\).
Cauchy--Schwarz with weights \(n^{\pm\alpha}\) and \eqref{eq:repdirections} give \eqref{eq:cost}.

\section{Summation of the equations for the slowly varying fields}\label{sec:slow}

We impose zero incoming flux at the first sheet and zero limiting height and displacement at infinity.
The terminal sums gain the two derivatives used in the curvature term.

Write \(j=j(n),\ h=h_n,\ t=t_j\).
By \eqref{eq:scales}, \(b_n=h_n\beta_n=C_n\lambda_n,\ nb_n=\tau_n^2\lambda_n\) and
\begin{equation}\label{eq:slowbounds}
	\begin{aligned}
		\lambda_n&\asymp\log t_j,\qquad
		\sup_n \beta_n(1+t_j)\le C,\\
		\sup_n \tau_n^2\lambda_n(1+t_j)^2&\le C/\log J,\qquad
		\sum_{j(n)=j} b_n\le C/(t_j^2\log t_j).
	\end{aligned}
\end{equation}
Since \(\sum_{j(n)=j}n\asymp L_j^2\), the last bound is sharp up to constants.
Neighboring scales are comparable and \(\sup_n\lambda_n h_n(1+t_j)\lesssim J^{-4}\log J\).

Let \(\mathcal P_n\) project onto the material modes \(|\kappa|\le t_{j(n)}\) in \(y\in\T\), and \(n_{\rm in}(\kappa)\) be the first index retaining \(\kappa\).
Extend all unknowns by zero, so \(\mathcal P U=U\) for \(\mathcal P=\operatorname{diag}(\mathcal P_n)\).
Fix \(a_*\ge30,\ \gamma_0=1/16\) and an integer \(s\ge10\).
Put
\begin{equation}\label{eq:sloww}
	\begin{aligned}
		\Omega_j(\kappa)&=\exp\big(a_*|\kappa|-\gamma_0|\kappa|^2/t_j\big)
		\quad (|\kappa|\le t_j),\\
		|U|_d&=\sum_{\kappa\in\Z^2}(1+|\kappa|)^d
		\sup_n\Omega_{j(n)}(\kappa)\|\widehat U_n(\kappa)\|.
	\end{aligned}
\end{equation}
Beyond \(t_j\) we extend \(\log\Omega_j\) by its tangent as a function of \(|\kappa|\).
We use \(d=s-1,s,s+1\), with scalar, vector or cell norms.

The increasing concave logarithm has slope at least \(a_*-2\gamma_0\) and vanishes at zero.
Thus \(\Omega_j\) is submultiplicative, and weighted convolution gives \(|M(U,V)|_d\le\|M\|\,|U|_d|V|_d\) for bounded bilinear \(M\) and \(d\ge0\).
Moreover \(\partial_{t_j}\log\Omega_j=\gamma_0\min(1,|\kappa|^2/t_j^2)\), so \(1\le\Omega_{j+1}/\Omega_j\le e^{\gamma_0}\) on all modes.

An estimate \(A=O_d(c_n)\) for positive \(c_n\) means \(|(A_n/c_n)_n|_d\le C\).
Such factors multiply inside the supremum, e.g. \(|((1+t_{j(n)})^{-1}\partial^2 u_n)_n|_s\le |u|_{s+1}\) for retained \(u\).
The retained spaces are closed in weighted \(\ell^1_\kappa(\ell^\infty_n)\).
Only tests need have finite support in \(n\).

Define three operators on retained sequences, componentwise at \(\kappa\) and for \(n\ge n_{\rm in}=n_{\rm in}(\kappa)\), by
\begin{equation}\label{eq:slowsums}
	\begin{aligned}
		\widehat{\mathcal I U}_n&=\frac1n\sum_{m=n_{\rm in}}^{n}\widehat U_m,\qquad
		\widehat{\mathcal B U}_n=\sum_{m=n}^\infty b_m\widehat U_m,\\
		\widehat{\mathcal R U}_n&=\frac{1}{\omega_n b_n}
		\sum_{m=n_{\rm in}}^{n}m b_m\widehat U_m .
	\end{aligned}
\end{equation}
All three sums in \eqref{eq:slowsums} vanish for \(n<n_{\rm in}\).
We use \(\mathcal I,\mathcal R\) for mass and position, and \(\mathcal B\) for the terminal equations (Figure~\ref{fig:sums}, with \(\mathbf X=(Z,\mathbf p,u),\ Y=(o,V)\)).

\begin{figure}[htbp]
	\centering \DiagramSums
	\caption{Summation at a fixed frequency and the order of elimination.}\label{fig:sums}
\end{figure}

For \(d\ge0\) we claim that
\begin{equation}\label{eq:slowgain}
	|\mathcal I U|_d+|\mathcal R U|_d+
	(\log J)|\mathcal B U|_{d+2}\le C |U|_d .
\end{equation}
For \(j\ge1\) use \(\omega_n b_n\gtrsim L_j/(t_j^2\log t_j)\) and \(\sum_{j(m)=i}m b_m\lesssim L_i/(t_i^2\log t_i)\).
The weighted row sums of both forward operators are bounded by
\[
	C\sum_{i\le j}e^{\gamma_0(j-i)}\frac{L_i}{L_j}
	\left(1+\frac{j-i}{J}\right)^3\le C',
\]
since \(e^{\gamma_0}<1.3\).
For \(j=0\) use \(\sum_{m\le n}m^2\le n^3,\ \lambda_m\asymp\log J\).

Put \(K_\kappa=1+|\kappa|\).
When \(0<|\kappa|\le t_j\) and \(i\ge j\), we have
\[
	\frac{K_\kappa^2}{t_i^2}\frac{\Omega_j(\kappa)}{\Omega_i(\kappa)}
	\le C\Omega_j(\kappa)
	\big(\Omega_i(\kappa)^{-1}-\Omega_{i+1}(\kappa)^{-1}\big).
\]
Indeed, \(0\le x=\gamma_0|\kappa|^2/(t_i t_{i+1})\le\gamma_0\), and \(1-e^{-x}\ge e^{-\gamma_0}x\).
By \eqref{eq:slowbounds} group \(i\) contributes to \(K_\kappa^2\Omega_j|\widehat{\mathcal B U}_n|\) at most
\[
	\frac{C}{\log t_i}\Omega_j(\kappa)
	\big(\Omega_i(\kappa)^{-1}-\Omega_{i+1}(\kappa)^{-1}\big)
	\sup_{m\ge n}\Omega_{j(m)}(\kappa)\|\widehat U_m(\kappa)\|.
\]
Telescope, using \(\sum_{i\ge j}t_i^{-2}\le C/t_j\) at zero, then take \(\sup_n\) and sum with weight \(K_\kappa^d\).
This gives \eqref{eq:slowgain}.
Monotonicity alone gives
\begin{equation}\label{eq:slowtail}
	\Omega_j(\kappa)|\widehat{\mathcal B U}_n(\kappa)|
	\le\frac{C}{t_j\log t_j}
	\sup_{m\ge n}\Omega_{j(m)}(\kappa)|\widehat U_m(\kappa)|
\end{equation}
for retained \(\kappa\).
Starting the same estimates at \(\max(j,j(M+1))\) and bounding a partial group by the full one gives, for \(P_{>M}U=(\mathbf 1_{\{n>M\}}U_n)_n\),
\[
	\|\mathcal B P_{>M}\|_{d\to d+2}
	+\|P_{>M}\mathcal B\|_{d\to d+2}
	\le C/\log t_{j(M+1)} .
\]

We now use \(u_n\) for a smooth displacement field on \(\T\). Its samples, with the signed correction in \eqref{eq:slowfields}, give the array \(u_n^{\rm a}\) of \eqref{eq:graph}.
Put \(F_n=\mathrm{id}+u_n\) and \(Z_n=w_n\circ F_n\).
Use independent fields \(\mathbf p_n\) for \(Dw_n\circ F_n\), \(f_n\) for relative mass, and \(D_n,g_n\) for displacement and physical height increments in units of \(b_n\), pulled back by \(F_n\).
Our balls have sum norms
\[
	|\mathbf X|_{s+1}+|f-1|_s+|D|_{s-1}\le\eps,\qquad
	|g-1/\pi|_s\le r_g,\qquad \mathbf X=(Z,\mathbf p,u).
\]
Here \(r_g\) is fixed and small.
At unit mass and zero slope, \eqref{eq:neckgap} gives \(2a_i\log(2r_n/a_i)=(C_n/\pi)(\lambda_n+O_c(1))\).

Write \(\partial=\partial_y\).
In mesh units,
\begin{equation}\label{eq:slowdelta}
	\delta_n=\beta_n D_n,\qquad
	|\delta|_s\le C|D|_{s-1},\qquad
	|\delta/\beta|_{s-1}=|D|_{s-1}.
\end{equation}
Indeed \(\beta_n K_\kappa\le C\) on retained modes by \eqref{eq:slowbounds}.

Suppose first that \(q=F_n(y)+h_n U(y)\), with \(|U|_s\) bounded.
The displacement \(F_n^{-1}(q)-y=h_n B(y)\) is determined by
\begin{equation}\label{eq:slowmove}
	B=U-\int_0^1 Du_n(y+\theta h_n B) B\,d\theta .
\end{equation}
For \(\operatorname{supp}\widehat A_n\subset\{|\kappa|\le t+1\}\) the character expansion in the extended algebra gives
\[
	|A(y+\theta h B)|_d\le C |A|_d
	\exp\big(C\sup_n h_n(t_j+1)|B|_d\big),\qquad 0\le\theta\le1.
\]
The term of degree \(a\) carries \((h_n|\kappa|)^a/a!\), also for H\"older algebra coefficients.
Consider the integral in \eqref{eq:slowmove} on the ball \(|B|_s\le 2|U|_s+1\).
Differentiation of the translated \(Du_n\) with respect to \(B\) costs a factor at most \(C h_n(t_j+1)\) in the series bound.
Differentiation of the final factor \(B\) leaves just the translated \(Du_n\).
Since \(\sup_n h_n(t_j+1)=o(1)\) and \(|u|_{s+1}\le\eps\), the Lipschitz constant is at most \(C\eps(1+o(1))<1/2\).
The integral vanishes at zero, so the right hand side maps the ball into itself.
Analytic contraction gives uniform derivative bounds on smaller balls and the actual inverse for real data.

For a neck of band \(m\), the physical center is \(F_m(y)+h_m o_{mi}(y)\), with \(|o|_s\) bounded as in Section~\ref{sec:cells}.
On independent inputs we evaluate the two ends on their respective sheets \(d=m,m+1\).
Put
\[
	\begin{aligned}
		U^{(m)}&=o_{mi},\qquad U^{(m+1)}=o_{mi}-\delta_m,\\
		q_{mi}^{(d)}&=F_d(y)+h_m U^{(d)}(y),\\
		E_m&=u_{m+1}-u_m-b_mD_m .
	\end{aligned}
\]
Since \(h_m\delta_m=b_m D_m\), the difference of the upper and lower evaluation points is \(q_{mi}^{(m+1)}-q_{mi}^{(m)}=E_m(y)\).
Apply \eqref{eq:slowmove} on each sheet with step \(h_m\) and displacement \(U^{(d)}+\theta c e\), allowing the cutoff \(t+1\) on the upper sheet.
This gives
\[
	F_d^{-1}(q_{mi}^{(d)}+\theta r_m e)=y+h_m B^{(d)},\qquad
	\sup_{0\le\theta\le1}|B^{(d)}|_s\le C .
\]
Using the lower point on both sheets would require control of \(E_m/h_m\).

For sheet \(n\) or edge \((n,n+1)\) use
\begin{equation}\label{eq:slownorms}
	\mathcal N_0(A)=|A|_s,\qquad
	\mathcal N_1(A)=|A/\beta|_{s-1}.
\end{equation}
Neighboring weights are comparable.
On retained outputs \(\mathcal N_0\le C\mathcal N_1\) by \eqref{eq:slowdelta}.
With costs taken inside the supremum over \(n\), the operator bounds from order \(s\) are
\[
	\begin{array}{c|cc}
		&\mathcal N_0&\mathcal N_1\\ \hline
		h_n\partial&Ch_n(1+t)&C/(n\lambda_n)\\
		\lambda_n h_n\partial&C\lambda_n h_n(1+t)&C/n
	\end{array}
\]
since \(h_n/\beta_n=1/(n\lambda_n)\).
We use smallness of the last entry only for \(n\ge L_0\).

For \(|\Im y_2|\le a_*+3\) the map \(\vartheta\mapsto y_2-2\eta\sin\vartheta\) contracts \(|\vartheta-y_2|\le1\) for small \(\eta\).
The stretches and square root in \eqref{eq:area} stay near one.
After rotating the base point to azimuth zero, the frame increments \(\sin(\eta x)/\eta,\ (\cos(\eta x)-1)/\eta\) are regular in the local difference \(x\).
Contour shifting in the periodic base variable gives \(|\widehat A(\kappa)|\le C e^{-(a_*+2)|\kappa|}\) for the coefficients and their fixed derivatives.

Put \(\Theta_n=1+t_{j(n)}\) and multiply \(\Omega_{j(n)}\) by \(e^{\rho|\kappa|/\Theta_n}\), \(0<\rho\le1\).
This factor is submultiplicative and at most \(e\) on retained inputs.
Thus \eqref{eq:slowmove} still holds with the extra weight.
Halve \(\rho\) at a neighbor and use \(0<\rho'<\rho\) for translating a previously formed expression, since
\[
	\frac{(h_n|\kappa|)^a}{a!}
	e^{-(\rho-\rho')|\kappa|/\Theta_n}
	\le \left(\frac{h_n\Theta_n}{\rho-\rho'}\right)^a.
\]
The majorant is geometric for large \(J\), and each projection resets \(\rho\) after finitely many operations.
A further fixed strip loss bounds \(\partial^a\), \(a\ge1\), from order \(s\) by \(C_a(\Theta_n)^a\) at order \(s\) and \(C_a(\Theta_n)^{a-1}\) at order \(s-1\).
For differences use
\[
	\frac{A(y+h_n B)-A(y)}{h_n}
	=\int_0^1\partial A(y+\theta h_n B)B\,d\theta .
\]
The integrand is bounded at order \(s-1\) with a positive extra weight.
Thus the table applies also to differences, each further \(h_n\partial\) costing \(Ch_n\Theta_n\).
Majorants on a larger ball give the same bounds for one input differential.

For a test translated by \(h_n B(y)\), the adjoint applied to a coefficient \(A(y)\) has Fourier coefficient
\begin{equation}\label{eq:slowadjoint}
	\widehat{A(y)\exp(-i h_n\kappa\cdot B(y))}(\kappa).
\end{equation}
For \(|\kappa|\le t+1\) the nonconstant terms in the exponential satisfy
\[
	(h_n|\kappa|)^a\le(h_n \Theta_n)^a,\qquad
	\frac{(h_n|\kappa|)^a}{\beta_n K_\kappa}
	\le\frac{(h_n \Theta_n)^{a-1}}{n\lambda_n}\qquad(a\ge1).
\]
Summing the products of \(A\) and \(a\) factors of \(B\) with divisor \(a!\) gives the same table.
Each test derivative costs \(\Theta_n\) or one order.
At arbitrary \(\kappa\) the algebra bound gives
\[
	C\exp\big(-(a_*-2\gamma_0)|\kappa|+C h_n|\kappa|\big)
\]
for bounded \(A,B\), also under uniform integration.
Fixed powers of \(\Theta_n\) and \(K_\kappa\) leave the tail beyond \(t\) bounded by \(C_r e^{-(a_*-1)t}\) in real \(C^r\).

Write \(U^+_n=U_{n+1}\) for any sequence and set \(B_n^{\mathrm{tr}}(y)=y+b_n V_n^{\mathrm{tr}}(y)\), where
\[
	V_n^{\mathrm{tr}}=-D_n-
	\int_0^1 Du_{n+1}(y+\theta b_n V_n^{\mathrm{tr}}) V_n^{\mathrm{tr}}\,d\theta .
\]
Since \(\sup_n b_n(1+t)=o(1)\), \eqref{eq:slowmove} gives a unique small Lipschitz solution at order \(s-1\).
The equation for \(\beta V^{\rm tr}\) has data \(u_{n+1},-\delta_n,h_n\).
Its order \(s\) solution agrees with \(\beta V^{\rm tr}\) by uniqueness at order \(s-1\).
Hence
\[
	|V^{\mathrm{tr}}|_{s-1}+|\beta V^{\mathrm{tr}}|_s\le C|D|_{s-1},
	\qquad F_{n+1}\circ B_n^{\mathrm{tr}}=F_n+E_n .
\]
When \(E_n=0\) this map identifies equal physical points.
Projecting the height and gradient increments gives
\begin{equation}\label{eq:slowterminal}
	\begin{aligned}
		u&=-\mathcal B D,\\
		Z_n&=\mathcal P_n\big(Z_{n+1}\circ B_n^{\mathrm{tr}}-b_n g_n\big),\\
		\mathbf p_n&=\mathcal P_n\big(\mathbf p_{n+1}\circ B_n^{\mathrm{tr}}
		-b_n(DF_n)^{-T}\nabla g_n\big),
	\end{aligned}
\end{equation}
with \(Z,\mathbf p\) tending to zero.
For \(U=Z,\mathbf p\), respectively, put \(H_Z=g,\ H_{\mathbf p}=(DF)^{-T}\nabla g\).
After subtracting \(\mathcal P_n U_{n+1}\) and summing from infinity, the corresponding equation is
\begin{equation}\label{eq:slowback}
	U=-\mathcal B\mathcal P\left(
	H_U-\int_0^1 \partial U^+(y+\theta b V^{\mathrm{tr}}) V^{\mathrm{tr}}\,d\theta
	\right),
\end{equation}
where \(b=(b_n)\).
Indeed, writing \(L_U\) for the parenthesis,
\[
	\mathcal P_n U_{n+1}-U_n=b_n\mathcal P_n L_{U,n},\qquad
	\mathcal P_n\mathcal P_{n+1}=\mathcal P_n .
\]
Summation and differencing are inverse by \eqref{eq:slowtail}.
Since \(|\nabla g|_{s-1}\le |g|_s,\ |\partial U^+|_s\le C|U|_{s+1}\) and an argument variation costs \(C\sup_n b_n(1+t)\), we obtain
\[
	|L_U|_{s-1}+\operatorname{Lip}_{s-1} L_U\le C,\qquad
	|\mathcal B\mathcal P L_U|_{s+1}
	+\operatorname{Lip}_{s+1}(\mathcal B\mathcal P L_U)\le C/\log J
\]
by \eqref{eq:slowgain}.
It remains to solve for \(D,g\) as Lipschitz functions of \(\mathbf X\).

\section{The variational equations on a cell}\label{sec:cells}

At each refinement we split the mass and displacement of the two new cosets into common and signed parts.

\subsection{Cells, phases and admissible variations}

\begin{figure}[htbp]
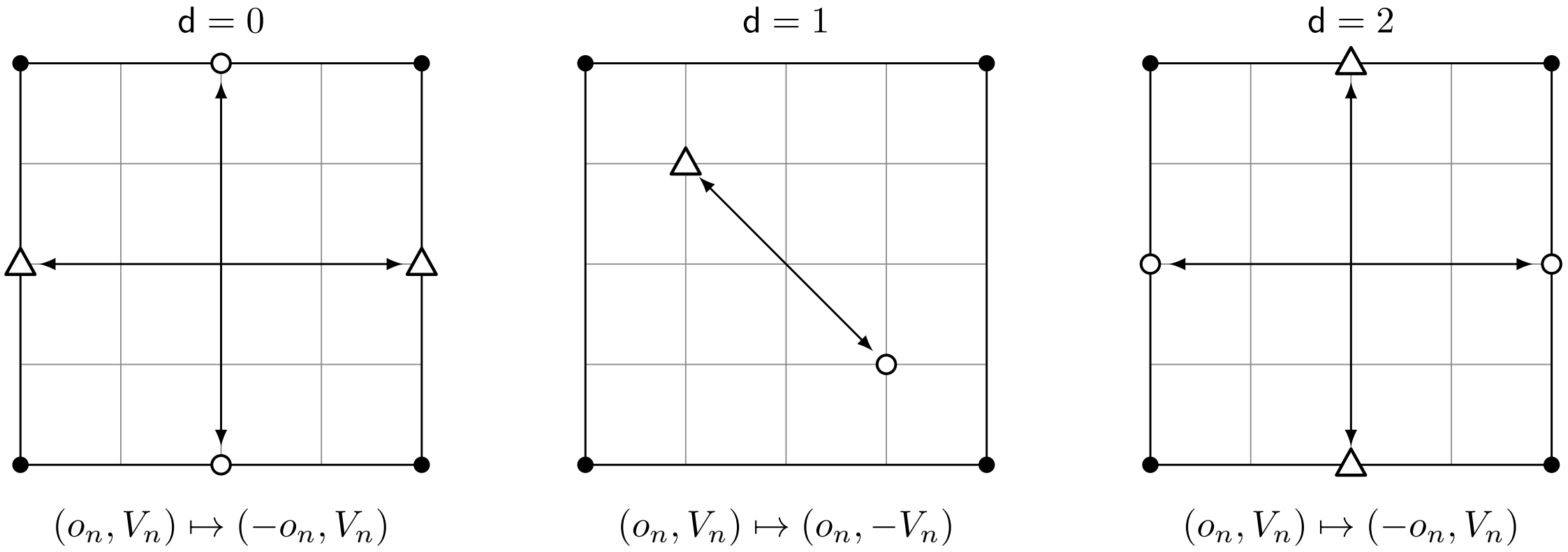

	\centering \DiagramCosets
	\caption{The half-turn on three successive pairs of cosets, \(\mathbf t_*=(1/4,1/4)\).}\label{fig:cosets}
\end{figure}

Let \(N\) end the old group and \(\mathsf{d}=n-N-1\) denote depth in group \(j\).
With origin in \(P_N\), the two cosets in old lattice coordinates are
\[
	\mathbf b_*+\mathsf{d}\mathbf t_*,\quad \mathbf c_*+\mathsf{d}\mathbf t_*,
	\qquad \mathbf b_*=(1/2,0),\quad \mathbf c_*=(0,1/2),\quad
	\mathbf t_*=(1/4,\pm1/4).
\]
Here \(\mathbf t_*\) is half a step along the new first axis, with the sign of the turn.
Fix \(L_j/3\le L'_j\le 2L_j/3\) integral and set, for \(0\le \mathsf{d}<L'_j\),
\[
	(o_{ni},v^o_{ni})=\pm(o_n,V_n/\lambda_n),\qquad
	Y_n=(o_n,V_n)=\mathcal P_n Y_n .
\]
Use \(+\) on the translate of \(\mathbf b_*\) and \(-\) on that of \(\mathbf c_*\) (circles and triangles in Figure~\ref{fig:cosets}).
Elsewhere, including group zero, \(Y_n=0\).

On sheet \(n\) use a cell \(\mathcal C_n\) in \(h_n\) units with period lattice
\[
	h_n^{-1}
	\begin{cases}
		\Lambda_{j-1}&\text{at a refinement into group }j,\\
		\Lambda_{j-1}&\text{on an ordinary edge incident to a signed band},\\
		\Lambda_j&\text{otherwise, including sheet one}.
	\end{cases}
\]
The first two cases give double cells.
Use the common coarse period on shared traces at a refinement.
For periodic extension \(I_c\) to a double cell, normalized area and site averages give
\[
	I_c^*b(\xi)=\tfrac12(b(\xi)+b(\xi+a)),\qquad
	a\in h_n^{-1}(\Lambda_j\setminus\Lambda_{j-1}).
\]
There are finitely many cell types up to translation.
The circles at \(\xi_i\) have radii \(r_m/h_n=c h_m/h_n,\ m=n-1,n\), and their fourfold disks are disjoint.

For \(k_1\ge k+4\) take periodic \(W_n\) with
\[
	W_n=\mathcal P_nW_n,\quad \av_\xi W_n=0,\qquad
	W_n(y,\cdot)\in C^0(\mathcal C_n)\cap C^{k_1,\mu}_{\rm pw}(\mathcal C_n).
\]
Use sums of piecewise norms up to both sides of each circle.
On ordinary double cells write
\[
	W_n^{\mathrm{per}}=\tfrac12(I+\mathcal T)W_n,\qquad
	W_n^{\mathrm{fold}}=\tfrac12(I-\mathcal T)W_n,
\]
where \(\mathcal T\) translates by \(a\).
In \(|\cdot|_{d,\sigma}\) and \eqref{eq:slownorms} multiply the coefficient norms in \eqref{eq:sloww} by
\[
	\begin{cases}
		e^{\sigma \mathsf{d}}&\text{on }Y_n,\\
		e^{\sigma\min(\mathsf{d}_-,\mathsf{d}_+)}&\text{on the odd part of an ordinary double cell},\\
		1&\text{otherwise, including at a refinement}.
	\end{cases}
\]
Here \(\sigma>0,\ \mathsf{d}_\pm\) are the incident depths.
Use the same weights on corresponding densities.

\begin{figure}[htbp]
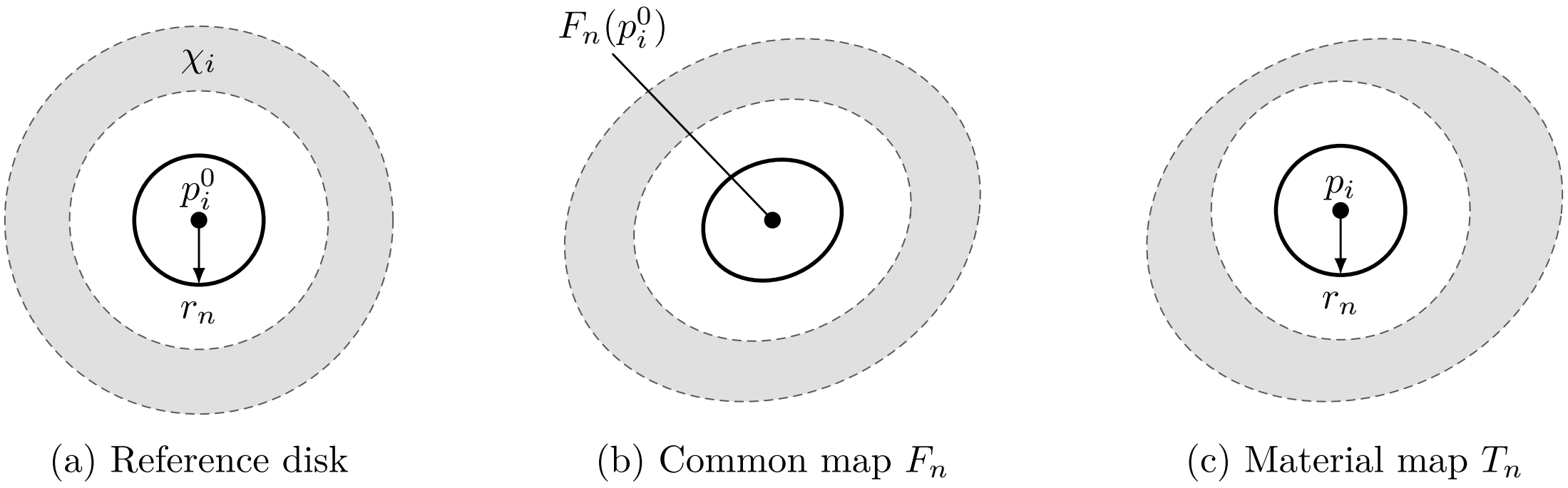

	\centering \DiagramMaterial
	\caption{The reference circles and their images under \(F_n\) and \(T_n\).}\label{fig:material}
\end{figure}

The background arrays and graphs in \eqref{eq:graph} are specified at phase zero by
\begin{equation}\label{eq:slowfields}
	\begin{aligned}
		p_i&=F_n(p_i^0)+h_n o_{ni}(p_i^0),&
		M_i&=C_n(f_n+v^o_{ni})(p_i^0),\\
		\psi_n(x)&=C_n W_n(x,x/h_n),&
		z_n(q)&=w_n(q)+\psi_n(T_n^{-1}q).
	\end{aligned}
\end{equation}
Here \(x,q\) are reference and physical coordinates, respectively.
At a reference site \(p_i^0\) in band \(n\), the center is \(p_i\) and the relative mass is the value of the function \(\mu_{ni}=f_n+v^o_{ni}\) at \(p_i^0\).
For \(\Delta\xi_i=\xi-\xi_i\) take \(\chi_i=\chi(h_n|\Delta\xi_i|/r_m)\) with \(\chi=1\) on \([0,2]\) and \(\chi=0\) on \([3,\infty)\).
Set
\begin{equation}\label{eq:material}
	\begin{aligned}
		T_n(x)&=F_n(x)+h_n\mathcal V_n(x,x/h_n),\qquad
		\mathcal V_n=\sum_i\chi_i(\xi)\mathcal V_{ni}(y,\xi),\\
		h_n\mathcal V_{ni}
		&=u_m(y-h_n \Delta\xi_i)+h_m o_{mi}(y-h_n \Delta\xi_i)-u_n(y).
	\end{aligned}
\end{equation}
Since \(y-h_n\Delta\xi_i\) evaluates to the reference center on band \(m\), both copies of its disk translate equally (Figure~\ref{fig:material}).

For phase averaging translate the lattice by \(\theta_{\rm ph}\in\T\) and evaluate at \((y,\xi)=(x,(x-\theta_{\rm ph})/h_n)\).
The site data are now sampled at \(p_i^0+\theta_{\rm ph}\).
At a circle of band \(m\) with translated center \(y\), use the trace arguments
\begin{equation}\label{eq:slowtrace}
	\big(y+r_m e(\varphi),\ \xi_i+(r_m/h_n)e(\varphi)\big),
	\qquad e(\varphi)=(\cos\varphi,\sin\varphi).
\end{equation}
The differential at evaluation is \(h_n^{-1}\nabla^{(n)}\), with \(\nabla^{(n)}=\nabla_\xi+h_n\partial\).
Integration by parts uses this same differential in the interior and the fast normal alone on a circle.

\begin{lemma}[The averaged graph equation]\label{lem:phase}
	Let \(B\) be a reference height density and \(D_i(y,e)\) circle densities with center \(y\), radius \(r_i\) and measure \(\hat h_n\,d\varphi/(2\pi|\T|)\).
	After phase averaging and division by \(\tau_n^2\), their pairing with a variation of \(W_n\) is
	\begin{equation}\label{eq:phasepair}
		\begin{aligned}
			&\av_{y,\xi}\frac{B(y,\xi)}n\,\dot W_n(y,\xi)\\
			&\quad+\frac{\hat h_n}{n h_n^2|\mathcal C_n|}
			\sum_{i\in\mathcal C_n}\av_y
			\left\langle D_i(y-r_i e,e)
			\dot W_n(y,\xi_i+(r_i/h_n)e)\right\rangle_e .
		\end{aligned}
	\end{equation}
	This pairing vanishes on all retained tests of zero cell mean if and only if the projected volume density is independent of \(\xi\) and each translated circle density has zero projection.
	If a test is extended periodically from a smaller cell, this assertion applies to the averages of the corresponding densities over its copies.
\end{lemma}

\begin{proof}
	By compatibility of the periods, \((x-\theta_{\rm ph})/h_n\) is uniform on \(\mathcal C_n\) and each site type occurs \(|\T|/(h_n^2|\mathcal C_n|)\) times.
	Use \(C_n/\tau_n^2=1/n\), \(y=p_i^0+\theta_{\rm ph}\) and the shift \(y+r_i e\mapsto y\) in \eqref{eq:slowtrace}.
	At each retained frequency, annihilating mean zero tests is equivalent to \(\mathscr F(\varphi)=\mathscr F(1)\av_\xi\varphi\).
	First choose tests supported off the circles.
	The remaining distributions on the circles vanish since arbitrary smooth traces extend into disjoint collars.
	For a periodic extension \(I_c\), a change of variables by the translation \(a\) in the second copy gives the pairing with \(I_c^*\) on the smaller cell, for both volume and circle integrals.
	The circle translation in \(y\) commutes with the slow projection.
\end{proof}

Take finitely supported tests with projection \(\mathcal P_n\) on each row, as follows.
\[
	\begin{array}{ll}
		\text{sheet }n&\dot W_n,\ \av_\xi\dot W_n=0,\qquad
		\zeta_n=\phi_n\circ F_n^{-1}\quad\text{(including constants)},\\
		\text{band }n&\dot f_n,\ \dot u_n,\qquad
		\dot v_n^o,\ \dot o_n\quad\text{where retained}.
	\end{array}
\]
The physical height test fixes centers and reference correction.
Position tests fix physical \(w_n\) and reference \(\psi_n\).
Writing \(h=h_n\), we get
\begin{equation}\label{eq:slowtest}
	\begin{aligned}
		\mathfrak d_i(y,\xi)&=\dot u_m(y-h \Delta\xi_i)+h_m\dot o_{mi}(y-h \Delta\xi_i)-\dot u_n(y),\\
		\dot T_n&=\dot u_n(y)+\sum_i\chi_i \mathfrak d_i,\\
		\dot A&=\big(1-\textstyle\sum_i\chi_i\big)\partial\dot u_n(y)
		+h^{-1}\sum_i \mathfrak d_i\otimes\nabla_\xi\chi_i,
	\end{aligned}
\end{equation}
since \(A=DT_n,\ \nabla^{(n)}(y-h \Delta\xi_i)=0\).
Split
\[
	\dot u_m(y-h \Delta\xi_i)-\dot u_n(y)
	=(\dot u_m-\dot u_n)(y)
	-h\int_0^1\partial\dot u_m(y-\theta h \Delta\xi_i)\Delta\xi_i\,d\theta .
\]
The first term vanishes on outgoing circles.
In the body variation at incoming circles replace it by \(-h_m\dot\delta_m\), where
\begin{equation}\label{eq:slowjump}
	\dot\delta_m=\mathcal P_m(\dot u_{m+1}-\dot u_m)/h_m .
\end{equation}
In \eqref{eq:slowtest} we make this replacement in \(\dot T_n\) and \(\dot A\) separately, leaving the integral in the preceding formula unchanged.
The two entries of the resulting test need not be the value and the derivative of one vector field.
The discarded modes are restored in Section~\ref{sec:fit}.

\subsection{Independent end data and the frozen equations}

Differentiate the physical integrals first, then extend the coefficients to independent \(D,\mathbf p,g\).
In \eqref{eq:material} put \(\nu_i=h_m/h_n\) and replace \(\mathcal V_{ni}\) by
\begin{equation}\label{eq:slowextension}
	-\mathbf 1_{\{m=n-1\}}\nu_i\delta_m
	-\int_0^1Du_m(y-\theta h_n \Delta\xi_i)\Delta\xi_i\,d\theta
	+\nu_i o_{mi}(y-h_n \Delta\xi_i).
\end{equation}
Evaluate the body differential by
\[
	A=DF_n+\nabla_\xi\mathcal V_n+h_n\partial\mathcal V_n,\qquad J_T=\det A,
\]
using \eqref{eq:slowextension} also in \(h_n\partial\mathcal V_n\).
By \eqref{eq:slowdelta} and the translation bounds, for each fixed fast order \(a\),
\[
	|\mathcal V|_{s;C^a_\xi}+|A-I|_{s;C^a_\xi}
	\le C_a(|u|_{s+1}+|D|_{s-1}+|o|_s).
\]
Thus \(A^{-1}\) is analytic on a small ball.

At \(F_n(y)\) substitute for value, gradient and Hessian
\[
	Z_n(y),\quad \mathbf p_n(y),\quad H_{2,n}(y)=
	\operatorname{sym}\big(\partial \mathbf p_n(y)(DF_n(y))^{-1}\big),
\]
with \(\operatorname{sym} M=(M+M^T)/2\).
Write differences as physical segment integrals before substitution.
For \(x_\theta=F_n^{-1}(F_n(y)+\theta h_n U)\) from \eqref{eq:slowmove}, use
\[
	(w_n,\nabla w_n)(F_n(y)+h_n U)\ \longmapsto\
	(Z_n,\mathbf p_n)(y)+h_n\int_0^1 (\mathbf p_n(x_\theta)\cdot U,K_n(x_\theta)U)\,d\theta ,
\]
where \(K_n=(\partial \mathbf p_n)(DF_n)^{-1}\).
At radius \(r=r_m\) write
\begin{equation}\label{eq:slowsecond}
	\frac{w(q+re)-w(q)-r\nabla w(q)\cdot e}{r^2}
	=\int_0^1(1-\theta)e^T D^2w(q+\theta re)e\,d\theta
\end{equation}
and substitute \(H_{2,n}\) at the corresponding material point.
The curvature at \(F_n\) becomes
\begin{equation}\label{eq:slowcurv}
	\mathcal H_n=\mathscr A_z-\operatorname{tr}\mathscr A_{Pq}
	-\mathscr A_{Pz}\cdot \mathbf p_n-\mathscr A_{PP}:H_{2,n},
\end{equation}
with coefficients at \((F_n,Z_n,\mathbf p_n)\).
For a physical velocity \(v\) at \(F_n(x)\) use the respective variations
\[
	\mathbf p_n(x)\cdot v,\qquad K_n(x)v,\qquad
	\partial H_{2,n}(x)[(DF_n(x))^{-1}v].
\]
These rules require no identity \(\nabla Z_n=(DF_n)^T\mathbf p_n\).
They give uniform Lipschitz bounds for \(\mathcal H_n,H_{2,n}\) at order \(s\) and for \(\partial H_{2,n}\) at order \(s-1\).

In weak graph equations extend the coefficients before taking adjoints.
For the metric, its derivatives, the frame and the jets \eqref{eq:neckframe}, \eqref{eq:slowsecond} use
\[
	q_{mi}^{(d)}+\theta r_m e,\qquad
	F_d^{-1}(q_{mi}^{(d)}+\theta r_m e),\qquad d=m,m+1 .
\]
Use both sets of frame components in the same model space without translating the origins.
For the explicit gap \(w_{m+1}(q)-w_m(q)\) use \(b_m g_m(F_m^{-1}q_{mi}^{(m)})\) in a mass test and the gradient
\begin{equation}\label{eq:slowheightgrad}
	b_m\big((DF_m)^{-T}\nabla g_m\big)(F_m^{-1}q_{mi}^{(m)})
\end{equation}
in a position test.
Thus, keeping reference traces fixed,
\[
	\begin{aligned}
		\dot q_{mi}^{(m)}=\dot q_{mi}^{(m+1)}&=\dot u_m(y)+h_m\dot o_{mi}(y),\\
		\dot{\mathrm{gap}}_{\rm height}
		&=\zeta_{m+1}(q_{mi}^{(m+1)})-\zeta_m(q_{mi}^{(m)}) .
	\end{aligned}
\]
The relative translation test comes solely from the body.
The dependence of \(q_{mi}^{(m+1)}\) on \(\delta_m\) enters only the input differential in \(D\).

Put \(P_W=A^{-T}\nabla^{(n)} W_n\).
The increment \(\tau_n(h_n W_n,P_W)\) in \eqref{eq:reppull}, after subtraction of the background and division by \(\tau_n^2\), gives
\begin{equation}\label{eq:slowbody}
	\begin{aligned}
		&\frac1n H(w_n)(T_n) J_T W_n\\
		&\quad+J_T\int_0^1(1-\theta)
		D^2_{z,P}\mathscr A\big(T_n,\mathcal U+\theta\tau_n\mathcal Z\big)
		[\mathcal Z,\mathcal Z]\,d\theta ,
	\end{aligned}
\end{equation}
where \(\mathcal U=(w_n,\nabla w_n)(T_n)\) and \(\mathcal Z=(h_n W_n,P_W)\).
Here \(C_n/\tau_n^2=1/n\), including at \(n=1\).

For a neck average over the cosets and divide each correction by \(h_n^2\tau_n^2=C_n^2\).
In the following formulas \(\mu_{ni}\) denotes the relative mass as a function of \(y\).
For the physical background at phase zero we have \(\mu_i=M_i/C_n=\mu_{ni}(p_i^0)\).
Form \(s_0,A_0=1+|s_0|^2,\mathfrak c_0\) as in Section~\ref{sec:neck} at the respective ends.
The affine self energy is
\begin{equation}\label{eq:slowself}
	\mathfrak L_n(\mu_{ni},A_0,\mathfrak c_0)=
	-\frac{\mu_{ni}^2 A_0}{2\pi}
	\left(\lambda_n+\log\frac{4\pi c}{\mu_{ni}}-\frac12
	+\frac12\log\frac{\mathfrak c_0}{A_0}\right).
\end{equation}
Indeed \(b=\tau_n \mu_{ni}/(2\pi c)\) in the single neck formula, so that \(\Lambda_{\rm ax}+\tfrac12=\lambda_n+\log(4\pi c/\mu_{ni})-\tfrac12\).
At the point \(q_{ni}^{(d)}\) on sheet \(d=n,n+1\), define the disk data as in \eqref{eq:neckcenter}, with the matrix
\[
	B_{di}=\mathscr A_{PP}
	\big(q_{ni}^{(d)},w_d(q_{ni}^{(d)}),\nabla w_d(q_{ni}^{(d)})\big).
\]
Let \(\mathcal L_{di}\) evaluate the solution of \(B_{di}:D^2U=0\) in the unit disk at its center, given the trace.
For the trace \(W_{di}^\partial\) of \eqref{eq:slowtrace} we use the coefficients
\[
	P^0_{di}=-\frac{H(w_d)(q_{ni}^{(d)})}{2\operatorname{tr}B_{di}},\qquad
	\varsigma_{n\mid n}=-1,\quad\varsigma_{n+1\mid n}=1.
\]
Then \eqref{eq:frozenneck} gives
\begin{equation}\label{eq:slowneck}
	\begin{aligned}
		&\lambda_n \mu_{ni}g_n(F_n^{-1}q_{ni}^{(n)})+\mathfrak L_n(\mu_{ni},A_0,\mathfrak c_0)\\
		&\quad +\mu_{ni}\sum_{d=n,n+1}\varsigma_{d\mid n}
		\left(\frac{C_d}{C_n}\mathcal L_{di}(W_{di}^{\partial})
		+\frac{c^2}{n}P^0_{di}\right)+\mathfrak E_{ni}.
	\end{aligned}
\end{equation}
Here \(\mathcal L_{di}(1)=1,\ b_n/C_n=\lambda_n,\ r_n^2/C_n=c^2/n\).
Retain \(\mathfrak E_{ni}\) in all full variations and use \eqref{eq:slowheightgrad} for the explicit gap.

Fix \(y\), take \(\delta_m\) independent, and set
\[
	\begin{aligned}
		\mathcal V^0_{ni}&=-\mathbf 1_{\{m=n-1\}}\nu_i\delta_m
		-Du_m(y)\Delta\xi_i+\nu_i o_{mi}(y),\\
		\mathcal V_n^0&=\sum_i\chi_i\mathcal V_{ni}^0,\quad A^0=DF_n+\nabla_\xi\mathcal V_n^0,\quad J^0=\det A^0 .
	\end{aligned}
\]
With \(P_W^0=(A^0)^{-T}\nabla_\xi W_n\), the frozen body integrand is
\begin{equation}\label{eq:slowfrozenbody}
	\frac{\mathcal H_n}{n}J^0 W_n+
	\frac12 J^0 (P_W^0)^T\mathscr A_{PP}(F_n,Z_n,\mathbf p_n)P_W^0 .
\end{equation}
In \eqref{eq:slowneck} drop \(\mathfrak E_{ni}\) and make the substitutions
\[
	q_{ni}^{(d)}\mapsto F_d(y),\quad
	(w_d,\nabla w_d,D^2 w_d)\mapsto(Z_d,\mathbf p_d,H_{2,d})(y),\quad
	g_n(F_n^{-1}q_{ni}^{(n)})\mapsto g_n(y).
\]
Use \(y\) on each trace.
Retain the full self energy \eqref{eq:slowself}.
Vary the frozen integrands in \(W,o,v^o,\delta\) with unchanged projections and middle cutoff.
Only \(A^0\) depends on \(o,\delta\).

Restore each integrand's factor \(\tau_n^2\) before collecting tests in either system.
Use
\[
	\begin{array}{c|c|c|c}
		\text{row}&\text{test}&\text{multiplier}&\text{projection}\\ \hline
		\mathcal F_W&\dot W_n&1/\tau_n^2&\mathcal P_n\\
		\mathcal F_Y&(\dot o_n,\dot v_n^o)&2\pi/\tau_n^2&\mathcal P_n\\
		\mathcal F_\delta&\dot\delta_m&2\pi/(\omega_m h_m^2)&\mathcal P_m
	\end{array}
\]
The signed mass test is taken in \(v^o\) before setting \(v^o=V/\lambda\).
We write \(\mathcal J_m^{\mathrm{raw}}\) for the last coefficient before projection and use the superscript \(0\) for the frozen coefficients.
The row \(\mathcal F_\delta\) is paired only with \eqref{eq:slowjump}.
Its contribution to the equation for \(\dot u_n\) is a difference of two consecutive forces, as in \eqref{eq:slowcommon} below.
We impose no separate equation \(\mathcal F_\delta=0\).
The two normalizations in the body and relative translation rows are comparable since \(\tau_{m+1}^2\asymp\omega_m h_m^2\).
For \(\mathcal F_W\) use piecewise \(C^{k_1-2,\mu}\) body densities modulo a common constant in \(\xi\), and \(C^{k_1-1,\mu}\) circle densities.

\subsection{Comparison with the frozen equations}

At \(\eta=0,\ \mathbf X=0,\ f=1,\ \delta=0,\ Y=0\), the frozen graph equation has unit Dirichlet matrix.
Its loads after site and circle averaging are
\[
	\frac1n\quad\text{(body)},\qquad -1\quad\text{(outgoing)},\qquad
	\frac{\tau_{n-1}^2 C_n}{\tau_n^2 C_{n-1}}=\frac{n-1}{n}\quad\text{(incoming)} .
\]
The loads sum to zero, omitting the last at \(n=1\).
In general fix the body constant by this balance.
Lemma~\ref{lem:transmission} gives a uniformly bounded mean zero solution \(W^\flat\) in piecewise \(C^{k_1,\mu}\), invariant under \(\mathcal T\) on ordinary double cells by uniqueness.

Expand at \(W^\flat\) in the cell spaces.
A uniformly bounded holomorphic family on a fixed complex ball has multilinear coefficients bounded by \(C^{a+1}\) at degree \(a\) by Cauchy estimates and polarization.
The convolution bound in \eqref{eq:sloww} thus applies termwise on smaller balls.
Assume the balls of Section~\ref{sec:slow}, \(\eta\le\eps\), \(|Y|_{s,\sigma}\le r_Y\) and \(|W-W^\flat|_{s,\sigma}\le r_W\) for fixed small \(r_Y,r_W\).
In \(\operatorname{Lip}_i\) only the output norm \(\mathcal N_i\) varies.
In particular \(D\) always has order \(s-1\).
Signed components are coset differences or odd parts under \(\mathcal T\).

\begin{lemma}[Depth weights]\label{lem:depth}
	Let a cell expression have fixed range \(r\) and commute with simultaneous exchange off refinements, using extension and averaging at the middle cutoff.
	Suppose its expansion in invariant and signed inputs satisfies the unweighted product and first variation bounds termwise in \eqref{eq:slownorms}, summably on a larger ball.
	Then the bounds hold with depth weights up to \(C_{r,\sigma}\).
	Omitting signed inputs at depth \(d\) costs \(O(e^{-\sigma d})\) in the unweighted output on bounded weighted balls.
\end{lemma}

\begin{proof}
	Every odd monomial and its differential contain a signed factor or direction of depth \(d'\), with \(e^{\sigma(d-d')}\le e^{(r+1)\sigma}\).
	Weight this factor, leaving \(1/\beta_n\) on its original factor at order \(s-1\).
	Extension is invariant and averaging commutes with exchange.
	At a refinement the new signed outputs have bounded depth and the old group has only invariant data there.
	The omission bound follows by unweighted Lipschitz continuity.
\end{proof}

On the upper sheet \(d=m+1\), write \(\chi_{\rm in}\) for the sum of the incoming cutoffs.
The symbol \(E_m=u_{m+1}-u_m-b_mD_m\) denotes a displacement, in physical units.
At an incoming site the physical numerator in \eqref{eq:material} contains \(u_m(y)-u_d(y)\), whereas \eqref{eq:slowextension} uses \(-b_mD_m(y)\).
Consequently
\[
	T_d^{\rm ext}-T_d^{\rm phys}=\chi_{\rm in}E_m,\qquad
	A^{\rm ext}-A^{\rm phys}
	=\chi_{\rm in}\partial_y E_m+h_d^{-1}E_m\otimes\nabla_\xi \chi_{\rm in} .
\]
On the circle \(x=y+r_m e\) about \(y\),
\[
	T_d^{\rm ext}(x)=q_{mi}^{(m+1)}(y)+r_m e+E_m(y+r_m e)-E_m(y).
\]
The neck keeps the reference trace \eqref{eq:slowtrace}.
Since \(\nabla^{(d)}(x-h_d \Delta\xi_i)=0\), on the disk
\[
	A^0=I+Du_d-Du_m,\qquad A^{\rm ext}-A^0=-b_m\partial_yD_m .
\]
We distinguish three operations on the incoming terms.
At a change of cutoff put \(\dot u_{\rm new}=(\mathcal P_d-\mathcal P_m)\dot u_d\), and put \(\dot u_{\rm new}=0\) elsewhere.
For vectors \(v\) and \(a\) write \(K_{\rm in}(a)=h_d^{-1}a\otimes\nabla_\xi \chi_{\rm in}\).
The changes in the two body entries and in the upper neck evaluation point are
\begin{equation}\label{eq:threevariations}
	\begin{array}{c|c|c|c}
		& T_d & A & q_{mi}^{(m+1)}\\ \hline
		d_{D_m}[v]&-b_m\chi_{\rm in}v&-b_m K_{\rm in}(v)-b_m\chi_{\rm in}\partial_yv&-b_m v\\
		\dot\delta_m=\beta_m v&-b_m\chi_{\rm in}v&-b_m K_{\rm in}(v)&0\\
		\text{truncated minus full}&\chi_{\rm in}\dot u_{\rm new}&K_{\rm in}(\dot u_{\rm new})&0
	\end{array}
\end{equation}
Indeed the first row follows by differentiating \eqref{eq:slowextension} also inside \(h_d\partial\mathcal V_d\).
The second extracts the coefficient of the jump in \eqref{eq:slowtest} and uses \(h_m\beta_m=b_m\).
The neck is varied by the common center velocity in both position tests.
Finally \((I-\mathcal P_m)(\dot u_d-\dot u_m)=\dot u_{\rm new}\), since the projections are nested.
The unchanged integral in the test cancels on subtraction.
This gives the third row, with no term \(\chi_{\rm in}\partial_y\dot u_{\rm new}\).

\begin{lemma}\label{lem:slowcompare}
	For \(E_{\mathrm c}=(\mathcal F_W-\mathcal F_W^0,\mathcal F_Y-\mathcal F_Y^0,\mathcal F_\delta-\mathcal F_\delta^0)\), at \(\delta=\beta D\), we have
	\begin{equation}\label{eq:slowcompare}
		\begin{aligned}
			\mathcal N_0(E_{\mathrm c})+\operatorname{Lip}_0(E_{\mathrm c})&=o(1),\\
			\mathcal N_1(E_{\mathrm c})+
			\operatorname{Lip}_1(E_{\mathrm c}\mid f,D,g,W,Y)&\le C\eps+o(1),\\
			\operatorname{Lip}_1(E_{\mathrm c}\mid \mathbf X)&\le C .
		\end{aligned}
	\end{equation}
	The estimates hold with a fixed positive depth rate \(\sigma\), uniformly in the lengths of the groups.
\end{lemma}

\begin{proof}
	Omit depth weights.
	On the retained modes the trace shift and its adjoint satisfy \(\|e^{\pm i r_m\kappa\cdot e}-1\|_{C^{k_1,\mu}}\le C_{k_1} h_n|\kappa|\).
	Fast derivatives of the phases in \eqref{eq:slowextension} obey the same bound.
	By Section~\ref{sec:slow} a shift difference or \(h_n\partial\) costs
	\[
		Ch_n(1+t)\quad\text{in }\mathcal N_0,\qquad
		C/(n\lambda_n)\quad\text{in }\mathcal N_1
	\]
	inside the supremum in \eqref{eq:sloww}, including fast derivatives and one input differential.
	Here and below a coefficient may be compared before slow projection.
	For instance, the frequency estimate for a retained input of order \(s\) is
	\[
		\frac{h_n^a}{\beta_n}|\kappa|^a (1+|\kappa|)^{s-1}
		\le \frac{(h_n\Theta_n)^{a-1}}{n\lambda_n}(1+|\kappa|)^s
		\quad (a\ge1).
	\]
	For the intermediate products use the additional weight \(e^{\rho|\kappa|/\Theta_n}\) of Section~\ref{sec:slow}.
	Decreasing \(\rho\) by a fixed positive amount gives the same bound up to a constant, since \(x^{a-1}e^{-c x}\) is bounded for \(x\ge0\).
	In particular, angular or fast derivatives of a translated intermediate product introduce only finitely many powers of \(h_n|\kappa|\) through the phase.
	We absorb them with this smaller weight before projecting.
	Only a fixed number of such decreases is needed.
	For products at order \(s-1\) put the divisor \(\beta_n\) on the factor estimated in that norm and use order \(s\) on the others.
	The adjacent ratios of \(\beta\) are bounded.
	All these estimates hold with the \(\ell^\infty\) norm in the sheet index taken before summing over frequencies.

	\emph{Body.}
	With \(\Delta_a U=U(y+a)-U(y)\),
	\[
		\begin{aligned}
			\mathcal V_{ni}-\mathcal V^0_{ni}
			&=-\int_0^1(\Delta_{-\theta h_n\Delta\xi_i}Du_m)\Delta\xi_i\,d\theta
			+\nu_i\Delta_{-h_n \Delta\xi_i}o_{mi},\\
			A-A^0&=\nabla_\xi(\mathcal V_n-\mathcal V_n^0)+h_n\partial\mathcal V_n .
		\end{aligned}
	\]
	Fast differentiation preserves a difference or yields \(h_n\partial\).
	The signed and relative tests in \eqref{eq:slowtest} use only \(\nabla_\xi\chi_i\) in \(\dot A\), with a shift for the signed test, and \(\dot T_n=O(h_n)\).
	Hence \(H(w_n)(T_n)-\mathcal H_n\) and its position variation have the same two bounds by \eqref{eq:slowcurv}, since
	\[
		|\partial H_{2}|_{s-1}+|(1+t)^{-1}\partial H_{2}|_s\le C .
	\]
	In the quadratic integral the value term carries \(h_n W_n\) and the gradient difference is
	\[
		(A^{-T}-(A^0)^{-T})\nabla_\xi W_n+h_n A^{-T}\partial W_n .
	\]
	The coefficient shift is controlled as above and the Taylor increment costs \(\tau_n\) or \(\tau_n/\beta_n=1/\lambda_n\).

	\emph{Graph row.}
	Write
	\[
		(\Lambda_z,\Lambda_P)=
		\int_0^1 D^2_{z,P}\mathscr A(T_n,\mathcal U+\theta\tau_n\mathcal Z)
		\mathcal Z\,d\theta .
	\]
	Differentiating \eqref{eq:slowbody} gives the coefficients of \(\dot W,\nabla^{(n)}\dot W\),
	\[
		R_{\rm zer}=J_T\big(H(w_n)(T_n)/n+h_n\Lambda_z\big),
		\qquad R_{\rm grad}=J_T A^{-1}\Lambda_P .
	\]
	After substitution the densities are
	\[
		R_{\rm zer}-\nabla^{(n)}\cdot R_{\rm grad},\qquad
		\sum_{\rm sides}R_{\rm grad}\cdot\nu_{\rm out}
		\quad\text{against fast length divided by }|\mathcal C_n|.
	\]
	The fast divergence thus uses at most two fast derivatives of \(W\), and the flux uses one.
	We give the estimates for the slow divergence, where a derivative can fall on an independent field.
	Consider the upper sheet \(d=m+1\).
	For \(|v|_{s-1}\le1\) the first row of \eqref{eq:threevariations} gives
	\[
		\begin{aligned}
			d_{D_m}(A-A^0)[v]&=-b_m \chi_{\rm in}\partial_yv,\\
			\nabla^{(d)}_j\big(d_{D_m}(A-A^0)[v]\big)
			&=-b_m(\partial_{\xi_j}\chi_{\rm in})\partial_yv
			-b_mh_d\chi_{\rm in}\partial_{y_j}\partial_yv .
		\end{aligned}
	\]
	Here \(\nabla^{(d)}_j=\partial_{\xi_j}+h_d\partial_{y_j}\).
	Since \(|\beta_m v|_s\le C\), both expressions cost at most \(C h_m \Theta_d(1+h_d\Theta_d)\) in \(\mathcal N_0\).
	In \(\mathcal N_1\) the same bound follows from \(b_m/\beta_d\le C h_m\).
	The leading term \(-b_mK_{\rm in}(v)\) occurs also in \(d_{D_m} A^0[v]\).
	When a slow derivative falls on it, its cost after division by \(\beta_d\) is at most \(C h_d \Theta_d\).
	A fast derivative alone leaves that term common to both matrices.

	More explicitly, write \(R_{\rm grad}^0=J^0(A^0)^{-1}\mathscr A_{PP}(F_n,Z_n,\mathbf p_n)P_W^0\).
	The divergence difference is
	\[
		\nabla_\xi\cdot(R_{\rm grad}-R_{\rm grad}^0)+h_n\partial\cdot R_{\rm grad} .
	\]
Every term of the first difference contains a shift difference, \(h_n\partial\), a factor \(h_n\), or the Taylor factor \(\tau_n\).
A fast derivative preserves these bounds, and a derivative of a shifted argument supplies \(h_n\partial\).
In the second term \(R_{\rm grad}\) and its input differential have order \(s\) with the extra exponential weight.
Thus \(h_n\partial\) costs \(Ch_n\Theta_n\) in \(\mathcal N_0\) and \(C/(n\lambda_n)\) in \(\mathcal N_1\).
The same bounds for the shifts apply to the zeroth order coefficient and the two traces, also after one input differential.
This proves the required \(o(1)\) estimates for the body.

	\emph{Neck data.}
	At \(q_{ni}^{(d)}\), \(d=n,n+1\), use the value \(z_d\), slope \(P_d\) and integral jet \(H_{d,r}\) of \eqref{eq:slowsecond} with \(r=r_n\).
	For \eqref{eq:neckframe} take
	\[
		\begin{aligned}
			\bar z_d&=z_d+C_d\langle W_{di}^{\partial}\rangle
			+r^2\langle H_{d,r}\rangle,\\
			g_d^{\partial}&=P_d\cdot e+r(H_{d,r}-\langle H_{d,r}\rangle)
			+(C_d/r)(W_{di}^{\partial}-\langle W_{di}^{\partial}\rangle).
		\end{aligned}
	\]
	Here \(C_d/r\le C\tau_n\).
	By \eqref{eq:repneckdata} each curve differs from its own affine ellipse by \(O(r+\tau_n)\) in the slow algebra with \(C^{k_1,\mu}\) angular norm.
	At zero scale a change in \(\bar z_d\) preserves the centered plane's zero center value.
	Thus \eqref{eq:neckcenter} applies at each end with matrix \(B_{di}\), uniformly at fixed \(H_{d,r}\).
	No term \((q_{ni}^{(n+1)}-q_{ni}^{(n)})/r\) occurs.

	The trace and center measure in \eqref{eq:neckcenter} cost one shift difference by the trace density bound.
	For \eqref{eq:translatedjet}, integrate a shift difference of \(H_{2,d}\) and use \(h_n\partial\) for a signed position variation.
	Thus
	\[
		\frac{c^2}{n}(H_{d,r}-H_{d,0})
		\quad\text{costs}\quad
		\left(\frac{Ch_n(1+t)}n,\frac{C}{n^2\lambda_n}\right)
		\quad\text{in }(\mathcal N_0,\mathcal N_1).
	\]

	The first line of \eqref{eq:slowneck} enters only the signed rows in this comparison.
	The common \(g_n\) cancels in the signed mass row.
	By \eqref{eq:slowheightgrad}, both the gap and self energy differences cost
	\[
		\lambda_n h_n\partial:\qquad
		\big(C\lambda_n h_n(1+t), C/n\big)=o(1),\qquad n\ge L_0 .
	\]
	Retaining the finite part of \eqref{eq:slowself} avoids an unbounded factor \(1/(\lambda_n\beta_n)\) in the signed mass row.

	\emph{Remainder.}
	The proof of Lemma~\ref{lem:neckestimates} gives
	\begin{equation}\label{eq:slowthree}
		\mathfrak E_{ni}-\frac{\mu_{ni}c^2}{n}
		\sum_{d=n,n+1}\varsigma_{d\mid n}\mathcal L_{di}(H_{d,r_n}-H_{d,0})
		=\tau_n\widetilde E_1+\beta_n^2\widetilde E_2+\beta_n s_0\cdot\widetilde E_3 .
	\end{equation}
Here we separate \eqref{eq:translatedjet} before applying \eqref{eq:threeerrors}.
This avoids dividing a translated second derivative by \(r_n\).
With \(b_0=\mu_{ni}/(2\pi c)\), the only terms linear in \(\beta_n\) come from the horizontal displacement of the disk centers \(d_{\rm hor}=-b_0\beta_n s_0+O_{\rm an}(\tau_n)\) in the correlation and from \(\Lambda_{\rm ax}(A-A_0)\).
Both contain \(s_0\).
	For a variation \(\chi\) of \(W_{di}^{\partial}\) the two trace slots in \eqref{eq:repneckdata} vary by
	\[
		\dot Y=\frac{C_d}{\tau_n}\langle\chi\rangle,\qquad
		\dot G=\frac{C_d}{r_n\tau_n}(\chi-\langle\chi\rangle).
	\]
	Both multipliers are bounded.
	Mean subtraction is self-adjoint, so the analytic \(C^{k_1-1,\mu}\) densities of Section~\ref{sec:neck} give the same expansion by taking Taylor coefficients in that space.
	Only bounded \(H_{d,r},H_{d,0}\) enter.
	The three prefactors tend to zero in \(\mathcal N_0\) and after division by \(\beta_n\) become
	\[
		\lambda_n^{-1},\quad\beta_n,\quad s_0,\qquad
		|s_0|_{s-1}\le C\eps .
	\]
	The slope \(s_0\) is independent of \(W,V,f,g\).
	Its \(D,o\) derivatives carry a displacement \(O(h_n)\) multiplying a spatial derivative of the data, and its \(\mathbf X\) derivative is bounded.
	In particular, differentiating the last product after division gives
	\[
		(ds_0)\cdot\widetilde E_3+s_0\cdot d\widetilde E_3 .
	\]
	The first term is bounded for a unit \(\mathbf X\) direction and is \(o(1)\) for the remaining unit directions.
	The second costs \(C\eps\), since Cauchy estimates on the larger ball bound the differential of the coefficient.
	The other two products after division cost \(O(\lambda_n^{-1}+\beta_n)\), also after one input differential.
	This proves the separate Lipschitz bounds in \eqref{eq:slowcompare} without depth weights.

	The site-relative shifts in \eqref{eq:slowextension} and \eqref{eq:slowtrace}, their adjoints and the projections commute with simultaneous exchange.
	Apply Lemma~\ref{lem:depth}.
\end{proof}

\section{Solution of the projected equations}\label{sec:eliminate}

We first solve for the graph \(W\) and the signed variables \(Y=(o,V)\).
The leading relative force is found by differentiating the frozen equations.
To pass to the full equations we estimate the difference of the two forces in a norm which includes division by \(\beta_m\).

\subsection{Elimination of the graph variables}

Use \eqref{eq:slownorms} with depth weights, keeping the original input norms for the remaining parameters \(a=(\mathbf X,a')\).

\begin{lemma}\label{lem:transfer}
	For equations \(F(v,a)=0\) and remaining coefficients \(G(v,a)\), assume \((F-F^0,G-G^0)\) satisfies \eqref{eq:slowcompare} with \(v,a'\) in the second line.
	Assume \(F^0,G^0\) are Lipschitz in the first norm and their \(v\)-derivatives are bounded and Lipschitz in both operator norms \(i\to i\), with base points measured by \(\mathcal N_0(\Delta v)+|\Delta a|\).
	Let \(A\) be a fixed isomorphism with compatible, uniformly bounded inverses in both norms.
	On \(\mathcal N_0(v-v_*)\le r\) assume
	\[
		\|I-A^{-1}\partial_v F^0\|_{i\to i}\le\tfrac14\quad(i=0,1),
		\qquad \mathcal N_0(A^{-1}F^0(v_*,a))\le r/4 .
	\]
	For large \(J\) the full and frozen equations have unique solutions \(v,v^0\) in this ball, uniformly Lipschitz in \(a\) in the first norm.
	The pair \((v-v^0,G(v,a)-G^0(v^0,a))\) satisfies \eqref{eq:slowcompare} in the remaining parameters.
\end{lemma}

\begin{proof}
	By \eqref{eq:slowcompare}, \(I-A^{-1}H\), \(H=F,F^0\), contracts the first ball into itself with constant at most \(1/2\), giving the asserted Lipschitz solutions.
	For \(H=F,G\) put \(L_H=\int_0^1\partial_v H^0(v^0+t(v-v^0),a)\,dt\).
	Then
	\begin{equation}\label{eq:slowlift}
		\begin{aligned}
			v-v^0&=-L_F^{-1}(F-F^0)(v,a),\\
			G(v,a)-G^0(v^0,a)&=(G-G^0)(v,a)+L_G(v-v^0).
		\end{aligned}
	\end{equation}
	The Neumann inverses of \(L_F\) agree on common data by coefficientwise convergence of the same partial sums.
	Thus \(v-v^0\) belongs to the second space even when neither solution does.
	For \(M=L_G,L_F^{-1}\), the operator Lipschitz bounds give
	\[
		\mathcal N_i(\Delta(Me))\le C\big(\mathcal N_i(\Delta e)
		+|\Delta a|\mathcal N_i(e_2)\big).
	\]
	Here \(e\) denotes an error in \eqref{eq:slowlift}.
	For example, for \(e(a)=(F-F^0)(v(a),a)\) and the same \(\mathbf X\) in the two data, we have
	\[
		\mathcal N_1(\Delta e)\le (C\eps+o(1))
		\big(\mathcal N_0(\Delta v)+|\Delta a'|\big)
		\le (C'\eps+o(1))|\Delta a'| .
	\]
	For a change in \(\mathbf X\) the factor in the last estimate is bounded.
	In the product estimate above the term with \(\Delta M\) has the small factor \(\mathcal N_1(e_2)\).
	This proves the second-norm bounds for the first line of \eqref{eq:slowlift} and then for the second.
	In the first norm the same argument gives \(o(1)\) for the errors and their Lipschitz constants.
\end{proof}

Apply Lemma~\ref{lem:transfer} with \(v=W,\ v_*=W^\flat,\ a'=(Y,f,D,g)\), \(F=\mathcal F_W\) and \(G=(\mathcal F_Y,\mathcal F_\delta)\).
The cell Poisson operator \(A\) of Lemma~\ref{lem:transmission} acts sheetwise and commutes with \(\mathcal T\).
The frozen neck is affine in \(W\), so the frozen graph derivative pairs as
\[
	\av_{y,\xi}\nabla_\xi \dot W\cdot
	\big[J^0(A^0)^{-1}\mathscr A_{PP}(F_n,Z_n,\mathbf p_n)(A^0)^{-T}\big]
	\nabla_\xi\zeta .
\]
The matrix differs from \(I\) by \(O(\eps+|Y|_{s,\sigma})\) in the piecewise \(C^{k_1-1,\mu}\) algebra, uniformly in the slow norm.
Taking divergence and both fluxes, and differencing the loads at \(W^\flat\), gives
\[
	\|\partial_W F^0-A\|_{i\to i}+\mathcal N_0(F^0(W^\flat))
	\le C_\sigma(\eps+|Y|_{s,\sigma}).
\]
The explicit logarithms are independent of \(W\).
In the signed mass row the common gap cancels and \(\lambda_n v^o_{ni}=V_{ni}\).
Thus differencing one coefficient gives the required Lipschitz bounds, placing \(1/\beta\) on the direction and using Lemma~\ref{lem:depth}.

Fix \(r_W\), then take \(r_Y,\eps\) small.
Lemmas~\ref{lem:slowcompare} and~\ref{lem:transfer} give Lipschitz solutions with
\[
	|W-W^\flat|_{s,\sigma}+|W^0-W^\flat|_{s,\sigma}
	\le C_\sigma(\eps+|Y|_{s,\sigma})+o(1),
\]
and \eqref{eq:slowcompare} for the remaining rows.
In particular the comparison is between \(G(W,a)\) and \(G^0(W^0,a)\).
The full remainder in \eqref{eq:slowneck} depends on both traces.
For instance, already for the planar data \(X_\pm=e,\ Z_\pm=t_\pm\cos\theta\) of Lemma~\ref{lem:neckvalue}, \(A=1+(t_++t_-)^2/4\) and \(K=0\).
The shape estimate in \eqref{eq:neckexp} gives \(\partial_{t_+}\partial_{t_-}N(0,0)=-b^2\Lambda_{\rm ax}/2+O(b^2)\).
Consequently the exact graph equation can couple neighboring sheets.
All subsequent uses of a sheetwise inverse concern the frozen equations.

\subsection{The position Hessian and the two cosets}

We use the Green representation as in \cite[Section~2]{CS}.
Put \(\eta=0,\ \mathbf X=0,\ f=1\) and vary \(\delta,o,v^o\) independently.
Local translations in \eqref{eq:slowfrozenbody} preserve total area and the signed masses sum to zero.
Hence the total load remains
\[
	\frac{\av_\xi J^0}{n}+\frac{n-1}n-1=0 .
\]
We may impose zero physical average in Lemma~\ref{lem:circleenergy}.

On edge \(m\) use units \(h_m,\ h_m^2\sqrt{\omega_m},\ \omega_m h_m^2\) for length, height and action per unit area.
The Dirichlet term becomes \(\av_{\mathcal C}|\nabla W|^2/2\) in these units.
The circle weights are \(c_i/|\mathcal C|\), with \(c_i=\mu_{di}(h_d/h_m)^2\) times the signed density \(\pm d/\sqrt{\omega_m}\), namely
\[
	a_-=\sqrt{m/(m+1)}\quad(d=m),\qquad
	-a_+=-\sqrt{(m+1)/m}\quad(d=m+1).
\]
The radius correction in \eqref{eq:slowpair} is constant at fixed band mass and the diagonal logarithms are position independent.
Thus all position derivatives use the kernel at the centers.

At flat data the Fourier modes decouple.
A band \(m\) direction has frequencies in \(\mathcal P_m\), hence also in \(\mathcal P_{m+1}\).
For every retained signed displacement both adjacent sheets allow the full cell response. At the middle cutoff the first unsigned band still meets a double cell on its lower sheet.
On the upper sheet its invariant load has an invariant solution by uniqueness.
Thus the cell Hessian below is unchanged by projection, except for the projection onto the test frequencies.

\begin{lemma}\label{lem:position}
	Consider the frozen action after elimination of the graph at the flat data.
	Multiply its position Hessian by \(2\pi\) and restrict it to variations of finite support in the retained variables \(\delta_m,o_n\).
	Write \(\theta=\theta_{j(m)}\) on edge \(m\).
	The diagonal blocks are
	\[
		\begin{aligned}
			H_{\delta_m\delta_m}
			&=\omega_m h_m^2\big(\pi I+\mathbf 1_{\{m\ {\rm ordinary}\}}EJ_\theta\big),\\
			H_{o_no_n}
			&=h_n^2 E J_{\theta_{j(n)}}
			\sum_{\substack{m=n-1,n\\ \text{ordinary}}}\omega_m .
		\end{aligned}
	\]
	The only off-diagonal blocks occur at changes of lattice.
	They are \(H_{\delta_m o_{m+1}}=\omega_m h_m^2 E J_\theta/\sqrt{2}\) and their adjoints, with projection onto the test frequencies in each row.
\end{lemma}

\begin{proof}
	By Section~\ref{sec:symbols} the unit-mesh Green Hessians at \(\mathbf b_*,\mathbf c_*,\mathbf b_*+\mathbf c_*\) in axes of angle \(\theta\) are
	\[
		H_{\mathbf b_*}=-\pi I-EJ_\theta,\qquad
		H_{\mathbf c_*}=-\pi I+EJ_\theta,\qquad H_{\mathbf b_*+\mathbf c_*}=-\pi I .
	\]
	The common Hessian is \(-a_-a_+ H_{\mathbf b_*}=\pi I+EJ_\theta\).
	On an ordinary double cell in group \(j=j(m)\) use the previous mesh temporarily.
	All four differences are \(\pm \mathbf t_*\) modulo the previous lattice.
	Since \(2\mathbf t_*=\mathbf b_*+\mathbf c_*\) modulo periods,
	\[
		G_{\rm fine}=G_{\rm old}+G_{\rm old}(\cdot+\mathbf b_*+\mathbf c_*)+\mathrm{const},
		\quad D^2G_{\rm old}(\mathbf t_*)=\tfrac12 D^2G_{\rm fine}(\mathbf t_*)=H_{\mathbf b_*} .
	\]
	Here \(H_{\mathbf b_*}\) uses the current axes, and both derivatives are in the previous mesh units.
	Returning to edge units multiplies the old Green Hessian by \((h_m/h^{(j-1)})^2=1/2\), giving \(H_{\mathbf b_*}/2\).
	The double cell now has area two and each site has nominal area one.
	Since \(a_-a_+=1\), division by the cell area gives the coefficient \(1/4\) for each pair.
	For \(Q(z)=-z^T H_{\mathbf b_*} z\),
	\[
		\tfrac14\sum_{\alpha,\nu=\pm1}Q(\delta+\alpha o_-+\nu o_+)
		=Q(\delta)+Q(o_-)+Q(o_+).
	\]
	In the same units add the self term \(\tfrac14 a_\pm^2(2o_\pm)^T H_{\mathbf b_*+\mathbf c_*}(2o_\pm)\).
	The signed diagonals are \(EJ_\theta+\pi(1-a_\pm^2)I\).

	Put \(d_o=o_{m+1}/\sqrt2\) in old mesh units with \(+\) at \(\mathbf b_*\).
	The cross terms are
	\[
		\begin{aligned}
			&-\tfrac12(\delta_m+d_o)^T H_{\mathbf b_*}(\delta_m+d_o)
			-\tfrac12(\delta_m-d_o)^T H_{\mathbf c_*}(\delta_m-d_o)\\
			&\qquad=\pi|\delta_m|^2+\pi|d_o|^2
			+2E\delta_m^T J_\theta d_o .
		\end{aligned}
	\]
	The self term of the fine side is \(-\pi a_+^2|d_o|^2\), leaving just \(-\pi |d_o|^2/m\) in the pure signed part.

	Every retained signed band has an ordinary right edge.
	The two scalar coefficients are
	\[
		\pi\omega_n h_n^2(1-n/(n+1))=\pi n h_n^2,\qquad
		-\frac{\pi\omega_{n-1}h_n^2}{n-1}=-\pi n h_n^2 .
	\]
	The latter holds also at a refinement by \(h_{n-1}^2|d_o|^2=h_n^2|o_n|^2\).
	The two contributions cancel as in \eqref{eq:telescoping}.
\end{proof}

For masses \(c_i\) with displacements \(z_i\) on a cell \(\mathcal C\), the Green trace \(-2\pi/|\mathcal C|\) gives
\[
	\frac{\pi}{|\mathcal C|^2}\left(
	\left|\sum_i c_i z_i\right|^2
	-\left(\sum_i c_i\right)\sum_i c_i |z_i|^2\right).
\]
For the differences \(\nu_{n+1}-\nu_n\) on the right of \eqref{eq:telescoping}, equal total masses give \(\sum_i c_i=0\).
The masses are even and the displacements odd under inversion, so \(\sum_i c_i z_i=0\) as well.
On the cell, the two point densities are \(a_-,-a_+\) with a separate body load.
Translating only the first by \(-\delta_m\) gives \(\pi a_-a_+|\delta_m|^2=\pi|\delta_m|^2\).

At refinements half-period gradients vanish, so all mixed position and mass derivatives vanish.
Elsewhere they are bounded by \eqref{eq:slowpair} and circle separation.
The flat signed mass source vanishes by the quarter turn exchanging \(\mathbf b_*,\mathbf c_*\) at refinements and by simultaneous exchange elsewhere.

For the edge between bands \(m,m+1\) put \(\theta=\theta_{j(m)}\) and \(\theta'=\theta_{j(m+1)}\).
Define
\begin{equation}\label{eq:slowB}
	B_m=
	\begin{cases}
		\pi I+EJ_\theta & \text{on an ordinary edge},\\
		\pi I+E\,m J_{\theta'}/(m+2) & \text{on an edge of change}.
	\end{cases}
\end{equation}
Both \(B_m\) and \(B_m^{-1}\) are uniformly bounded, since the eigenvalues of a reflection are \(1,-1\), \(E>6\), and \(m\ge L_0\) on an edge of change.

By the self energy calculation in Lemma~\ref{lem:perturb}, testing \(v^o\) and varying \(V=\lambda_n v^o\) gives the flat mass coefficient \(-\ell_n/\lambda_n+O(\lambda_n^{-1})=-2+O(\lambda_n^{-1})\).

Fix \(\mathbf X,f\) and the geometric parameters, and temporarily vary the increments \(\delta\) independently at order \(s\).
Write \(\mathcal J^0_{\mathrm{red}}(\delta)\) for the projected relative force after solving the frozen graph and signed equations.

\begin{lemma}\label{lem:inversion}
	Suppose the two frozen equations have unique solutions in the prescribed balls for all small increments.
	Then the reduced force is odd in \(\delta\).
	In particular
	\begin{equation}\label{eq:slowzero}
		\mathcal J^0_{\mathrm{red}}(0)=0 .
	\end{equation}
\end{lemma}

\begin{proof}
	Invert the fast variable about the old lattice point throughout the double cells, keeping \(y\) fixed.
	Modulo the old lattice, \(2\mathsf{d}\mathbf t_*\) equals \(0\) at even depths and \(\mathbf b_*+\mathbf c_*\) at odd depths (Figure~\ref{fig:cosets}).
	Thus
	\[
		(o_{N+1+\mathsf{d}},V_{N+1+\mathsf{d}})
		\longmapsto
		\big((-1)^{\mathsf{d}+1}o_{N+1+\mathsf{d}},\,(-1)^{\mathsf{d}}V_{N+1+\mathsf{d}}\big).
	\]
	On single cells invert about a common symmetry center.
	With \(Du_m\) fixed, radial cutoffs give
	\[
		\delta\mapsto-\delta,\quad W\mapsto W\circ\iota,\quad
		\mathcal V^0\mapsto-\mathcal V^0\circ\iota,\quad
		(A^0,J^0)\mapsto(A^0,J^0)\circ\iota .
	\]
	The disk measures commute with the half-turn \(\iota\) by Dirichlet uniqueness.
	Both integrands, mean constraints, projections and the middle cutoff are preserved.
	Uniqueness transports the solution to \(-\delta\), reversing the common increment test.
\end{proof}

\begin{lemma}\label{lem:slowelimination}
	Take sufficiently small balls for \(\mathbf X,f-1,D\).
	For \(\eta\) sufficiently small and \(J\) sufficiently large, the retained graph and signed equations have a unique nearby solution \(W,Y\) for each such input and each \(g\) in its fixed ball.
	It satisfies
	\[
		|W-W^\flat|_{s,\sigma}+|Y|_{s,\sigma}\le C\eps+o(1)
	\]
	and is uniformly Lipschitz in the original input norms.
	After substitution of this solution the projected relative translation coefficient has the form
	\begin{equation}\label{eq:slowforce}
		\mathcal P_m\mathcal J_m^{\mathrm{raw}}
		=B_m\delta_m-\beta_m T^{\mathrm{rem}}_m .
	\end{equation}
	At order \(s-1\) the Lipschitz constant of \(T^{\mathrm{rem}}\) in \(f,D,g\) is at most \(C\eps+o(1)\), and that in \(\mathbf X\) is bounded.
	For \(\mathbf X=0,f=1,D=0\) its norm is \(O(\eta)+o(1)\).
\end{lemma}

\begin{proof}
	After eliminating the graph, write \(\mathcal O^0=0\) for the frozen signed equation and \(\mathcal J^0\) for the projected frozen relative force.
	Both still depend on \(Y\).
	Put \(\lambda_*=\min_n\lambda_n\).
	By Lemma~\ref{lem:position} the linearization of \(\mathcal O^0\) in \(Y\) at the flat point is, up to \(O(\lambda_*^{-1})\),
	\begin{equation}\label{eq:slowsigned}
		A_Y=\begin{pmatrix}
			P_o&0\\
			C_{vo}&-2I
		\end{pmatrix},
		\qquad
		P_o=\operatorname{diag}(a_n^{\mathrm{pos}}EJ_{\theta_j}),\quad a_n^{\mathrm{pos}}=\frac1{n^2}
		\sum_{\substack{m=n-1,n\\ \text{ordinary}}}\omega_m .
	\end{equation}
	Here \(j=j(n)\).
	The ordinary edge weight is \(\omega_m h_n^2/\tau_n^2=\omega_m/n^2\), so
	\[
		a_{N+1}^{\rm pos}=(N+2)/(N+1),\qquad a_n^{\rm pos}\asymp1.
	\]
	The frozen \(A_0=1+|s_0|^2\) is common to both cosets.
	The normalized signed mass test gives
	\[
		\left.\frac{2\pi}{\tau_n^2}\partial_v
		\left[-\frac{\tau_n^2\lambda_n A_0}{2\pi}
		\frac{(f_n+v)^2+(f_n-v)^2}{2}\right]\right|_{v=V_n/\lambda_n}
		=-2A_0 V_n .
	\]
	The common gap cancels, \(A_0=1\) at flat data, and other \(V_n\) derivatives carry \(1/\lambda_n\).
	To identify the range of the matrix \(C_{vo}\), fix the slow data and differentiate the frozen graph equation on sheet \(d\).
	For a direction in the signed band \(n\),
	\[
		\partial_{Y_n}W_d^0=
		-(\partial_{W_d}\mathcal F_{W,d}^0)^{-1}
		\partial_{Y_n}\mathcal F_{W,d}^0=0
		\qquad(n\notin\{d-1,d\}).
	\]
	The last equality follows from \eqref{eq:slowfrozenbody} and the linear traces in the frozen neck.
	The signed equation on band \(m\) meets only sheets \(m,m+1\).
	Thus \(C_{vo}\) is bounded and has bandwidth one.
	The common gap cancels for every input to the frozen signed mass equation.
	In particular the factor \(\lambda_n\) in that row has already been removed by the test above.

	The block \(P_o\) in \eqref{eq:slowsigned} is uniformly invertible since \(J_{\theta_j}\) is a reflection and \(a_n^{\rm pos}\asymp1\).
	The inverse of \(A_Y\) therefore has the same bandwidth as \(C_{vo}\).
	Neighboring depth weights and neighboring \(\beta\)'s have bounded ratios.
	The inverse is therefore bounded in both norms.
	For the derivative of each frozen row after graph elimination use the displayed formula for \(\partial_{Y_n}W_d^0\), placing \(1/\beta\) on the direction in the second norm.
	Products have uniformly bounded range, so Lemma~\ref{lem:depth} gives
	\[
		\|\partial_Y\mathcal O^0-A_Y\|_{i\to i}
		\le C_\sigma(\eps+|Y|_{s,\sigma}+\lambda_*^{-1}),\qquad
		\mathcal N_0(\mathcal O^0(0))\le C_\sigma\eps .
	\]
	At \(Y=0\), simultaneous exchange fixes the frozen graph on every ordinary double cell.
	Only a depth zero source remains, and this vanishes at flat data.
	For differences at two base points use \(U^{-1}-V^{-1}=U^{-1}(V-U)V^{-1}\) for each frozen graph inverse.
	Together with the Lipschitz bounds on its coefficients this gives the operator Lipschitz estimates of Lemma~\ref{lem:transfer} in both norms, also for the relative force.

	Fix \(r_Y\) small, decrease \(\eps\) and then increase \(J\).
	Apply Lemma~\ref{lem:transfer} with \(A=A_Y,\ v=Y,\ v_*=0,\ a'=(f,D,g)\) to the signed equation and the relative force after graph elimination.
	The first application supplied precisely the estimates on the differences of these two rows.
	Only their frozen parts enter the averaged derivatives in \eqref{eq:slowlift}.
	We obtain
	\[
		|Y|_{s,\sigma}+|Y^0|_{s,\sigma}\le C\eps+o(1)
	\]
	and \eqref{eq:slowcompare} for the reduced forces.
	The frozen argument uses only \(|\delta|_s\) and holds for small independent increments, so Lemma~\ref{lem:inversion} applies.

	At a refinement eliminate \(d_o=o_{m+1}/\sqrt2\).
	Lemma~\ref{lem:position} and \eqref{eq:turn} give, after dividing by \(\omega_m h_m^2\),
	\[
		\pi I-\frac{\omega_m}{\omega_{m+1}}EJ_\theta J_{\theta'}J_\theta
		=\pi I+\frac{m}{m+2}EJ_{\theta'},\qquad
		\mathcal P_m\mathcal P_{m+1}=\mathcal P_m.
	\]
	Ordinary edges have no mixed position block.
	Moreover
	\[
		A_Y^{-1}=\begin{pmatrix}
			P_o^{-1}&0\\
			\tfrac12 C_{vo}P_o^{-1}&-\tfrac12 I
		\end{pmatrix}.
	\]
	The zero upper right block leaves only \(O(\lambda_*^{-1})\) feedback through the mass column.
	The perturbed inverse follows by Neumann series in both norms.
	With \(B=\operatorname{diag}(B_m)\) as in \eqref{eq:slowB}, this gives
	\begin{equation}\label{eq:slowderiv}
		\left\|\beta^{-1}
		(\partial_\delta\mathcal J^0_{\mathrm{red}}-B)\beta
		\right\|_{s-1\to s-1}
		\le C_\sigma(\eps+\lambda_*^{-1}).
	\end{equation}
	Indeed, differentiating the frozen signed equation and substituting the result into the force gives
	\[
		\partial_\delta\mathcal J^0_{\mathrm{red}}
		=\partial_\delta\mathcal J^0
		-\partial_Y\mathcal J^0(\partial_Y\mathcal O^0)^{-1}\partial_\delta\mathcal O^0 .
	\]
	Insert \(\beta\beta^{-1}\) between factors and invert the conjugated signed block by its Neumann series.
	Lemma~\ref{lem:depth} applies to the factors before inversion.
	Each differs from its flat limit by \(O_\sigma(\eps+\lambda_*^{-1})\) at order \(s-1\).
	The product rule and inverse difference formula give
	\[
		\|\Delta(\beta^{-1}\partial_\delta\mathcal J^0_{\rm red}\beta)\|
		\le C_\sigma(|\Delta\mathbf X|_{s+1}+|\Delta f|_s+|\Delta\delta|_s).
	\]
	The frozen rows are independent of \(g\).

	Use \eqref{eq:slowzero} to write the frozen remainder after division by \(\beta\) as
	\[
		\int_0^1\beta^{-1}
		\big(B-\partial_\delta\mathcal J^0_{\mathrm{red}}
		(t\beta D)\big)\beta D\,dt .
	\]
	Before division the integrand is continuous in \(\mathcal N_1\), which embeds into \(\mathcal N_0\) on retained modes.
	Thus this integral, denoted by \(T^0\), is well defined despite \(\inf_m\beta_m=0\).
	Integrating \eqref{eq:slowderiv} between \(\beta D\) and \(\beta\widetilde D\), and using the factor \(D\) for other inputs, gives
	\[
		|\Delta T^0|_{s-1}\le C_\sigma\big[
		(\eps+\lambda_*^{-1})|\Delta D|_{s-1}
		+\eps(|\Delta f|_s+|\Delta\mathbf X|_{s+1})\big].
	\]
	Write \(\mathcal J_{\rm red}\) for the projected coefficient after both full eliminations.
	At \(\delta=\beta D\) the exact remainder in \eqref{eq:slowforce} is
	\[
		T^{\rm rem}=T^0-\beta^{-1}(\mathcal J_{\rm red}-\mathcal J^0_{\rm red}).
	\]
	The norm of the second term at order \(s-1\) is precisely the second comparison norm from the last elimination.
	Thus \eqref{eq:slowcompare} gives the asserted bounds for \(T^{\rm rem}\) with no lower bound on \(\beta_m\).

	At \(\mathbf X=0,\ f=1,\ D=0\), the affine slope and its center derivative vanish.
	Uniformly in \(g,W,Y\), the translation, Taylor and signed logarithmic costs in Lemma~\ref{lem:slowcompare} give
	\[
		\mathcal N_1(E_{\mathrm c})\le
		C_\sigma(\lambda_*^{-1}+\sup_n\beta_n+L_0^{-1}).
	\]
	Apply \eqref{eq:slowlift} twice and use \(T^0=0\) to conclude.
\end{proof}

\subsection{The common variables and the terminal conditions}

Hold \(W,Y\) fixed in the tests, then substitute their solutions from Lemma~\ref{lem:slowelimination} when estimating input differences.

\emph{Mass.}
Divide the common relative mass equation by \(n b_n\) and put
\[
	\bar s_{0,n}=\frac12\sum_{d=n,n+1}
	\operatorname{diag}\big(l_1(F_d,Z_d),l_2(F_d,Z_d)\big)^{-1}\mathbf p_d .
\]
The retained equation is
\begin{equation}\label{eq:slowmass}
	g_n=\mathcal P_n\big(f_n(1+|\bar s_{0,n}|^2)/\pi\big)+R_{f,n}.
\end{equation}
Indeed \(\tau_n^2/(n b_n)=1/\lambda_n,\ \av_i\mu_{ni}=f_n\).
Put \(\bar A=1+|\bar s_{0,n}|^2\) and write \(U_{ni}\) for \eqref{eq:slowneck} minus its two leading terms \(\lambda_n(\mu_{ni}g_n(F_n^{-1}q_{ni}^{(n)})-\mu_{ni}^2 A_{0,i}/(2\pi))\).
Then
\[
	R_{f,n}=-\mathcal P_n\av_i\left[
	g_n(F_n^{-1}q_{ni}^{(n)})-g_n(y)
	-\frac{\mu_{ni}}{\pi}(A_{0,i}-\bar A)
	+\lambda_n^{-1}\partial_{\mu_{ni}}U_{ni}\right].
\]
At fixed traces and end data the finite self term contributes
\[
	-\frac{\mu_{ni}A_{0,i}}{\pi}
	\left(\log\frac{4\pi c}{\mu_{ni}}-1+
	\tfrac12\log\frac{\mathfrak c_{0,i}}{A_{0,i}}\right).
\]
The center measures and second order terms have bounded mass derivatives since \(c^2/n\le c^2\).
By the shift bounds and \eqref{eq:slowthree},
\[
	|R_f|_s+\operatorname{Lip}(R_f)
	\le C(\lambda_*^{-1}+\sup_n h_n(1+t)+\sup_n\beta_n).
\]
The leading term of \eqref{eq:slowmass} is independent of \(g,D\).
For small radii and large \(J\), contraction in the \(g\)-ball gives \(g=G(\mathbf X,f,D)\) with \(G_n\ge1/(2\pi)\), \(\operatorname{Lip}G\le C\) and \(\operatorname{Lip}_D G=o(1)\).

\begin{lemma}\label{lem:jettest}
	Fix a neck of band \(m\), its mass and its two reference traces.
	From \(2\pi r_m^2 N_i/C_m^2\) subtract
	\[
		\frac{\mu_{mi}}{C_m}\big(w_{m+1}(p_i)-w_m(p_i)\big)
		-\frac{\lambda_m\mu_{mi}^2}{2\pi}A_0 .
	\]
	Here \(p_i\) is the common physical center.
	Make the subtraction before substituting the independent end data.
	Call the remainder \(\mathcal F_{mi}\).
	For each \(d=m,m+1\) use the position, value and slope \((q_{mi}^{(d)},z_d,P_d)\) as in Section~\ref{sec:cells}.
	Write \(a\) for this pair of triples and \(H=(H_{d,r})_{d=m,m+1}\) for the integral jets of \eqref{eq:neckjet} at \(r=r_m\).
	Treat \(a,H\) as independent variables.
	For physical data both position entries of \(a\) equal \(p_i\).
	At order \(s\), also with one further input differential,
	\[
		\|\partial_a \mathcal F_{mi}\|\le C,\qquad \|\partial_H \mathcal F_{mi}\|\le C r_m/\tau_m .
	\]
\end{lemma}

\begin{proof}
	Put \(r=r_m,\ \tau=\tau_m\).
	The disk factor on \(\mathcal P_{\rm ctr}\) in \eqref{eq:neckcenter} is \(c\mu_{mi}/\tau\).
	For every \(a\), \(\mathcal P_{\rm ctr}=0\) at \(r=\tau=0\), and \(H\) enters the shapes with factor \(r\).
	Thus
	\[
		\begin{aligned}
			\partial_a(\mathcal P_{\rm ctr},A-A_0)&=O(r+\tau),&
			\partial_H(\mathcal P_{\rm ctr},A-A_0)&=O(r),\\
			\lambda_m(r+\tau)&=O(1),&\lambda_m r&=O(r/\tau).
		\end{aligned}
	\]
	In \eqref{eq:neckexp}, \(r^2b^2/C_m^2=O(1)\), the remaining logarithm multiplies \(A-A_0\), and the normalized error is \(O(\tau(1+\lambda_m)^2)\).
	Differentiate the analytic coefficients on a smaller ball with the same factor \(r\) for jet directions.
\end{proof}

A common center test adds the two end differentials.
For a height test the jet coefficient is a functional \(\Psi(y)\in(C^{k_1,\mu})^*\) in angle.
The adjoint on a displaced test derivative of order \(a\) has Fourier coefficient
\[
	(-i\kappa)^a
	\widehat{\Psi(\cdot)
	[A(\cdot,e)\exp(-ih_m\kappa\cdot B(\cdot,e))]}(\kappa).
\]
The angular algebra bound gives \eqref{eq:slowadjoint} by the same exponential series.

\emph{Height.}
Change variables by \(F_n\) in the smooth background and use \(C_m/h_m^2=m\) in the gaps.
With \(f_0=0\) and the incoming term absent on sheet one,
\begin{equation}\label{eq:slowbalance}
	n f_n-(n-1)f_{n-1}
	=\mathcal P_n(\det DF_n\,\mathcal H_n+Q_n).
\end{equation}
Put \(\mathcal S_{nmi}\phi=\phi(F_n^{-1}q_{mi}^{(n)})\) for \(m=n-1,n\).
The unshifted signed masses cancel.
The explicit remainder in \(Q_n\) is
\[
	\sum_{m=n-1,n}\varsigma_{n\mid m}\,m
	\av_i(\mathcal S_{nmi}^*-I)\mu_{mi},\qquad
	\varsigma_{n\mid n-1}=1,\quad\varsigma_{n\mid n}=-1.
\]
It costs \(C n h_n(1+t)\), including one input differential, by \eqref{eq:slowmove} and \eqref{eq:slowadjoint}.

For \(L=(DF_n)^{-1}\), the gradient and Hessian of the physical test at \(F_n(y)\) are
\[
	L^T\nabla\phi,\qquad L^T\left(\partial^2\phi-
	\sum_{b'=1}^2(L^T\nabla\phi)_{b'}\,\partial^2(F_n)_{b'}\right)L .
\]
Indeed differentiate \(\zeta_n\circ F_n=\phi\) twice.
By \eqref{eq:slowadjoint} and Lemma~\ref{lem:jettest} the costs before restoring \(\tau_m^2\), measured inside the supremum in \eqref{eq:sloww}, are
\[
	\begin{array}{c|c}
		\text{body on sheet }n
		&C(1+t)^2\quad\big(|((1+t)^{-1}\partial^2 F_n)_n|_s\le C\big)\\
		\text{affine logarithm on band }m & C\lambda_m(1+t)\\
		\text{integral jet in \eqref{eq:slowsecond}} &C(r_m/\tau_m)(1+t)^2
	\end{array}
\]
where \(r_m/\tau_m=c/m\).
Only the curvature and integral jet use second derivatives.
Using neighboring scale ratios gives
\begin{equation}\label{eq:slowQ}
	\begin{aligned}
		|\mathcal P Q|_s+\operatorname{Lip}(\mathcal P Q)
		&\le C\sup_n\big(\tau_n(1+t)+\tau_n^2\lambda_n(1+t)^2\big)\\
		&\le C/\log J .
	\end{aligned}
\end{equation}
Here and below the Lipschitz constant without a subscript uses the displayed output norm.

\emph{Position.}
The physical background is fixed.
Multiply by \(2\pi\).
By \eqref{eq:slowjump} and \eqref{eq:slowforce} the coefficient of \(\mathcal P_m(\dot u_{m+1}-\dot u_m)\) is
\[
	\mathfrak f_m^{\rm pos}=\omega_m h_m(B_m\delta_m-\beta_m T^{\mathrm{rem}}_m)
	=\omega_m b_m(B_mD_m-T^{\mathrm{rem}}_m)
\]
with \(\mathfrak f_0^{\rm pos}=0\).
Write the remaining coefficient of \(\dot u_n\) as \(n b_n\mathcal P_n S_n^{\rm com}\).
Summation by parts gives
\begin{equation}\label{eq:slowcommon}
	\mathfrak f_n^{\rm pos}-\mathfrak f_{n-1}^{\rm pos}
	=n b_n\mathcal P_n S_n^{\mathrm{com}},
\end{equation}
since \(\mathcal P_n \mathfrak f_{n-1}^{\rm pos}=\mathfrak f_{n-1}^{\rm pos}\).

Besides \(\dot u_n\) and \((1-\sum_i\chi_i)\partial\dot u_n\) in \eqref{eq:slowtest}, the common test after removing the jump contains the differences
\[
	\begin{aligned}
		\dot T_n:\ &\dot u_m(y-h_n \Delta\xi_i)-\dot u_m(y),\\
		\dot A:\ &h_n^{-1}\big(\dot u_m(y-h_n \Delta\xi_i)-\dot u_m(y)\big)
		=-\int_0^1\partial\dot u_m(y-\theta h_n \Delta\xi_i)\Delta\xi_i\,d\theta .
	\end{aligned}
\]
Thus \(D_q H(w_n)(T_n)\), of order \(s-1\), pairs only with test values.
First derivatives pair with order \(s\) coefficients.
The adjoints therefore give order \(s-1\), also under one input differential.
The body factor is \(\tau_n^2/(n b_n)=1/\lambda_n\).

For the neck fix the reference trace.
Put \(R_d=\operatorname{diag}(l_1,l_2)^{-1}\) at \((F_d,Z_d)\).
The physical derivative of \(\bar A\) at unshifted arguments is
\[
	\mathcal D\bar A\cdot v
	=\bar s_{0,n}\cdot\sum_{d=n,n+1}
	\big((\partial_q R_d[v]+\partial_z R_d(\mathbf p_d\cdot v))\mathbf p_d+R_d K_d v\big).
\]
This is independent of \(D,Y,W\).
Using \eqref{eq:slowheightgrad} and \(\av_i\mu_{ni}^2=f_n^2+V_n^2/\lambda_n^2\), we obtain
\[
	S_n^{\mathrm{com}}=2\pi f_n(DF_n)^{-T}\nabla g_n
	-(f_n^2+V_n^2/\lambda_n^2)\mathcal D\bar A+R_n^{\mathrm{pos}} .
\]
Shifts cost \(Ch_n(1+t)\) at order \(s-1\), including shifts of \(\nabla g_n\).
The remaining terms have factor \(1/\lambda_n\) by Lemma~\ref{lem:jettest}, since the third derivatives in \eqref{eq:slowsecond} are bounded at order \(s-1\) and \(r_n/\tau_n\le c\).
Thus
\[
	|\mathcal P R^{\mathrm{pos}}|_{s-1}
	+\operatorname{Lip}(\mathcal P R^{\mathrm{pos}})
	\le C\big(\lambda_*^{-1}+\sup_n h_n(1+t_j)\big).
\]
By \(\operatorname{Lip}_D G=o(1)\) and Lemma~\ref{lem:slowelimination}, after substitution,
\[
	\operatorname{Lip}(\mathcal P S^{\mathrm{com}})\le C,\quad
	\operatorname{Lip}_D(\mathcal P S^{\mathrm{com}})=o(1),\quad
	\operatorname{Lip}_{f,D}(T^{\rm rem})\le C\eps+o(1).
\]
At \((\mathbf X,f,D)=(0,1,0)\), \eqref{eq:slowmass} gives \(|G-1/\pi|_s=o(1)\), so \(|\mathcal P S^{\rm com}|_{s-1}\le C\eta+o(1)\).

\begin{proposition}\label{prop:slow}
	Fix \(a_*\ge30,\ s\ge10,\ k_1\ge k+4\), \(\sigma>0\) as in Lemma~\ref{lem:slowcompare} and \(0<6\gamma<\sigma\) in \eqref{eq:rho}.
	For any small \(r_*>0\), for sufficiently small \(\eta\) and then large \(J\), \eqref{eq:slowterminal} and all retained equations of Section~\ref{sec:cells} admit a common real solution with the inversion symmetry of the point sets and
	\[
		|\mathbf X|_{s+1}+|f-1|_s+|D|_{s-1}+|g-1/\pi|_s
		+|Y|_{s,\sigma}+|W-W^\flat|_{s,\sigma}<r_* .
	\]
	The retained equations are those tested by \(\dot W_n,\zeta_n,\dot f_n,\dot u_n\) and, where present, \(\dot v_n^o,\dot o_n\), with the end coordinates of Section~\ref{sec:slow}.
	They include the constant height test and use \eqref{eq:slowjump} in the common position equation.
	For the graphs and centers in \eqref{eq:slowfields}--\eqref{eq:material}, \(g_n\ge1/(2\pi)\) and for each fixed integer \(r\ge0\), \(j=j(n)\),
	\begin{equation}\label{eq:slowreal}
		\begin{aligned}
			\|w_n\|_{C^r}+\|u_n\|_{C^r}+\|\mathbf p_n\|_{C^r}
			&\le C_r/(t_j\log t_j),\\
			\|\nabla Z_n-(DF_n)^T \mathbf p_n\|_{C^r}
			&\le C_r e^{-(a_*-2)t_j},\\
			\|w_{n+1}-w_n-b_n g_n\circ F_n^{-1}\|_{C^r}
			&\le C_r e^{-(a_*-1)t_j}.
		\end{aligned}
	\end{equation}
	The omitted part of \(u_{n+1}-u_n\) is \((I-\mathcal P_n)u_{n+1}\), of size \(O_{C^r}(e^{-(a_*-1)t_j})\).
\end{proposition}

\begin{proof}
	Fix \(\mathbf X\), substitute \(g,W,Y\) and sum \eqref{eq:slowbalance}, \eqref{eq:slowcommon} from \(n_{\rm in}(\kappa)\).
	Both preceding coefficients vanish there, giving
	\begin{equation}\label{eq:slowinner}
		\begin{aligned}
			f&=\mathcal I\mathcal P(\det DF\,\mathcal H+Q),\\
			D&=B^{-1}\big(T^{\mathrm{rem}}+\mathcal R\mathcal P S^{\mathrm{com}}\big).
		\end{aligned}
	\end{equation}
	Conversely, multiply the two equations in \eqref{eq:slowinner} by \(n\) and \(\omega_n b_nB_n\), respectively, and take differences.
	This uses \(\mathcal P T^{\rm rem}=T^{\rm rem}\) and \([B_n,\mathcal P_n]=0\).

	Write \((f',D')\) for the right side, \(a_f=|\Delta f|_s,\ a_D=|\Delta D|_{s-1}\) and similarly for outputs.
	Since \(\mathcal I1=H(0)=1\), the center error at \((\mathbf X,f,D)=(0,1,0)\) is \(O(\eta)+o(1)\).
	By \eqref{eq:slowgain}, \eqref{eq:slowQ} and Lemma~\ref{lem:slowelimination}, for fixed \(\mathbf X\) and some \(\delta_{\rm it}=O(\eps)+o(1)>0\),
	\[
		a_f'\le C\delta_{\rm it}(a_f+a_D),\qquad
		a_D'\le C a_f+C\delta_{\rm it} a_D .
	\]
	Fix \(r_f/r_D\) small with \(C r_f\le r_D/4\), then take \(r_D\) small and \(J\) large so \(C\delta_{\rm it}(r_f+r_D)\le r_f/4\).
	Decreasing the outer radius, \(\eta\) and \(1/J\) to absorb the center error gives a self-map contracting \(a_f+\sqrt{\delta_{\rm it}}a_D\) by \(O(\sqrt{\delta_{\rm it}})\).

	Varying \(\mathbf X\) adds \(C|\Delta\mathbf X|_{s+1}\) to each unweighted inequality.
	At the fixed points substitute the first into the second and absorb \(C'\delta_{\rm it} a_D\), obtaining
	\[
		a_f+a_D+|\Delta g|_s\le C|\Delta\mathbf X|_{s+1}.
	\]

	Thus \eqref{eq:slowterminal} for \(u\) and \eqref{eq:slowback} for \(Z,\mathbf p\) define a map of size and Lipschitz constant \(O(1/\log J)\) at order \(s+1\).
	For large \(J\) its fixed point and Lemma~\ref{lem:slowelimination} give the prescribed radius.
	Reality and symmetry follow by uniqueness under conjugation and simultaneous inversion of \(y,\xi\), with the induced permutation of cosets and sign reversal on \(\mathbf p,u,D,o_{ni}\).

	By \eqref{eq:slowtail} and the exponential weights, \(\|(Z_n,u_n,\mathbf p_n)\|_{C^r}\le C_r/(t_j\log t_j)\).
	Use \(w_n=Z_n\circ F_n^{-1}\) for the first bound in \eqref{eq:slowreal}.
	Differencing \(u=-\mathcal B D\) gives
	\[
		F_{n+1}\circ B_n^{\mathrm{tr}}-F_n=E_n=(I-\mathcal P_n)u_{n+1}.
	\]
	Set \(E_n^{\mathrm{sl}}=\nabla Z_n-(DF_n)^T \mathbf p_n\) and, for \(U=Z,\mathbf p\),
	\[
		r_{U,n}=(I-\mathcal P_n)(U_{n+1}\circ B_n^{\mathrm{tr}}-b_nH_{U,n}).
	\]
	The extended algebra gives \(\|(E_n,r_{Z,n},r_{\mathbf p,n})\|_{C^{r+1}}\le C_r e^{-(a_*-1)t_j}\).
	Differentiate the height equation and subtract \((DF_n)^T\) times the slope equation.
	The terms \(-b_n\nabla g_n\) cancel, giving
	\[
		\begin{aligned}
			E_n^{\mathrm{sl}}={}&(DB_n^{\mathrm{tr}})^T
			E_{n+1}^{\mathrm{sl}}\circ B_n^{\mathrm{tr}}
			+(DE_n)^T(\mathbf p_{n+1}\circ B_n^{\mathrm{tr}})\\
			&-\nabla r_{Z,n}+(DF_n)^T r_{\mathbf p,n}.
		\end{aligned}
	\]
	Since \(\|B_n^{\rm tr}-\mathrm{id}\|_{C^{r+1}}\le C_r b_n\), the chain rule bounds the leading operator in the sum of derivative suprema by \(1+C_r b_n\).
	As \(\prod_{m\ge n}(1+C_r b_m)\le\exp(C_r\sum_{m\ge n} b_m)\le C'_r\),
	\[
		\|E_n^{\mathrm{sl}}\|_{C^r}\le
		C_r\left(\|E_{N+1}^{\mathrm{sl}}\|_{C^r}
		+\sum_{m=n}^N e^{-(a_*-1)t_{j(m)}}\right).
	\]
	Let \(N\to\infty\).
	The first term vanishes and
	\[
		\sum_{i\ge j}L_i e^{-(a_*-1)t_i}
		\le C\sum_{i\ge j}J^5 2^{i/2}e^{-(a_*-1)t_i}
		\le C'e^{-(a_*-2)t_j}.
	\]
	Finally \(F_{n+1}^{-1}\circ F_n=B_n^{\rm tr}+O_{C^r}(e^{-(a_*-1)t_j})\) by the bound on \(E_n\) and the uniform bounds on the inverse maps.
	Indeed all fixed real derivatives are bounded by the exponential weight, and \(\|Du_n\|_\infty<1/2\).
	Writing the height equation as \(Z_{n+1}\circ B_n^{\rm tr}-Z_n=b_n g_n+r_{Z,n}\) and composing with \(F_n^{-1}\) proves the last estimate in \eqref{eq:slowreal}.
\end{proof}

\section{Recovery of the first variation and proof of the theorem}\label{sec:fit}

We estimate the first variation at the original lattice for the solution of Proposition~\ref{prop:slow}.
Use \eqref{eq:material} at the background and the partition of Section~\ref{sec:repair} for the correction.

Keep the prescribed radius \(r_*\) of Proposition~\ref{prop:slow} and write \(t=t_{j(n)}\).
Recall that \(k_1\ge k+4\) and \(6\gamma<\sigma\).
At phase zero the physical centers and odd displacements are
\[
	p_i=q_{ni}^{(n)}(p_i^0),\qquad u^{\rm a}_{ni}=u_n(p_i^0)+h_n o_{ni}(p_i^0).
\]

For a coefficient \(U_n\) in \eqref{eq:sloww} and any fixed \(d\ge0\),
\[
	\sum_{\kappa}(1+|\kappa|)^d\|\widehat U_n(\kappa)\|\le C_d |U|_0 .
\]
Indeed the extended weight is at least \(e^{(a_*-2\gamma_0)|\kappa|}\).
The sum over \(|\kappa|>t\) has an additional factor \(C_d e^{-(a_*-1)t}\).
These estimates apply to coefficients with values in each of the piecewise cell spaces.

On evaluating at \((x,x/h_n)\), a slow mode \(\kappa\) times a coarse periodic function has weight \(\rho_n^\circ(\kappa)\le(1+|\kappa|)^6\).
For the anti-invariant part on an ordinary double cell the character is \(\kappa+g\), \(g\in\Lambda_{j-1}^*\setminus\Lambda_j^*\).
By \eqref{eq:rho} at depth \(\mathsf{d}\),
\[
	\rho_n^\circ(\kappa+g)\le C(1+|\kappa|)^6e^{6\gamma \mathsf{d}} .
\]
The depth weight \(e^{\sigma \mathsf{d}}\) absorbs this factor, including a shift by one layer.
At a transition both cosets have the coarse period.
Each scaled slow derivative costs \(Ch_n|\kappa|\).
Summing by the triangle inequality gives \eqref{eq:sharp} and the corresponding array bounds even for coinciding characters.

Every nonzero reciprocal vector of a cell or coset has length at least \(c'/h_n>t\).
Thus only the slow zero mode contributes to averages.
The signed masses cancel between cosets and \(\av_\xi\widehat W_n(0,\xi)=0\).
At phase \(\theta_{\rm ph}\) put \(y_i=p_i^0+\theta_{\rm ph}\).
Then
\[
	\begin{aligned}
		m_n&=\av_{P_n}(f_n+v^o_{ni})(y_i)-1=\widehat f_n(0)-1,\qquad c_n=\av_\T\psi_n=0,\\
		v^{\rm a}_{ni}&=(f_n+v^o_{ni})(y_i)-1-m_n,\qquad
		|m_n|+\|\rho_n v_n^{\rm a}\|_2\le Cr_* .
	\end{aligned}
\]

All retained common modes have \(h_n|\kappa|\ll\delta\).
After division by \(h_n\) the horizontal term costs \(C|\kappa||\widehat u_n(\kappa)|\).
By \eqref{eq:slowterminal},
\[
	\frac{u_{n+1}-u_n}{h_n}=\beta_nD_n+\frac{E_n}{h_n},\qquad
	E_n=(I-\mathcal P_n)u_{n+1},\qquad
	\|\rho_e E_n\|_2\le C e^{-(a_*-1)t}.
\]
Estimating the two signed displacements \(h_m o_{mi}\) separately with their depth weights gives
\[
	\sup_{e=(n,n+1)}h_n^{-1}E_e(\rho_e u^{\rm a},0)
	\le Cr_*+o_J(1).
\]
The background bounds impose no weighted difference condition on the mass array itself.

For the actual material map \eqref{eq:material} the entry on the support of a cutoff on sheet \(n\) is
\[
	\begin{aligned}
		\mathcal V_{ni}(y,\xi)
		={}&-\int_0^1 Du_m(y-\theta h_n \Delta\xi_i)\Delta\xi_i\,d\theta+
		\frac{h_m}{h_n}o_{mi}(y-h_n \Delta\xi_i)\\
		&-\mathbf 1_{\{m=n-1\}}\frac{b_mD_m(y)+E_m(y)}{h_n},
	\end{aligned}
\]
where \(m\) is the incident band.
For \(\chi_i=1\) the two maps translate by the same displacement.
The factor \(h_n\) cancels the first cutoff derivative and all further derivatives are scaled.
Thus
\[
	\|T_n-\mathrm{id}\|_{\sharp,n,k+12}
	+\|DT_n-I\|_{\sharp,n,k+12}\le Cr_*+o_J(1)
\]
using only cutoffs and slow fields.
The lifts have \(\|DT_n-I\|_\infty<1/2\).

At phase zero compare \(C_n W_n^\flat(x/h_n)\) with \eqref{eq:repairref}.
The volume source is \(-C_n/(nh_n^2)=-1\).
A cell of area \(|\mathcal C_n|\) contains \(|\mathcal C_n|h_n^2/h_m^2\) circles of band \(m\).
Before division by \(|\T|\) the absolute charge per circle is
\[
	C_n\,\frac mn\,\frac{|\mathcal C_n|}{|\mathcal C_n|h_n^2/h_m^2}=m h_m^2=C_m.
\]
The signs are \(+\) outgoing and \(-\) incoming, with no incoming term at \(n=1\).
The count includes double cells.
By uniqueness at zero mean and \(C_n/h_n=\tau_n\),
\[
	t_n^{\rm ref}(x)=C_n W_n^\flat(x/h_n),\qquad
	\frac{\|\nabla(t_n^\circ-t_n^{\rm ref})\|_{\sharp,n}}{\tau_n}\le Cr_* .
\]
By \eqref{eq:slowreal}, for each fixed \(d\),
\[
	\|w_n\|_{C^d}\le C_d/(t\log t),\qquad
	\|w_{n+1}-w_n\|_{C^d}\le C_d b_n ,
\]
since \(b_n\ge c'J^{-10}2^{-j(n)}\).
The constants are uniform on a fixed neighborhood with \(\|Du_n\|_\infty<1/2\) and \(g\) bounded near \(1/\pi\).

From \eqref{eq:slowbounds}, \(\ell_n\asymp\lambda_n\asymp\log t\) and \(\tau_n\le C/(t\log t)\).
Thus \eqref{eq:background}--\eqref{eq:backgroundsmall} hold with
\[
	\eps\le C(\eta+r_*)+o_J(1),\qquad \eps_*=\eps+o_J(1).
\]

\subsection{Recovery of the graph and site equations}
Use the phases \(\theta_{\rm ph}\) of Lemma~\ref{lem:phase}, paired under inversion by \(\theta_{\rm ph}\mapsto-\theta_{\rm ph}\).
Only the phase \(\theta_{\rm ph}=0\) is required to have the prescribed symmetry.
For a graph increment \(\varphi\) in reference coordinates integrate by parts on both sides of each circle.
Suppressing the common area divisor, the actual first variation on that sheet is
\begin{equation}\label{eq:rimvar}
	\int_\T B_n^{\rm vol}\varphi+
	\sum_{i\ {\rm incident}}\hat h_n\langle D_{ni}^{\rm rim}\varphi\rangle_i .
\end{equation}
Write \(I_n^{\rm b}\) for the integrand in \eqref{eq:slowbody}.
Its derivatives with respect to \(W_n\) and \(\nabla^{(n)}W_n\) are \(R_{\rm zer}\) and \(R_{\rm grad}\) of Lemma~\ref{lem:slowcompare}, evaluated here at the physical data.
Put \(\mathcal N_{mi}=2\pi r_m^2 N_i/C_m^2\) and let \(d_{mni}\) denote its derivative density against the angle average of a variation of the \(W_n\) trace.
For the circle of band \(m\) we obtain
\[
	\begin{aligned}
		B_n^{\rm vol}&=n\big(R_{\rm zer}-\nabla^{(n)}\cdot R_{\rm grad}\big),\\
		D_{ni}^{\rm rim}&=-\frac{2\pi r_m n h_n}{\hat h_n}[R_{\rm grad}]\cdot e
		+\frac{C_m^2}{C_n\hat h_n}d_{mni}.
	\end{aligned}
\]
Here \([R_{\rm grad}]\) denotes the exterior trace minus the interior trace.
Indeed \(\dot W_n=\varphi/C_n\), \(\tau_n^2/C_n=n\), so the gradient coefficient is \(n h_n R_{\rm grad}\).
The exterior normal at the hole is \(-e\), and arc length gives the factor \(2\pi r_m\).
The single neck contributes \(C_m^2\mathcal N_{mi}\).
Both rim factors are \(O(\tau_n)\).

Tildes denote substitution in the weak first variation, with divergence taken on the entire substituted \(R_{\rm grad}\).

Put
\[
	H_n^*=1+n+h_n^{-1},\qquad
	\mathcal E_n^{\rm tail}=(1+t)^{d_*}e^{-(a_*-3)t}+e^{-\sigma' L_{j(n)}} ,
\]
where \(d_*\) can be increased a fixed number of times and \(\sigma'>0\) decreased by fixed factors.

We claim that, uniformly in \(\theta_{\rm ph}\), there is a single slow function \(R_n^{\rm vol}=\mathcal P_n R_n^{\rm vol}\) for which
\begin{equation}\label{eq:volumeerr}
	\|B_n^{\rm vol}-R_n^{\rm vol}\|+\max_i\|D_{ni}^{\rm rim}\|
	\le C (H_n^*)^{12}\mathcal E_n^{\rm tail} .
\end{equation}
Use piecewise scaled \(C^{k-1,\mu}\) norms and the corresponding angle norms, before character weights.

We first identify the part detected by the projected tests.
All coefficients are considered before evaluation at a particular phase.
Averaging a test with its image under simultaneous inversion and \(\theta_{\rm ph}\mapsto-\theta_{\rm ph}\) preserves the pairing.
For a circle the translation \(y\mapsto y-r_m e\) commutes with \(\mathcal P_n\) for each fixed \(e\).
Applying \eqref{eq:phasepair} to the equation for \(\dot W_n\) gives
\[
	\mathcal P_n\widetilde B_n^{\rm vol}=R_n^{\rm vol}(y),\qquad
	\mathcal P_n\widetilde D_{ni}^{\rm rim}=0
\]
on the test cell, where \(R_n^{\rm vol}\) is even and independent of the phase.
Here the density on a test cell is the average over the copies whenever the test is extended to a larger cell.

There are three possibilities for the periods of the tests.
At a refinement the transition sheet has the old period, and the two new cosets have separate traces.
The preceding sheet already has the old period.
On an ordinary double cell the graph test includes its odd part, even on the last such sheet.
Indeed if \(m\) has depth \(L'_j\), band \(m-1\) is still signed.
The test on sheet \(m\) is therefore a double-cell test, whereas the one on sheet \(m+1\) is extended from a single cell on their common circles.
Away from these changes of period a single cell accounts for every copy by translation.

In the extension case pull the two copies of a substituted density back to the same cell and denote them by \(A_1,A_2\).
Put \(A_{\rm c}=(A_1+A_2)/2\), \(A_{\rm o}=(A_1-A_2)/2\).
For the actual densities \(A_i^{\rm act}\) we have
\begin{equation}\label{eq:recovercopies}
	A_i^{\rm act}-\mathcal P_n A_{\rm c}
	=(A_i^{\rm act}-A_i)+(I-\mathcal P_n)A_{\rm c}+(-1)^{i-1}A_{\rm o},
	\qquad i=1,2.
\end{equation}
The projected average is \(R_n^{\rm vol}\) for the volume and zero for each rim.
For a separately tested density use the same formula with \(A_{\rm c}=A_i,\ A_{\rm o}=0\).
We estimate the three terms in \eqref{eq:recovercopies}.
Only adjacent indices occur, with comparable \(H_n^*\), comparable group lengths and cutoffs differing by at most one.

\begin{enumerate}
	\item First estimate the unretained slow coefficients of the substituted expressions, with the explicit scale factors removed.
	In a term of degree \(j'\) in retained inputs, distributing \(p\) fixed slow derivatives costs at most \(C_p(1+j')^p(1+t)^p\).
	The polynomial in the degree is absorbed on a smaller ball of convergence.
	For the adjoint of a variable shift, \eqref{eq:slowadjoint} gives the bound
	\[
		C(1+t+|\kappa|)^p\exp\big(-(a_*-2\gamma_0)|\kappa|+Ch_n|\kappa|\big)
	\]
	by expanding the exponential in the algebra of \eqref{eq:sloww}.
	Fixed shifts contribute phases.
	Summing over \(|\kappa|>t\) gives \(C(1+t)^{p'}e^{-(a_*-1)t}\), also for the required fast derivatives.

    \item At the middle cutoff exchange the two copies by translation.
    If the nearby \(Y\) and \(W^{\rm fold}\) are set to zero, all inputs are invariant and the two trace arguments differ by a period.
    The omitted terms have depth at least \(L'_j-2\ge L_j/3-2\).
    Lemma~\ref{lem:depth} therefore gives, also for the trace densities,
    \[
        \|A_{\rm o}\|\le C(1+t)^p e^{-\sigma(L_j/3-2)}\le C e^{-\sigma L_j/4}.
    \]
    At a refinement the two new cosets are tested separately.

	\item Put \(\Delta_n^*=e^{-(a_*-2)t}\).
	By the incoming disk calculation in Section~\ref{sec:cells}, on sheet \(n=m+1\)
	\[
		\widetilde T_n-T_n=\chi_{\rm in}E_m,\qquad
		\widetilde A-DT_n=\chi_{\rm in}\partial_yE_m+h_n^{-1}E_m\otimes\nabla_\xi \chi_{\rm in},
	\]
	where \(\chi_{\rm in}\) is the sum of incoming cutoffs.
	Relative to \(q_{mi}^{(m+1)}+r_m e\) the circle displacement is \(E_m(y+r_m e)-E_m(y)\).
	Its quotient by the radius is the segment average of \(DE_m\cdot e\).
	We also restore \(q_{mi}^{(m)}\) in the upper explicit metric, frame and all upper inverse material coordinates.
	The errors in the scaled material displacement, the matrix, its determinant and inverse are \(O(H_n^*\Delta_n^*)\), by \eqref{eq:slowreal} and uniform invertibility.
	For the slope use
	\[
		(Dw_n)\circ F_n-\mathbf p_n=(DF_n)^{-T}\big(\nabla Z_n-(DF_n)^T\mathbf p_n\big).
	\]
	Two physical derivatives give errors \(O_{C^a}(\Delta_n^*)\) in the Hessian and third derivatives for every fixed \(a\).
	Use the integral in \eqref{eq:slowsecond} and restore the explicit height difference by
	\[
		\|(w_{m+1}-w_m)-b_m g_m\circ F_m^{-1}\|_{C^{a+1}}
		\le C_a e^{-(a_*-1)t_{j(m)}} .
	\]
	This includes \eqref{eq:slowheightgrad} at \(q_{mi}^{(m)}\).
	Scaled derivatives use \(\nabla_\xi+h_n\partial_y\), splitting H\"older differences into slow and fast differences before evaluation.

	\item At the common physical center \(p_i\), Lemma~\ref{lem:jettest} gives
	\[
		\mathcal N_{mi}=
		\frac{\mu_{mi}}{C_m}(w_{m+1}-w_m)(p_i)
		-\frac{\lambda_m\mu_{mi}^2}{2\pi}A_0+\mathcal F_{mi}.
	\]
	Differentiate before substitution.
	In addition to the end data \(a\) of that lemma we now vary the mass, keeping the reference traces fixed.
	For \(z'=(a,\mu_{mi})\), Lemmas~\ref{lem:neckestimates} and~\ref{lem:jettest} give
	\[
		\|\partial_{z'}\mathcal F_{mi}\|\le C,\qquad
		\|\partial_{H}\mathcal F_{mi}\|\le C r_m/\tau_m.
	\]
	Indeed the disk center remainder vanishes on each affine plane at zero scale.
	The factors \(\tau_m^{-1}\) there and \(\lambda_m\) in \(\lambda_m(A-A_0)\) multiply errors of order \(r_m+\tau_m\).

	Only \(\mathcal F_{mi}\) contributes to \(d_{mni}\).
	The factors for the linear mean, \(Y_\pm\) and \(G_\pm\) in the trace variation satisfy
	\[
		\frac{C_n}{C_m}+\frac{C_n}{\tau_m}+\frac{C_n}{r_m\tau_m}\le C.
	\]
	Using one further strong derivative of the density, and at most two fast derivatives of \(W_n\) before taking the local norms, yields
	\[
		\begin{aligned}
			\|(R_{\rm zer},R_{\rm grad},d_{mni})-(\widetilde R_{\rm zer},\widetilde R_{\rm grad},\widetilde d_{mni})\|
			&\le C(1+t)^p H_n^*\Delta_n^*,\\
			\|B_n^{\rm vol}-\widetilde B_n^{\rm vol}\|
			+\max_i\|D_{ni}^{\rm rim}-\widetilde D_{ni}^{\rm rim}\|
			&\le C(1+t)^p (H_n^*)^2\Delta_n^*.
		\end{aligned}
	\]
	The first line includes one scaled derivative of \(R_{\rm grad}\), since \(k_1\ge k+4\).
	The tail estimates in (i) use the same explicit factors.
\end{enumerate}
In \eqref{eq:recovercopies} the substitution error is taken on the real torus and requires no projection.
Restoring the volume factor \(n\) and the two rim factors \(O(\tau_n)\), the discarded modes cost \(C(1+t)^p H_n^*e^{-(a_*-1)t}\).
The half-difference costs \(C H_n^*e^{-\sigma L_j/4}\).
Together with (iii)--(iv) this proves \eqref{eq:volumeerr} uniformly in the phase.

For the site tests below we also project a real substitution error \(E\).
At each fixed fast coordinate, Parseval and the number of retained modes give
\(\|\mathcal P_n E\|_\infty\le C(1+t)\|E\|_\infty\).
The same bound holds for fast derivatives and difference quotients.

\emph{The remaining volume term.}
Let \(r_{n,\theta_{\rm ph}}^{\rm g}\) be \eqref{eq:rimvar} divided by \(|\T|\).
For \(\mathcal P_n\phi=\phi\) the physical height test and its reference increment are
\[
	\zeta_n=\phi\circ F_n^{-1},\qquad \varphi=\zeta_n\circ T_n,\qquad
	\|\phi\|_{C^a}\le C_a(1+t)^{a+1}\|\phi\|_2 .
\]
Set the other height tests equal to zero.
In the explicit gap term the substituted and physical tests differ by
\[
	m\mu_{mi}\big(\zeta_{m+1}(q_{mi}^{(m+1)})-\zeta_{m+1}(q_{mi}^{(m)})\big),
	\qquad \tau_m^2/C_m=m .
\]
The smooth area term costs \(C\Delta_n^*\|\phi\|_2\) by \eqref{eq:slowcurv}.
The body and integral jet terms use two spatial derivatives of \(\zeta_n\), plus one for a change of point.
Use the bandwidth bound through order \(k_1+4\) for angular norms.
By (iii)--(iv) and the substituted height equation,
\[
	\left|\av_{\theta_{\rm ph}\in\T} r_{n,\theta_{\rm ph}}^{\rm g}[\phi\circ F_n^{-1}\circ T_n]\right|
	\le C(H_n^*)^4\mathcal E_n^{\rm tail}\|\phi\|_2 .
\]
Here the \(T_n\) in the test uses the same phase as the functional.
After averaging \(\theta_{\rm ph}\), the pairing with the principal part is \(\langle R_n^{\rm vol},\mathcal L_n\phi\rangle_{L^2(\T)}\), where
\[
	\mathcal L_n\phi=\mathcal P_n\av_\xi
	\phi\left(F_n^{-1}\big(F_n(y)+h_n\mathcal V_n(y,\xi)\big)\right).
\]
For fixed \(\xi\) the inner change is \(y+h_n B(y,\xi)\).
Indeed \(\mathcal V_n\) is bounded with its first slow derivative, by the extra exponential weight and the estimate for \(E_m/h_n\).
The inverse maps have uniformly bounded first and second derivatives, so the segment formula for \(F_n^{-1}\) gives \(|B|+|\partial B|\le C\), uniformly in \(\xi\).
There are no interfaces in \(y\) at fixed \(\xi\).
The maps \(y\mapsto y+\theta h_n B(y,\xi)\), \(0\le\theta\le1\), thus have inverse Jacobians bounded independently of \(n,\theta,\xi\).
Integrating \(\nabla\phi\) along these segments and using the \(L^2\) contraction of \(\mathcal P_n\) gives
\[
	\|(\mathcal L_n-I)\phi\|_2\le Ch_n\|D\phi\|_2
	\le Ch_n t\|\phi\|_2 .
\]
Thus \(\|\mathcal L_n^{-1}\|\le2\) for large \(J\).
The actual map commutes with inversion after fast averaging, and \(\mathcal L_n1=1\).
Take \(\phi=\mathcal L_n^{-1}R_n^{\rm vol}\), including the constant mode.
The test has supremum at most \(C(1+t)\|\phi\|_2\), and \(\hat h_n\# I_n/|\T|\le C/h_n\).
The difference between its averaged pairing and \(\langle R_n^{\rm vol},\mathcal L_n\phi\rangle\) is consequently bounded by \(C(1+t)(H_n^*)^{13}\mathcal E_n^{\rm tail}\|\phi\|_2\) by \eqref{eq:volumeerr}.
Combining this with the averaged height equation gives
\[
	\|R_n^{\rm vol}\|_2^2\le C(H_n^*)^{13}\mathcal E_n^{\rm tail}\|\phi\|_2
	\le 2C(H_n^*)^{13}\mathcal E_n^{\rm tail}\|R_n^{\rm vol}\|_2
\]
after increasing \(d_*\).
By the bandwidth bound, uniformly in \(\theta_{\rm ph}\),
\[
	\|B_n^{\rm vol}\|+\max_i\|D_{ni}^{\rm rim}\|\le C(H_n^*)^{14}\mathcal E_n^{\rm tail},\qquad
	|r_{n,\theta_{\rm ph}}^{\rm g}[1]|\le C(H_n^*)^{15}\mathcal E_n^{\rm tail} .
\]

\emph{The center and mass tests.}
At a refinement let \(d=m+1\) and \(\dot u_{\rm new}=(\mathcal P_d-\mathcal P_m)\dot u_d\).
Restoring the full test reverses the sign in the last row of \eqref{eq:threevariations}.
Its additional body terms are \((-\chi_{\rm in}\dot u_{\rm new},-K_{\rm in}(\dot u_{\rm new}))\).
They agree with the relative test for \(\dot\delta_m=\dot u_{\rm new}/h_m\), with no neck term.

By the normalization of \(\mathcal J_m^{\rm raw}\), the omitted term in the position equation multiplied by \(2\pi\) is
\[
	\omega_m h_m\left\langle
	(\mathcal P_{m+1}-\mathcal P_m)\mathcal J_m^{\rm raw},
	\dot u_{m+1}\right\rangle .
\]
Only the two body terms in \eqref{eq:slowtest} occur, with factors \(h_m\) and \(h_m/h_{m+1}\) and no derivative of the new test.
Since \(\tau_{m+1}^2/(\omega_m h_m^2)\le C\), the adjoint tail bound gives
\[
	\|(\mathcal P_{m+1}-\mathcal P_m)\mathcal J_m^{\rm raw}\|_2
	\le C(1+t)^{d_*} e^{-(a_*-1)t},\qquad
	\omega_m h_m=(m+1)\tau_m\le C H_m^*.
\]

For the restored test \(\phi\), \eqref{eq:slowtest} gives
\(\|\dot T\|_\infty+h_m\|\dot A\|_\infty\le C(1+t)^p\|\phi\|_2\).
The two ends move together at fixed reference traces, so \eqref{eq:slowsecond} uses at most three derivatives of \(w\).
A mass test varies only \(\mu_{mi}\).
By (iii)--(iv), the substitution errors are bounded by \(C(1+t)^p(H_m^*)^3\Delta_m^*\|\phi\|_2\), allowing \(h_m^{-1}\) for \(\dot A\) and \(C_m^{-1}\le h_m^{-2}\) for the gap.
Including the middle cutoff gives \(C(H_m^*)^4\mathcal E_m^{\rm tail}\|\phi\|_2\) for the actual phase average.

Extend each center velocity by \(\chi_i\) at fixed \(w,\psi\).
The difference \(V\) from the restored extension vanishes near the disks and satisfies
\(\|V\|_\infty\le C\|\phi\|_\infty\), with an extra factor \(h_m\) for signed tests.
By \eqref{eq:extensionvelocity} the change is the volume pairing with \(-D\psi_n\cdot(DT_n)^{-1}V\).
The volume estimate above and \(\|\phi\|_\infty\le C(1+t)\|\phi\|_2\) thus bound the averaged local tests by \(C(H_m^*)^{15}\mathcal E_m^{\rm tail}\|\phi\|_2\).
Mass tests need no extension.

Let \(a_{mi}^{\rm site}(y),b_{mi}^{\rm site}(y)\) be the actual center and relative mass coefficients in band-average units, with \(i\) indexing the cosets.
For \(d=m,m+1\) put
\[
	y=p_i^0+\theta_{\rm ph},\qquad x=y+h_m z,\qquad
	(x-\theta_{\rm ph})/h_d=p_i^0/h_d+(h_m/h_d)z .
\]
Only \(y\) and the coset remain.
The body contribution to \(a_{mi}^{\rm site}(y)\cdot a\) is
\[
	\tau_d^2\int_{\operatorname{supp}\chi_i}
	\left(\partial_T I_d^{\rm b}\cdot(\chi_i a)+
	\partial_A I_d^{\rm b}:\frac{a\otimes\nabla_z\chi_i}{h_m}\right)\,dz .
\]
The cutoff is pulled back to \(z\), and \(\partial_T\) includes the change of evaluation point.
The factor \(h_m^2\) in \(dx\) cancels the band normalization.
The neck gives the pair
\[
	\tau_m^2(\partial_{p_i}\mathcal N_{mi},\partial_{\mu_{mi}}\mathcal N_{mi}),
\]
where \(\partial_{p_i}\) varies both ends together.
There is no body term for \(b_{mi}^{\rm site}\).
Applying the tail and real comparison estimates directly to these formulas gives
\[
	\|(I-\mathcal P_m)a_{mi}^{\rm site}\|_\infty+
	\|(I-\mathcal P_m)b_{mi}^{\rm site}\|_\infty
	\le C(H_m^*)^{12}\mathcal E_m^{\rm tail} .
\]
For the lower frequencies use, for each coset \(P\),
\[
	\av_{\theta_{\rm ph}\in\T}\av_{p\in P+\theta_{\rm ph}} a(p)\phi(p)=\av_{y\in\T}a(y)\phi(y).
\]
Averaging with the image under inversion preserves the pairing, even when inversion interchanges cosets.
We may therefore test by any retained function of \(L^2\) norm one.
Let the subscripts \({\rm c},{\rm o}\) denote the half sum and half difference over the two copies.
The signed position test has velocity \(\pm h_m\phi\), the signed mass test \(\pm\phi\).
By duality, on bands with both tests,
\[
	\begin{aligned}
		&\|\mathcal P_m a_{\rm c}^{\rm site}\|_2+\|\mathcal P_m b_{\rm c}^{\rm site}\|_2
		+h_m\|\mathcal P_m a_{\rm o}^{\rm site}\|_2+\|\mathcal P_m b_{\rm o}^{\rm site}\|_2\\
		&\hspace{35mm}\le C(H_m^*)^{15}\mathcal E_m^{\rm tail} .
	\end{aligned}
\]
For a single coset we have the same estimate for the common terms.
At the middle cutoff, where there is no signed test, apply \eqref{eq:recovercopies} to the two copies.
Part (ii) controls the half-difference of the substituted coefficients, including the trace on the last double cell. Parts (iii)--(iv) control the change back to the physical data.
The factor \(h_m^{-1}\) from the cutoff derivative and \(C_m^{-1}\le h_m^{-2}\) in the gap are covered by \((H_m^*)^{12}\).
For separately tested cosets divide only the signed position estimate by \(h_m\).
The band limit gives \(\|\mathcal P_m a\|_\infty\le C(1+t)\|\mathcal P_m a\|_2\) for each retained coefficient.
Combining the bounds, with a fixed increase in \(d_*\), yields
\[
	\max_i(\|a_{mi}^{\rm site}\|_\infty+\|b_{mi}^{\rm site}\|_\infty)
	\le C(H_m^*)^{18}\mathcal E_m^{\rm tail} .
\]
We may now put \(\theta_{\rm ph}=0\) and \(y=p_i^0\).
Replacing \(\chi_i\) by \(\chi_i^0\) gives a bounded change of velocity supported off the circles on a set of area \(O(h_m^2)\).
By \eqref{eq:extensionvelocity} the volume estimate still applies after division by \(h_m^2\).

\subsection{Correction and the geometry of the surface}

\begin{proof}[Proof of Theorem~\ref{thm:main}]
	At phase zero let \(a_{ni}',b_{ni}'\) be the site coefficients for the final partition.
	Split \(\dot M_i/C_n=\dot m_n+\dot v_{ni}^{\rm a}\) and \(\dot\psi_n=\dot c_n+\dot t_n^\circ\).
	In the notation preceding \eqref{eq:cost},
	\[
		p_n'=\av_{P_n}b_{ni}',\qquad
		q_n'=\av_\T B_n^{\rm vol}+
		\frac{\hat h_n}{|\T|}\sum_{i\in I_n}\langle D_{ni}^{\rm rim}\rangle_i .
	\]
	The first average is on the actual array.
	For the gradient, volume and circle coefficients in \eqref{eq:repform} choose
	\[
		\mathfrak b_n^{\rm div}=0,\qquad
		\mathfrak b_n^{\rm vol}=B_n^{\rm vol},\qquad
		\mathfrak b_{ni}^{\rm rim}=D_{ni}^{\rm rim}.
	\]
	By \eqref{eq:cost} the background \(\bar z\) satisfies
	\[
		\|D\mathcal J(\bar z)\|_{\mathscr Y}
		\le C\left(\sum_n n^{2\alpha}h_n^{-14}
		(H_n^*)^{40}(\mathcal E_n^{\rm tail})^2\right)^{1/2}.
	\]
	Here \(e_n=C(H_n^*)^{20}\mathcal E_n^{\rm tail}\) covers all coefficients.
	On group \(j\), \(n+h_n^{-1}+L_j\le C J^5 2^{j/2}\).
	Since \((27+\alpha+1/2)(\log 2)/2<10\), we obtain
	\[
		K_*\|D\mathcal J(\bar z)\|_{\mathscr Y}
		\le C_\alpha J^N\!\sum_{j\ge0}e^{10j}
		\left((1+t_j)^{d_*}e^{-(a_*-3)t_j}+e^{-\sigma' L_j}\right)
		\le Ce^{-c''J},
	\]
	using \(K_*\le C_\alpha J^5,\ a_*-3\ge27\) and \(L_j\ge c'J^4(1+j)/\log J\).

	\emph{Choice of constants.}
	Fix \(c,k,\mu\) and the thresholds of Proposition~\ref{prop:flat}.
	Choose successively
	\[
		a_*\ge30,\quad s\ge10,\quad k_1\ge k+4,\quad \sigma>0,\quad
		0<\alpha<1/2,\quad 0<6\gamma<\sigma
	\]
	as in Propositions~\ref{prop:slow} and~\ref{prop:repair}.
	Fix \(C_*\) on the preliminary neighborhood above, enlarging it for the flat graph and trace bounds below.
	The branches at orders \(k_1,k\) agree by uniqueness in Lemma~\ref{lem:neckvalue}.

	Take \(r_*\) sufficiently small, then \(R_0\) sufficiently large.
	For every integer \(R\ge R_0\) finally increase \(J\) so that \(\inf L_j,\inf\ell_n\) meet the thresholds and
	\[
		\eps_*+K_*\|D\mathcal J(\bar z)\|_{\mathscr Y}
		\le C(r_*+R^{-1})+o_J(1)
	\]
	is sufficiently small.
	Use Proposition~\ref{prop:slow} with \eqref{eq:slowterminal} and \((u_n,Z_n,\mathbf p_n)\to0\) first.
	Apply Proposition~\ref{prop:repair} to its physical background at \(\theta_{\rm ph}=0\), obtaining
	\[
		\|x\|_{\mathscr X}\le C\|D\mathcal J(\bar z)\|_{\mathscr Y},
		\qquad D\mathcal J(\bar z+x)=0
	\]
	on finite symmetric tests.

	\emph{Corrected data.}
	Keep \(w_s\) fixed and take \(T_s=\bar T_s+U_s[x]\).
	On the corrected surface \(\mu_i=M_i/C_n=1+m_n+v_{ni}^{\rm a}\) uses the corrected arrays in \eqref{eq:graph}.
	The value \(\mu_{ni}(p_i^0)\) refers only to the background.
	For \(s=n,n+1\),
	\[
		\begin{aligned}
			p_i&=q_{ni}^{(n)}(p_i^0)+x_{u,ni},\qquad
			T_s(p_i^0+v)=p_i+v\quad (|v|\le r_n),\\
			z_s(p_i+r_n e)&=w_s(p_i+r_n e)+\psi_s(p_i^0+r_n e).
		\end{aligned}
	\]
	The translation extends to a neighborhood of the disk by construction.
	With \(e_0=\eps+C K_*\|D\mathcal J(\bar z)\|_{\mathscr Y}\), \eqref{eq:reppoint} and \eqref{eq:repcorrection} give \(1/2\le M_i/C_n\le3/2\) and
	\[
		\|T_s-\mathrm{id}\|_{C^1}\le C e_0,\qquad
		|c_s|+\|\nabla(t_s^\circ-t_s^{\rm ref})\|_{\sharp,s}\le C e_0\hat\tau_s.
	\]
	Thus the maps remain uniformly bi-Lipschitz.
	By \(\|\nabla t_s^{\rm ref}\|_{\sharp,s}\le C\hat\tau_s\), \eqref{eq:repcount} and the zero mean of \(t_s^\circ\),
	\[
		\|\psi_n\|_\infty+\|D\psi_n\|_\infty\le C\tau_n,\qquad
		\|D(w_{n+1}-w_n)\|_\infty\le C b_n .
	\]
	By \eqref{eq:repneckdata} and the tangential derivative estimate following Lemma~\ref{lem:neckestimates},
	\[
		|Y_\pm|+\|G_\pm\|_{k,\mu}
		\le C\tau_n^{-1}\big(\|\psi_s\|_\infty+\|\nabla t_s^\circ\|_{\sharp,s}\big)\le C.
	\]
	Also \(b_n/\tau_n=h_n\lambda_n\le C\) and \(b=a_i/r_n\asymp_c\tau_n\), so \(\sup_{n,i} b(1+\Lambda_{\rm ax})^2=o_J(1)\).

	\emph{Stationarity.}
	Split mass and height tests into means and mean-zero parts.
	Collar extensions give independent smooth rim traces.
	By \(H^1\) continuity we obtain all \(H^{1/2}\) traces and all zero-trace height tests on finitely many sheets.
	Lemma~\ref{lem:matching} now applies, including the compensated center motion and group averaging on the full torus.
	Proposition~\ref{prop:geo} then gives \eqref{eq:neckgap}.

	\emph{Embeddedness and the limit set.}
	Restoring the \(R\) sectors gives a connected, injectively immersed minimal surface without boundary, invariant under both rotations by branch uniqueness.

	By \eqref{eq:slowreal}, \eqref{eq:neckgap} and \eqref{eq:neckconfine},
	\[
		z_n<z_{n+1},\qquad \|z_n\|_\infty\le C/(t\log t)+C\tau_n\to0,
		\qquad z_n(q)\le z\le z_{n+1}(q)<0
	\]
	on the annulus over \(q\).
	Compact subsets of \(\mathcal D_R\) meet only finitely many compact pieces, proving proper embeddedness.
	Every \(q\) is within \(2c\hat h_n\) of a point \(q_n\) of the \(n\)-th exterior domain.
	Thus \(\Phi(q_n,z_n(q_n))\to S(q)\) and \(\overline\Sigma\setminus\Sigma=S_R\).

	\emph{Completeness.}
	The union \(K_n^{\rm neck}\) of the closed annuli of band \(n\) separates the first \(n\) exterior graphs from all later ones.
	The initial piece through this band is compact.
	Thus any locally rectifiable divergent curve \(\Gamma\) meets \(K_n^{\rm neck}\) for every sufficiently large \(n\).
	Put
	\[
		t_n'=\min\Gamma^{-1}(K_n^{\rm neck}),\qquad
		s_n'=\max\big(\Gamma^{-1}(K_n^{\rm neck})\cap[0,t_{n+1}']\big).
	\]
	By separation \(t_n'\le s_n'<t_{n+1}'\) and the intervening arc from \(s_n'\) to \(t_{n+1}'\) lies on the exterior graph of sheet \(n+1\).
	Its endpoints have reference distance at least \((1/2-2c)h_n\).
	Using the tubular projection, the inverse Lipschitz bound for \(T_{n+1}\) and disjointness of these parameter intervals, we obtain
	\[
		\operatorname{length}(\Gamma)\ge
		\sum_{n\ge N}\operatorname{length}(\Gamma|_{[s_n',t_{n+1}']})
		\ge c'\sum_{n\ge N}h_n=\infty
	\]
	by \eqref{eq:twoseries}.

	\emph{Topology.}
	Alternating graph orientations extend across the annuli since both boundary reparametrizations preserve orientation and the cylinder induces opposite boundary directions.
	Cutting along the \(N_m\) waists of band \(m\) on the full torus gives a compact exhaustion \(\Sigma_m\).
	The remaining punctured tori are connected and joined successively, so the complements are connected and \(\Sigma\) has one end.
	By additivity of Euler characteristic,
	\[
		2-2g_m-N_m=-2\sum_{n=1}^{m-1}N_n-N_m,
		\qquad g_m=1+\sum_{n=1}^{m-1}N_n.
	\]
	Thus \(g_m\to\infty\).

	\emph{Curvature near the limiting torus.}
	On the waist \(\mathcal W_i=\{|t|\le1\}\), harmonic interior estimates and \eqref{eq:neckshape} give
	\[
		\left\|b^{-1}(Y-(0,0,Z_*))-(\cosh t\,e(\theta),t)\right\|_{C^2(\mathcal W_i)}
		\le C\|b^{-1}\mathcal E_Y\|_{C^0(|t|\le2)}\le C\delta .
	\]
	Since the catenoid has area density \(\cosh^2t\) and \(|A|^2=2\cosh^{-4}t\), rescaling by \(a_i\) yields
	\[
		\operatorname{Area}(\mathcal W_i)\ge c_1a_i^2,\qquad
		\inf_{\mathcal W_i}|A_\Sigma|\ge c_1/a_i .
	\]

	Fix \(x\in S_R\), \(\varrho>0\) and \(K>0\).
	On the full parameter torus of periods \(2\pi R,2\pi\), choose disks \(U'\Subset U\) about the point over \(x\) such that \(S(\overline U)\subset B_{\varrho/2}(x)\).
	The reference centers have covering radius \(O(h_n)\).
	Since \(T_n\) is onto and uniformly Lipschitz, the actual centers have covering radius at most \(Ch_n\).
	For large \(n\) only centers in \(U\) can cover \(U'\), whence
	\[
		\#\{i:p_i\in U,\ i\text{ in band }n\}
		\ge |U'|/(\pi C^2 h_n^2).
	\]
	By \eqref{eq:neckconfine}, \(r_n\to0\) and uniform convergence of the filled heights, the corresponding patches lie in \(B_\varrho(x)\).
	There \(|A_\Sigma|>K\) for large \(n\), since \(a_i\asymp C_n\to0\).

	These patches are disjoint and their area in band \(n\) is at least \(c_U'h_n^{-2}C_n^2=c_U'n^2h_n^2\).
	Since \(\sum_n h_n=\infty\) and \(\sum_n n^{-2}<\infty\), Cauchy--Schwarz gives \(\sum_n n^2h_n^2=\infty\), proving \textup{(iii)}.
\end{proof}

\medskip
\noindent\textbf{Disclosure of AI assistance.} We used Codex (OpenAI) to help discuss and check the mathematical arguments, in particular those concerning the uniform invertibility of the linearized operator and the nonlinear error estimates. We also used it to draft and revise the manuscript. The authors take full responsibility for the contents of this paper.


\begin{thebibliography}{99}

	\bibitem{Alc} A. Alarc\'on, \emph{Complete minimal surfaces with Cantor ends in minimally convex domains}, Pure Appl. Funct. Anal. \textbf{11} (2026), 1229--1241, arXiv:2410.13687.

	\bibitem{ADFL} A. Alarc\'on, B. Drinovec Drnov\v{s}ek, F. Forstneri\v{c} and F. J. L\'opez, \emph{Minimal surfaces in minimally convex domains}, Trans. Amer. Math. Soc. \textbf{371} (2019), 1735--1770.

	\bibitem{AM} S. Aryan and A. D. McWeeney, \emph{On the Calabi--Yau conjectures for minimal hypersurfaces in higher dimensions}, preprint (2026), arXiv:2602.16048v3.

	\bibitem{Cal} E. Calabi, \emph{Problems in differential geometry}, in \emph{Proceedings of the United States--Japan Seminar in Differential Geometry} (Kyoto, 1965), Nippon Hyoronsha, Tokyo, 1966, p.~170.

	\bibitem{CT} H. Chen and M. Traizet, \emph{Stacking disorder in periodic minimal surfaces}, SIAM J. Math. Anal. \textbf{53} (2021), 855--887.

	\bibitem{CS} A. C.-P. Chu and D. Stern, \emph{Minimal surface doublings and electrostatics for Schr\"odinger operators}, preprint (2025), arXiv:2509.18630v1.

	\bibitem{CM} T. H. Colding and W. P. Minicozzi II, \emph{The Calabi--Yau conjectures for embedded surfaces}, Ann. of Math. (2) \textbf{167} (2008), 211--243.

	\bibitem{FMM} L. Ferrer, F. Mart\'in and W. H. Meeks III, \emph{Existence of proper minimal surfaces of arbitrary topological type}, Adv. Math. \textbf{231} (2012), 378--413, arXiv:0903.4194v1.

	\bibitem{HP} L. Hauswirth and F. Pacard, \emph{Higher genus Riemann minimal surfaces}, Invent. Math. \textbf{169} (2007), 569--620.

	\bibitem{KM} N. Kapouleas and P. McGrath, \emph{Generalizing the linearized doubling approach, I: General theory and new minimal surfaces and self-shrinkers}, Camb. J. Math. \textbf{11} (2023), 299--439, arXiv:2001.04240v4.

	\bibitem{KY} N. Kapouleas and S.-D. Yang, \emph{Minimal surfaces in the three-sphere by doubling the Clifford torus}, Amer. J. Math. \textbf{132} (2010), 257--295.

	\bibitem{Kl} S. J. Kleene, \emph{Estimates for the constant mean curvature Dirichlet problem on catenoids}, preprint (2023), arXiv:2308.04257v2.

	\bibitem{MM} F. Mart\'in and S. Morales, \emph{Complete proper minimal surfaces in convex bodies of \(\R^3\)}, Duke Math. J. \textbf{128} (2005), 559--593.

	\bibitem{MPR} W. H. Meeks III, J. P\'erez and A. Ros, \emph{The embedded Calabi--Yau conjecture for finite genus}, Duke Math. J. \textbf{170} (2021), 2891--2956.

	\bibitem{MPT} W. H. Meeks III, J. P\'erez and G. Tinaglia, \emph{Constant mean curvature surfaces}, Surv. Differ. Geom. \textbf{21} (2016), 179--287, arXiv:1605.02512.

	\bibitem{MT} F. Morabito and M. Traizet, \emph{Non-periodic Riemann examples with handles}, Adv. Math. \textbf{229} (2012), 26--53.

	\bibitem{Nad} N. Nadirashvili, \emph{Hadamard's and Calabi--Yau's conjectures on negatively curved and minimal surfaces}, Invent. Math. \textbf{126} (1996), 457--465.

	\bibitem{Perez} J. P\'erez, \emph{Minimal surfaces of finite genus: classification, dynamics and laminations}, Proc. Int. Congr. Math. 2026, Vol.~4, arXiv:2510.12319.

	\bibitem{Poz} P. Pozzi, \emph{The discrete Douglas problem: theory and numerics}, Interfaces Free Bound. \textbf{6} (2004), 219--252.

	\bibitem{Richards} I. Richards, \emph{On the classification of noncompact surfaces}, Trans. Amer. Math. Soc. \textbf{106} (1963), 259--269.

	\bibitem{Slab} H. Tan and L. Xiao, \emph{A complete doubly periodic minimal surface properly embedded in an open slab}, preprint.

	\bibitem{TTXY} H. Tan, Z. Tang, Y. Xie and W. Yan, \emph{Chern's conjecture with constant cubic trace}, preprint (2026), arXiv:2609.03711v1.

	\bibitem{TXY} H. Tan, Y. Xie and W. Yan, \emph{Isoparametric hypersurfaces in \(\mathbb S^n\times\mathbb S^m\)}, preprint (2026), arXiv:2612.04054v1.

	\bibitem{Traizet} M. Traizet, \emph{On the genus of triply periodic minimal surfaces}, J. Differential Geom. \textbf{79} (2008), 243--275.

	\bibitem{Tr} M. Traizet, \emph{A minimal surface with one limit end and unbounded curvature}, Indiana Univ. Math. J. \textbf{61} (2012), 1325--1350.

	\bibitem{Nodes} M. Traizet, \emph{Opening infinitely many nodes}, J. Reine Angew. Math. \textbf{684} (2013), 165--186.

	\bibitem{Wiy} D. Wiygul, \emph{Minimal surfaces in the \(3\)-sphere by stacking Clifford tori}, J. Differential Geom. \textbf{114} (2020), 467--549, arXiv:1502.07420v2.

	\bibitem{Yau82} S.-T. Yau, \emph{Problem section}, in \emph{Seminar on Differential Geometry}, Ann. of Math. Stud. \textbf{102}, Princeton Univ. Press, Princeton, NJ, 1982, 669--706.

	\bibitem{Yau} S.-T. Yau, \emph{Review of geometry and analysis}, Asian J. Math. \textbf{4} (2000), 235--278.

\end{thebibliography}
\end{document}